\documentclass[11pt]{article}
\usepackage[utf8]{inputenc}
\usepackage{amsfonts}
\usepackage{amsmath, amssymb}
\usepackage{amsthm}
\usepackage{mathrsfs}
\usepackage{mathtools}
\usepackage[a4paper,margin=22mm]{geometry}
\usepackage{enumerate}

\mathtoolsset{showonlyrefs=true}
\allowdisplaybreaks[2]
\theoremstyle{plain}
\newtheorem{thm}{Theorem}[section]
\newtheorem{prop}[thm]{Proposition}
\newtheorem{cor}[thm]{Corollary}
\newtheorem{lem}[thm]{Lemma}
\theoremstyle{definition}
\newtheorem{defi}[thm]{Definition}
\theoremstyle{remark}
\newtheorem{rem}{Remark}

\newcommand{\floor}[1]{\left\lfloor #1\right\rfloor}
\newcommand{\R}{\mathbb{R}}
\newcommand{\p}{\partial}
\newcommand{\ts}{\tilde{\sigma}}
\newcommand{\tv}{\tilde{v}}
\newcommand{\Bi}[1]{\dot{B}^{#1}_{2,\infty}}
\newcommand{\Br}[1]{\dot{B}^{#1}_{2,r}}
\newcommand{\dive}{\mathrm{div}}
\newcommand{\delj}{\dot{\Delta}_{j}}
\newcommand{\ep}{\varepsilon}

\begin{document}
\title{On stability of heat-conductive gases in exterior domains}
\author{Naoto Deguchi}
\date{}
\maketitle

\begin{abstract}
We study the compressible Navier--Stokes--Fourier system in a three-dimensional exterior domain, subject to an external force, with the no-slip condition for the velocity and inhomogeneous boundary data for the temperature. The external force and the boundary temperature are bounded in time, but they are not assumed to decay in time. When the given data are small uniformly in time, we construct a strong solution defined on the whole time axis. The solution is obtained as a perturbation of the constant state at spatial infinity in a homogeneous Besov space with additional Sobolev regularity, which contains functions with decay of order $1/|x|$ at spatial infinity. Moreover, we prove the stability of the solution under the smallness assumption for the initial perturbation. Here the class of initial perturbations contains the solution itself. Furthermore, we derive the time decay estimate for the perturbation. As a corollary, we obtain stationary solutions and time-periodic solutions when the given data are independent of time and periodic in time, respectively.
\end{abstract}

\section{Introduction}

Let $\Omega=\mathbb R^3\setminus K$ be an exterior domain in
$\mathbb R^3$, where $K$ is a compact subset of $\mathbb R^3$ with smooth
boundary such that $\Omega$ is connected. The motion of a compressible viscous and heat-conductive gas
in $\Omega$ is described by the Navier--Stokes--Fourier system for the
density $\rho=\rho(t,x)$, the velocity $v=v(t,x)$ and the absolute
temperature $\theta=\theta(t,x)$:
\begin{equation}\label{eq}
\left\{\begin{aligned}
&\partial_t\rho+\dive(\rho v)=0,\\
&\partial_t(\rho v)+\dive(\rho v\otimes v)
 =\dive\mathbb S-\nabla P+\rho f,\\
&\partial_t\theta+v\cdot\nabla\theta
 +\frac{\theta\,\partial_\theta P}{\rho c_V}\dive v
 =\frac{1}{\rho c_V}\bigl(\dive(\kappa\nabla\theta)+\Psi\bigr)
\end{aligned}\right.
\qquad (t,x)\in\mathbb R\times\Omega.
\end{equation}
We consider \eqref{eq} with the boundary conditions
\begin{equation}\label{eq:boundary}
 v|_{\partial\Omega}=0,\qquad
 \theta|_{\partial\Omega}=\overline\theta(t,x),
\end{equation}
and the condition at spatial infinity
\begin{equation}\label{eq:farfield}
 (\rho,v,\theta)(t,x)\longrightarrow
 (\rho_\infty,0,\theta_\infty)\quad (|x|\to\infty).
\end{equation}
Here $f=f(t,x)$ is a given external force,
$\overline\theta=\overline\theta(t,x)$ is a given temperature on the
boundary, and $\rho_\infty$ and $\theta_\infty$ are given positive
constants.

Throughout this paper, we assume that the pressure $P=P(\rho,\theta)$
and the specific heat at constant volume $c_V=c_V(\rho,\theta)$ are
smooth functions in a neighborhood of $(\rho_\infty,\theta_\infty)$
which satisfy
\begin{equation}\label{eq:constitutive}
 \partial_\rho P>0,\qquad \partial_\theta P>0,\qquad c_V>0.
\end{equation}
In view of thermodynamics, we also assume that there exists a smooth
function $e=e(\rho,\theta)$, the specific internal energy, such that
\begin{equation}\label{eq:thermo}
 \partial_\theta e=c_V,\qquad
 \partial_\rho e=\frac{P-\theta\partial_\theta P}{\rho^2}.
\end{equation}
We note that \eqref{eq:thermo} implies the compatibility condition
$\partial_\rho c_V=-\theta\rho^{-2}\partial_{\theta\theta}P$.
The viscous stress tensor $\mathbb S$ and the dissipation function
$\Psi$ are given by
\begin{align}
 \mathbb S&=\mu(\nabla v+(\nabla v)^\top)+\mu'(\dive v)I,\\
 \Psi&=\mathbb S:\nabla v
 =\frac\mu2|\nabla v+(\nabla v)^\top|^2+\mu'(\dive v)^2,
\end{align}
where $I$ is the identity matrix and
$A:B=\sum_{i,j=1}^3A_{ij}B_{ij}$ for $3\times3$ matrices $A$ and $B$.
The viscosity coefficients $\mu=\mu(\rho,\theta)$ and
$\mu'=\mu'(\rho,\theta)$ and the heat conductivity
$\kappa=\kappa(\rho,\theta)$ are smooth functions which satisfy
\begin{equation}\label{eq:transport-coeff}
 \mu>0,\qquad \frac23\mu+\mu'\ge0,\qquad \kappa>0
\end{equation}
in a neighborhood of $(\rho_\infty,\theta_\infty)$.
The system \eqref{eq} is derived from the balance laws of mass, momentum
and internal energy, where the viscous stress is given by the Newtonian
law and the heat flux is given by the Fourier law $-\kappa\nabla\theta$.
The equation for the temperature is obtained by applying
\eqref{eq:thermo} to the balance law of the internal energy. For the
derivation of the equations and the thermodynamic background, we refer
to \cite{LandauLifshitz1987,FeireislNovotny2009}.

In this paper, we aim to establish the existence and uniqueness of a
solution to \eqref{eq}--\eqref{eq:farfield} defined for all
$t\in\mathbb R$, and its asymptotic stability, under the smallness
assumption on the external force and the boundary data. Here the
external force $f$ and the boundary temperature $\overline\theta$ are
given for all $t\in\mathbb R$, and they are not assumed to decay in
time. A feature of our result is that the class of initial perturbations contains the solution itself.

We first mention some known results related to our problem.
Matsumura and Nishida \cite{MatsumuraNishida1983} studied the
initial-boundary value problems in the half-space and in exterior
domains. They proved the global existence of solutions for small data
and the convergence of the solutions to the stationary solution in the
$H^3$-framework by the energy method. Since the equation for the density
is hyperbolic and has no diffusion term, the derivatives of the density
are controlled in \cite{MatsumuraNishida1983} by the coupling with the
momentum equation, together with the higher-order energy estimates near
the boundary. In \cite{MatsumuraNishida1983}, the external force is a
potential force $f=-\nabla\phi$, where $\phi$ is small in a Sobolev
space of $L^2$ type, and the boundary condition for the temperature is
either the Dirichlet condition
$\theta|_{\partial\Omega}=\theta_\infty$ or the homogeneous Neumann
condition. In this case, the stationary solution has the form
$(\rho_s,0,\theta_\infty)$ with $\rho_s-\rho_\infty\in L^2(\Omega)$, and the stability of the stationary solution is proved for initial disturbances in $H^3(\Omega)$.

On the other hand, in exterior domains there are stationary solutions
which decay slowly at spatial infinity. In the case where the external
force is zero and the temperatures on the boundary and at infinity are
different constants, Matsumura \cite{Matsumura1984} considered static
states whose temperature satisfies
$\theta-\theta_\infty=O(|x|^{-1})$ as $|x|\to\infty$.
The stationary problem in exterior domains for compressible viscous and
heat-conductive fluids was then studied by Matsumura and Nishida
\cite{MatsumuraNishida1989}.
For the barotropic case, Novotn\'y and Padula
\cite{NovotnyPadula1994,NovotnyPadula1996} established the $L^p$ theory
of stationary solutions for small data in three-dimensional exterior
domains, including the existence, uniqueness, regularity and decay at
spatial infinity. In particular, when the velocity at infinity is zero,
the velocity of the physically reasonable solutions in
\cite{NovotnyPadula1996} is of order $|x|^{-1}$ as $|x|\to\infty$.
We also mention that Padula \cite{Padula1993} treated the isothermal
case by decomposing the velocity into the solenoidal part and the
potential part.

These results show that stationary solutions with slow spatial decay naturally appear in exterior domains. Since a function which is exactly of order $|x|^{-1}$ as $|x|\to\infty$ does not belong to $L^2$, such solutions are not covered by the $H^3$-framework of \cite{MatsumuraNishida1983}. Therefore, it is important to study their stability in a class of initial perturbations which contains functions with the same decay order.
In the whole space $\mathbb R^3$, Shibata and Tanaka
\cite{ShibataTanaka2003,ShibataTanaka2007} proved the existence of
stationary solutions to the barotropic system for small external forces
of general form and their stability with respect to initial disturbances
which are small in $H^3$. They also obtained the rate of convergence
under the additional assumption that the initial disturbance belongs to
$L^{6/5}$. In \cite{Deguchi2024}, the author removed the assumption that
the initial disturbance belongs to $L^2$. More precisely, the external
force is taken in $\dot B^{-3/2}_{2,\infty}\cap\dot H^3$ and the initial
disturbance in $\dot B^{1/2}_{2,\infty}\cap\dot H^3$, and the optimal
decay rates were obtained. Since $|x|^{-1}$ belongs to
$\dot B^{1/2}_{2,\infty}$, the initial disturbance is allowed to have
the same decay order as the velocity of the stationary solution.

Concerning the perturbations of the constant state in exterior domains,
Kobayashi \cite{Kobayashi1997,KobayashiHigher1997} proved the local
energy decay estimates for the linearized system.
Kobayashi and Shibata \cite{KobayashiShibata1999} established the
$L^q$--$L^p$ decay estimates for the linearized system, and obtained the
decay estimates of solutions to the nonlinear problem for small initial
perturbations of the constant state.

We next mention the results on the time-periodic problem. Valli
\cite{Valli1983} obtained time-periodic solutions and stationary
solutions in bounded domains by a stability method. In the whole space
$\mathbb R^n$, the existence and stability of time-periodic solutions
were proved by Ma, Ukai and Yang \cite{MaUkaiYang2010} for $n\ge5$, by
Kagei and Tsuda \cite{KageiTsuda2015} for $n\ge3$ under a symmetry
condition on the external force, and by Tsuda \cite{Tsuda2016} for
$n\ge3$. We also mention that weak time-periodic solutions to the
Navier--Stokes--Fourier system in bounded domains were studied in
\cite{FeireislMuchaNovotnyPokorny2012}. For the Navier--Stokes--Fourier
system in $\mathbb R^3$, the stability of time-periodic solutions was
proved in \cite{Deguchi2026} in the class
$\dot B^{1/2}_{2,\infty}\cap\dot H^k$. For the incompressible
Navier--Stokes equations in exterior domains, Yamazaki
\cite{Yamazaki2000} treated solutions which are bounded in time,
including time-periodic solutions, and proved their stability.

For the heat-conductive system in bounded domains, Novotn\'y and
Padula \cite{NovotnyPadula1993} proved the existence and uniqueness of
stationary solutions for large potential forces and small nonpotential
forces. Concerning the non-stationary problem with inhomogeneous
boundary conditions for the temperature, Chaudhuri and Feireisl
\cite{ChaudhuriFeireisl2022} proved the global existence of weak
solutions and the weak--strong uniqueness under the Dirichlet boundary
conditions for the velocity and the temperature.
Feireisl and Kwon \cite{FeireislKwon2022} proved the ultimate
boundedness of global weak solutions for a class of constitutive laws
with time-dependent Dirichlet data. For external forces and boundary
data independent of time, Basari\'{c}, Feireisl and Mizerov\'{a}
\cite{BasaricFeireislMizerova2023} obtained a conditional regularity
criterion for strong solutions in terms of the amplitudes of the
density, the temperature and the velocity. Abbatiello et al.\
\cite{AbbatielloBasaricChaudhuriFeireisl2026} proved the local
well-posedness for strong solutions and a conditional regularity result
under inhomogeneous Dirichlet--Neumann boundary conditions, assuming
that the material derivative of the velocity vanishes on the boundary.
As a recent study with a boundary condition other than the homogeneous
Dirichlet condition for the temperature, we also mention
\cite{BrandtHieberMaZochling2026}, where a model coupling the
heat-conducting compressible Navier--Stokes equations to moisture dynamics
with phase changes was studied under the Neumann condition for the
temperature.

Let us now explain our results. In this paper, the external force $f$
and the boundary data $\overline\theta-\theta_\infty$ are given for all
$t\in\mathbb R$, and they are not assumed to decay in time. We take a
function $\tilde\eta$ which coincides with
$\overline\theta-\theta_\infty$ on $\partial\Omega$ and vanishes at
spatial infinity, and we call it a lifting. We show after Corollary~\ref{cor:periodic-stationary} that the solution is independent of the choice of $\tilde\eta$.
We prove that if $(f,\tilde\eta)$ is sufficiently small uniformly in
time in the norm defined below, then there exists a strong solution
$(\rho_*,v_*,\theta_*)$ defined for all $t\in\mathbb R$, which we call
the \emph{entire solution}. The perturbation of the entire solution from
the constant state, after subtracting the lifting from the temperature,
is bounded in $\dot B^{1/2}_{2,\infty}\cap\dot H_1^4$ uniformly in time.
The entire solution is unique in the class of solutions which are
uniformly small in this sense. We note that the entire solution is
obtained without constructing a stationary solution in advance. If the
given data are independent of time or periodic in time, then the entire
solution is a stationary solution or a time-periodic solution,
respectively; see Corollary~\ref{cor:periodic-stationary}.

We next prove the stability of the entire solution. For the same data $(f,\tilde\eta)$, we solve the initial-boundary value problem for initial perturbations which are sufficiently small in $\dot B^{1/2}_{2,\infty}\cap\dot H_1^4$ and
satisfy the compatibility conditions, and we compare the solution with the entire solution. Since the entire solution is small in this space uniformly in time if the given data are sufficiently small, the class of initial perturbations contains the entire solution itself. In particular, the initial disturbance, that is, the difference between the initial perturbation and the entire solution at the initial time, may have the same size and the same decay order $|x|^{-1}$ at spatial infinity as the entire solution, and it does not necessarily belong to $L^2$.
Theorem~\ref{mainthm} shows that the difference of the two solutions is
bounded uniformly in time by a constant multiple of the norm of the
initial disturbance, and that it decays in
$\dot B^s_{2,\infty}\cap\dot H_1^3$ with $1/2<s<1$ at an algebraic rate.
The decay rate is improved if the initial disturbance belongs to
$\dot B^{s_0}_{2,\infty}$ with some $s_0<1/2$. Since the class of initial perturbations contains the entire solutions, the same estimate is
applicable to any two small solutions with the same data. In fact, the
uniqueness of the entire solution is also proved by this estimate, by
letting the initial time tend to $-\infty$.

We next explain the difficulty of the problem. The energy method of \cite{MatsumuraNishida1983} is based on the $H^3$ norm of the perturbation from the constant state $(\rho_\infty,0,\theta_\infty)$. However, the entire solution, as a perturbation of the constant state, may decay only like $|x|^{-1}$ at spatial infinity, and such a function does not belong to $L^2$. Therefore, the $H^3$-energy method cannot be applied to construct the entire solution. Instead, we use a homogeneous norm which controls the low-frequency part, while we keep the higher-order energy method in order to treat the hyperbolic equation for the density and the boundary terms. Such a slow decay occurs even for stationary solutions. A simple example is given by a special case of the static states in
\cite{Matsumura1984}. Let $\Omega$ be the exterior of the unit ball and
let $f=0$. We consider the ideal gas $P(\rho,\theta)=R\rho\theta$ with a
constant $R>0$, and assume that the heat conductivity
$\kappa=\kappa_0$ is a positive constant. Then, for a constant $a\ne0$
such that $|a|$ is sufficiently small,
\[
 (\rho,v,\theta)(x)
 =\left(
 \frac{\rho_\infty\theta_\infty}{\theta_\infty+a/|x|},
 \ 0,\ \theta_\infty+\frac{a}{|x|}
 \right),\qquad |x|>1,
\]
is a stationary solution of \eqref{eq}--\eqref{eq:farfield} with the
boundary temperature $\overline\theta=\theta_\infty+a$.
Indeed, $P(\rho,\theta)=R\rho_\infty\theta_\infty$ is a constant and
$\Delta\theta=0$, while the convective terms, the viscous stress and the
dissipation function vanish because $v=0$. Moreover, we have
\[
 \rho-\rho_\infty=-\frac{\rho_\infty a}{\theta_\infty|x|+a},
 \qquad \theta-\theta_\infty=\frac{a}{|x|}.
\]
Thus both $\rho-\rho_\infty$ and $\theta-\theta_\infty$ are exactly of
order $|x|^{-1}$ as $|x|\to\infty$. We note that
\[
 |x|^{-1}\in
 \dot B^{1/2}_{2,\infty}(\{|x|>1\})
 \cap\dot H_1^4(\{|x|>1\}),
 \qquad |x|^{-1}\notin L^2(\{|x|>1\}).
\]

The present paper extends the framework of
\cite{Deguchi2024,Deguchi2026} to the exterior domain with a
time-dependent boundary temperature. As in
\cite{Deguchi2024,Deguchi2026}, the low-frequency part of the solution
is controlled in $\dot B^{1/2}_{2,\infty}$, and the derivatives of order
from one to four are controlled in $L^2$. The following two points are specific to the
problem in the exterior domain. First, the linear estimates in the whole
space are based on the Fourier transform. In the exterior domain, we use
the local energy decay estimate of Kobayashi \cite{Kobayashi1997} near
the boundary, combined with a cut-off argument as in
\cite{KobayashiShibata1999}. Second, the higher-order energy estimates of \cite{MatsumuraNishida1983}, in
which the boundary is taken into account, have to be closed in the
homogeneous norms. Furthermore, we do not assume the periodicity of the
given data in time. Since the given data are only bounded in time, we
need an a priori estimate in $\dot B^{1/2}_{2,\infty}\cap\dot H_1^4$
which is uniform in time.

Homogeneous Besov spaces on exterior domains defined by restriction were used by Danchin and Mucha \cite{DanchinMucha2013}. We also refer to
Gaudin \cite{Gaudin2024} for a systematic study on the half-space. For
the heat equation in exterior domains with the Dirichlet boundary
condition, the maximal regularity estimates of $L^1$-in-time type in
$\dot B^s_{p,1}$ with $-1+1/p<s<1/p$ were established in
\cite{DanchinMucha2013}. The estimate which we need in this paper
is of a different type. Namely, the solution of the linearized
compressible system has to be estimated in $\dot B^{1/2}_{2,\infty}$
uniformly in time by the supremum in time of the norm of the source term
in $\dot B^{-3/2}_{2,\infty}$. Such a gain of two derivatives in
$L^\infty$ in time is related to the fact that the third index is
$\infty$. We note that $r=\infty$ is also the only index for which
$|x|^{-1}\in\dot B^{1/2}_{2,r}$ holds. We obtain this estimate by
combining the local energy decay near the boundary with the Fourier
analysis far from the boundary.

Before stating our main results, we introduce some notation and function
spaces. Let $\tilde\eta=\tilde\eta(t,x)$ be a lifting of the boundary
data, that is, a function satisfying
\begin{equation}\label{eq:lifting}
 \tilde\eta|_{\partial\Omega}=\overline\theta-\theta_\infty,
 \qquad \tilde\eta(t,x)\to0\quad(|x|\to\infty).
\end{equation}
We introduce the perturbation
\begin{equation}\label{eq:perturbation}
 U=(\sigma,v,\eta):=(\rho-\rho_\infty,v,
      \theta-\theta_\infty-\tilde\eta).
\end{equation}
Then we have $v|_{\partial\Omega}=\eta|_{\partial\Omega}=0$.
For a Banach space $X$ and an interval $\mathcal I\subset\mathbb R$,
we denote by $C_b(\mathcal I;X)$ the space of all bounded continuous
functions on $\mathcal I$ with values in $X$.
The homogeneous Besov spaces $\dot B^s_{2,r}(\Omega)$ are defined by
restriction from $\mathbb R^3$ in Section~\ref{sec:spaces}. We denote by
$\dot H^1_0(\Omega)$ the closure of $C_c^\infty(\Omega)$ in the
homogeneous $H^1$ norm, and by $\dot H^k_1(\Omega)$, $k\ge1$, the
homogeneous space of functions $u$ satisfying
$\nabla^j u\in L^2(\Omega)$ for $1\le j\le k$, equipped with the norm
$\sum_{j=1}^k\|\nabla^j u\|_{L^2}$. Here the canonical representative of
$u$ is fixed by the condition $u\in\dot H^1(\Omega)$.
Unless otherwise stated, function spaces and norms with respect to the
space variable are those on $\Omega$; for example,
$\|u\|_p=\|u\|_{L^p(\Omega)}$.
We write $A\lesssim B$ if $A\le CB$ holds with a constant $C$ which is
independent of the functions to be estimated and of the length of the
time interval. The constant $C$ may depend on $\Omega$, on the
constitutive functions and the reference state
$(\rho_\infty,\theta_\infty)$ (in Section~\ref{sec:linear}, on the
coefficients of the linear system), and on the indices of the function
spaces. When $C$ depends on other quantities, or when we emphasize the
dependence on an index, we use subscripts such as $A\lesssim_kB$ and
$A\lesssim_RB$. We also write $A\simeq B$ if $A\lesssim B$ and
$B\lesssim A$.

For an interval $\mathcal I\subset\mathbb R$, we denote by
$\mathcal X_{4,\mathcal I}$ the set of all $U=(\sigma,v,\eta)$
satisfying
\begin{align*}
 &U\in C_b(\mathcal I;\dot B^{1/2}_{2,\infty}\cap\dot H_1^4),
 &&(v,\eta)\in C_b(\mathcal I;\dot H^1_0)
     \cap L^2_{\mathrm{loc}}(\mathcal I;\dot H^5_1),\\
 &\partial_tU\in C_b(\mathcal I;H^2)
     \cap L^2_{\mathrm{loc}}(\mathcal I;H^3),
 &&\partial_t^2U\in C_b(\mathcal I;L^2)
     \cap L^2_{\mathrm{loc}}(\mathcal I;H^1).
\end{align*}
We define the norm of $U\in\mathcal X_{4,\mathcal I}$ by
\[
 \|U\|_{\mathcal X_{4,\mathcal I}}
 :=\|U\|_{L^\infty(\mathcal I;\dot B^{1/2}_{2,\infty}\cap\dot H_1^4)}
  +\|\partial_tU\|_{L^\infty(\mathcal I;H^2)}
  +\|\partial_t^2U\|_{L^\infty(\mathcal I;L^2)}.
\]
We note that the conditions in $L^2_{\mathrm{loc}}$ are included in the
definition of $\mathcal X_{4,\mathcal I}$, but they are not controlled by
$\|U\|_{\mathcal X_{4,\mathcal I}}$. For the given data, we denote by
$\mathcal Y_{4,\mathcal I}$ the set of all $(f,\tilde\eta)$ satisfying
\begin{align*}
 &(f,\partial_t\tilde\eta)\in
   C_b(\mathcal I;\dot B^{-3/2}_{2,\infty}\cap H^3),
 &&\tilde\eta\in C_b(\mathcal I;\dot B^{1/2}_{2,\infty}\cap\dot H^5_1),\\
 &(\partial_tf,\partial_t^2\tilde\eta)\in C_b(\mathcal I;H^1),
 &&(\partial_t^2f,\partial_t^3\tilde\eta)\in C_b(\mathcal I;\dot H^{-1}),
\end{align*}
equipped with the norm
\begin{align*}
 \|(f,\tilde\eta)\|_{\mathcal Y_{4,\mathcal I}}
 :={}&\|(f,\partial_t\tilde\eta)\|_{L^\infty(\mathcal I;
               \dot B^{-3/2}_{2,\infty}\cap H^3)}
  +\|\tilde\eta\|_{L^\infty(\mathcal I;
               \dot B^{1/2}_{2,\infty}\cap\dot H^5_1)}\\
 &+\|(\partial_tf,\partial_t^2\tilde\eta)\|_{L^\infty(\mathcal I;H^1)}
  +\|(\partial_t^2f,\partial_t^3\tilde\eta)\|_{
               L^\infty(\mathcal I;\dot H^{-1})}.
\end{align*}
Here $\dot H^{-1}(\Omega)$ denotes the dual space of
$\dot H^1_0(\Omega)$; see Section~\ref{sec:spaces}. We write
$\mathcal X_4:=\mathcal X_{4,\mathbb R}$ and
$\mathcal Y_4:=\mathcal Y_{4,\mathbb R}$, and, for $0<T\le\infty$,
$\mathcal X_{4,T}:=\mathcal X_{4,[0,T)}$ and
$\mathcal Y_{4,T}:=\mathcal Y_{4,[0,T)}$. The corresponding spaces for
general $k\ge3$, which are used in the proofs, are defined in
Section~\ref{sec:local}.
We say that the initial data satisfy the $r$-th order compatibility
conditions if the traces of $\partial_t^j(v,\eta)(0)$ on
$\partial\Omega$ vanish for $0\le j\le r$, where
$\partial_t^j(v,\eta)(0)$ are computed successively from \eqref{eq}.
The precise formulation is given in \eqref{compaticondi} below.

Let us state our main results.

\begin{thm}\label{mainthm}
 There exist positive constants $\delta_0$ and $\varepsilon_0$ such that
 the following assertions hold.
 Assume that $(f,\tilde\eta)\in\mathcal Y_4$ satisfies
 \begin{equation}\label{eq:main-data}
  \|(f,\tilde\eta)\|_{\mathcal Y_4}\le\delta_0.
 \end{equation}
 \begin{enumerate}
 \item[\textup{(i)}] \emph{Existence and uniqueness of the entire solution.}
 The problem \eqref{eq}--\eqref{eq:boundary} has a solution
 $(\rho_*,v_*,\theta_*)$ on $\mathbb R\times\Omega$ such that the
 perturbation
 \[
 U_*=(\rho_*-\rho_\infty,v_*,
       \theta_*-\theta_\infty-\tilde\eta)
 \]
 belongs to $\mathcal X_4$ and satisfies
 \begin{equation}\label{eq:main-starbound}
  \|U_*\|_{\mathcal X_4}\lesssim
       \|(f,\tilde\eta)\|_{\mathcal Y_4}.
 \end{equation}
 Moreover, this solution is unique in the class of solutions with the
 same data whose perturbations $U$ belong to $\mathcal X_4$ and satisfy
 $\|U\|_{\mathcal X_4}\le\varepsilon_0$.
 \item[\textup{(ii)}] \emph{Asymptotic stability.}
 Let $U_0=(\sigma_0,v_0,\eta_0)\in
 \dot B^{1/2}_{2,\infty}\cap\dot H^4_1$ satisfy the first-order
 compatibility conditions and
 \[
 \|U_0\|_{\dot B^{1/2}_{2,\infty}\cap\dot H_1^4}\le\delta_0.
 \]
 Then the initial-boundary value problem with $U(0)=U_0$ has a unique
 global solution whose perturbation $U$ belongs to
 $\mathcal X_{4,\infty}$, and the estimate
 \begin{equation}\label{eq:main-global}
  \|U\|_{\mathcal X_{4,\infty}}\lesssim
   \|U_0\|_{\dot B^{1/2}_{2,\infty}\cap\dot H^4_1}
    +\|(f,\tilde\eta)\|_{\mathcal Y_4}
 \end{equation}
 holds. Furthermore, for any $s_0,s\in\mathbb R$ satisfying
 $-3/2<s_0\le1/2\le s<1$, there exists a constant
 $\delta_1=\delta_1(s_0,s)\in(0,\delta_0]$ such that if
 \[
  \|(f,\tilde\eta)\|_{\mathcal Y_4}
  +\|U_0\|_{\dot B^{1/2}_{2,\infty}\cap\dot H_1^4}\le\delta_1
  \qquad\text{and}\qquad
  U_0-U_*(0)\in\dot B^{s_0}_{2,\infty},
 \]
 then
 \begin{align}\label{main-decay}
 &\|U(t)-U_*(t)\|_{\dot B^s_{2,\infty}\cap\dot H_1^3}\notag\\
 &\quad\lesssim_{s_0,s}(1+t)^{-(s-s_0)/2}
  \|U_0-U_*(0)\|_{\dot B^{s_0}_{2,\infty}\cap\dot H_1^3},
  \qquad t\ge0.
 \end{align}
 \end{enumerate}
\end{thm}

\begin{cor}\label{cor:periodic-stationary}
 Let the assumptions of Theorem~\ref{mainthm}\textup{(i)} be satisfied.
 \begin{enumerate}
 \item[\textup{(i)}]
 If $f$ and $\tilde\eta$ are periodic in time with a common period
 $T>0$, then the problem \eqref{eq}--\eqref{eq:boundary} has a
 time-periodic solution $(\rho_*,v_*,\theta_*)$ with period $T$.
 \item[\textup{(ii)}]
 If $f$ and $\tilde\eta$ are independent of time, then the problem
 \eqref{eq}--\eqref{eq:boundary} has a stationary solution
 $(\rho_s,v_s,\theta_s)$.
 \end{enumerate}
 In both cases, the perturbation belongs to $\mathcal X_4$ and satisfies
 the estimate in Theorem~\ref{mainthm}\textup{(i)}, and the solution is
 unique in the class stated there.
\end{cor}

We emphasize that, in Theorem~\ref{mainthm}\textup{(ii)}, the
initial perturbation $U_0$ is taken from the space
$\dot B^{1/2}_{2,\infty}\cap\dot H^4_1$, to which $U_*(t)$ belongs for every $t$. Hence the class of initial perturbations contains the entire solution itself. 

We next mention the lifting. The assumptions of Theorem~\ref{mainthm} are stated in terms of the lifting $\tilde\eta$ instead of the boundary temperature $\overline\theta$. Namely, we consider the boundary temperatures which admit a lifting $\tilde\eta$ satisfying \eqref{eq:lifting} and $\|(f,\tilde\eta)\|_{\mathcal Y_4}\le\delta_0$.

The solutions in Theorem~\ref{mainthm} are independent of the choice of the lifting. To see this, let $\tilde\eta_1$ and
$\tilde\eta_2$ be two liftings of the same boundary temperature
satisfying $\|(f,\tilde\eta_i)\|_{\mathcal Y_4}\le\delta_0$ for $i=1,2$,
and let $U_{*,i}$ be the corresponding perturbations. We set
$d:=\tilde\eta_1-\tilde\eta_2$. Then $d$ vanishes on $\partial\Omega$,
and it follows from the definitions of $\mathcal X_4$ and $\mathcal Y_4$
that $(0,0,d)\in\mathcal X_4$ and
$\|(0,0,d)\|_{\mathcal X_4}\lesssim\delta_0$. We note that
$U_{*,1}+(0,0,d)$ is the perturbation, with respect to $\tilde\eta_2$,
of the solution corresponding to $\tilde\eta_1$. Therefore, taking
$\delta_0$ smaller if necessary, we obtain $U_{*,1}+(0,0,d)=U_{*,2}$ by
the uniqueness in Theorem~\ref{mainthm}\textup{(i)}. This means that the
two solutions $(\rho_*,v_*,\theta_*)$ coincide. The same argument is
valid for the solution of the initial-boundary value problem.

We also mention the condition $f\in\dot B^{-3/2}_{2,\infty}$, which is a
restriction on the low-frequency part of the external force. This
condition is satisfied if $f\in L^1(\Omega)$, or if $f=\dive F$ with
$|F(x)|\lesssim(1+|x|)^{-2}$. 

We next explain the outline of the proof of Theorem~\ref{mainthm}. In order to derive the low-frequency estimate, we rewrite the nondivergence terms in the equations into divergence form. For this purpose, we use the momentum $m=\rho v$ instead of the velocity, and we combine the balance laws of the internal energy and the kinetic energy. Namely, we use the modified energy function
\[
 \mathscr E(\rho,v,\theta)
 :=\frac12\rho|v|^2+\rho e(\rho,\theta)
   -\rho_\infty e_\infty-h_\infty(\rho-\rho_\infty).
\]
Here $e_\infty=e(\rho_\infty,\theta_\infty)$, and
$h_\infty=e_\infty+\rho_\infty\partial_\rho
 e(\rho_\infty,\theta_\infty)$ is the derivative of $\rho e$ with
respect to $\rho$ at $(\rho_\infty,\theta_\infty)$. By the Taylor
formula, we have
\[
 \mathscr E=\rho_\infty c_\infty(\theta-\theta_\infty)+\mathscr R,
 \qquad
 \mathscr R=O\bigl(|\sigma|^2+|\theta-\theta_\infty|^2+|v|^2\bigr),
\]
where $c_\infty=c_V(\rho_\infty,\theta_\infty)$.

In the equation for $\mathscr E$, the viscous heating and the work done
by the viscous stress are written in divergence form by the identity
\[
 \Psi+v\cdot\dive\mathbb S=\dive(\mathbb S v).
\]
Therefore, if the flux $\mathbb S v$ is estimated in
$\dot B^{-1/2}_{2,\infty}$, then the viscous term is estimated in
$\dot B^{-3/2}_{2,\infty}$, which is the space required for the source
term in the low-frequency linear estimate.

Since $\mathscr E$ does not vanish on $\partial\Omega$, a further
modification is needed. Since $\theta-\theta_\infty=\tilde\eta$ on
$\partial\Omega$, the linear part of the boundary value is removed by
subtracting $\rho_\infty c_\infty\tilde\eta$, but a quadratic term
still remains. We fix a function $\chi_b\in C_c^\infty(\mathbb R^3)$
such that $\chi_b=1$ near $\partial\Omega$, and set
\[
 \begin{aligned}
  \mathscr R_b
    &:=\mathscr E(\rho,0,\theta_\infty+\tilde\eta)
       -\rho_\infty c_\infty\tilde\eta,\\
  W&:=\mathscr E-\rho_\infty c_\infty\tilde\eta-\chi_b\mathscr R_b
     =\rho_\infty c_\infty\eta+\mathscr R-\chi_b\mathscr R_b.
 \end{aligned}
\]
Since $v=\eta=0$ on $\partial\Omega$, we have
$\mathscr E-\rho_\infty c_\infty\tilde\eta=\mathscr R_b$ on
$\partial\Omega$. Since $\chi_b=1$ there, we obtain
$W|_{\partial\Omega}=0$.

Furthermore, in order to include the lifting in the linear part of the
pressure, we set
\[
 \widehat\sigma
   :=\sigma+\frac{P_{\theta,\infty}}{P_{\rho,\infty}}\tilde\eta,
\]
where $P_{\rho,\infty}$ and $P_{\theta,\infty}$ denote the derivatives
of the pressure at $(\rho_\infty,\theta_\infty)$.
Then, after a rescaling by constants, the linear part of the system for
$(\widehat\sigma,m,W)$ coincides with the linear operator studied in
Section~\ref{sec:linear}. The equation for $\widehat\sigma$ has the
source term
$(P_{\theta,\infty}/P_{\rho,\infty})\partial_t\tilde\eta$.
For this reason, $\partial_t\tilde\eta$ is assumed to belong to
$\dot B^{-3/2}_{2,\infty}$ in the definition of $\mathcal Y_4$.

The linear estimate is proved by a cut-off argument, in which the
solution is decomposed into the part near the boundary and the part far from the boundary. This decomposition is inspired by that in Kobayashi and Shibata \cite{KobayashiShibata1999}. Near the boundary, we use the local energy decay
estimates of \cite{Kobayashi1997}. In order to apply them, we add a
correction term with compact support to the density so that the
zero-mass condition is satisfied. The part far from the boundary is
treated by the Fourier analysis. In the estimate of the Duhamel
integral, the energy estimate is used on the time interval near the
present time, and the local decay estimate, which is integrable in time,
is used on the remaining interval. The dyadic estimates for the part far
from the boundary give the gain from $\dot B^{-3/2}_{2,\infty}$ to
$\dot B^{1/2}_{2,\infty}$ in the low-frequency part. Combining these
estimates with the estimates in the Sobolev spaces, we obtain
Proposition~\ref{lowdecayprop}, where the constants are independent of
the length of the time interval.

The nonlinear terms are estimated by the product estimate
\[
 \|fg\|_{\dot B^{-1/2}_{2,\infty}}
 \lesssim
 \|f\|_{\dot B^{1/2}_{2,\infty}}
 \|g\|_{\dot B^{1/2}_{2,\infty}}
\]
and the multiplier estimate
\[
 \|ab\|_{\dot B^{s}_{2,\infty}}
 \lesssim\|a\|_{\dot B^{3/2}_{2,1}}\|b\|_{\dot B^{s}_{2,\infty}},
 \qquad -\tfrac32\le s<\tfrac32,
\]
in Lemma~\ref{bilem}, together with the embedding
$\dot H_1^2(\Omega)\hookrightarrow\dot B^{3/2}_{2,1}(\Omega)$ in
Corollary~\ref{cor:critical-multiplier-norm}, by which the norm of the
coefficients in $\dot B^{3/2}_{2,1}$ is bounded by the energy norm.
Combining these estimates with the linear estimate in
Proposition~\ref{lowdecayprop}, we obtain the low-order estimate in
Proposition~\ref{lowapriprop}.

The higher-order estimates are obtained by adapting the energy method of
Matsumura and Nishida \cite{MatsumuraNishida1983} to the homogeneous
norms. The equation for the density is treated as a transport equation.
We derive the energy estimates for the tangential derivatives and the
interior estimates, and then recover the normal derivatives near the
boundary. The dissipation of the density is obtained from the coupling
with the momentum equation. The velocity and the temperature are
estimated by the elliptic estimates and by the parabolic equations
differentiated in time. For the derivatives of fourth order, the source
terms with the highest-order time derivatives are treated in
$L^2_{\mathrm{loc},t}\dot H^{-1}_x$.
We set $D_T=\|(f,\tilde\eta)\|_{\mathcal Y_{4,T}}$. Absorbing the terms
with small coefficients, we obtain an energy $E_4$, which is equivalent to $\|U\|_{\dot H^4_1}^2+\|\partial_tU\|_{H^2}^2+\|\partial_t^2U\|_{L^2}^2$ up to terms of the given data (see Proposition~\ref{energyprop}), and which satisfies an inequality of the form
\[
 \frac{d}{dt}E_4+cE_4
 \le C\|\nabla U\|_2^2+CD_T^2,
 \qquad c>0,
\]
for almost every $t\in(0,T)$. Proposition~\ref{highapriprop} then
follows from Gr\"onwall's inequality and this equivalence.

Let $A_0=\|U_0\|_{\dot B^{1/2}_{2,\infty}\cap\dot H_1^4}$ and assume
that $\|U\|_{\mathcal X_{4,T}}+D_T\le\delta$. Then the above two
estimates give
\begin{align*}
 \|U\|_{L^\infty(0,T;\dot B^{1/2}_{2,\infty}\cap\dot H^1)}
 &\le C\bigl(A_0+D_T+\delta\|U\|_{\mathcal X_{4,T}}\bigr),\\
 \|U\|_{L^\infty(0,T;\dot H_1^4)}
 +\sum_{j=1}^{2}\|\partial_t^jU\|_{L^\infty(0,T;H^{4-2j})}
 &\le C\bigl(A_0+D_T+\|U\|_{L^\infty(0,T;\dot H^1)}\bigr),
\end{align*}
where $C$ is a constant independent of $T$. Adding these inequalities
and taking $\delta$ sufficiently small, we obtain
$\|U\|_{\mathcal X_{4,T}}\le C(A_0+D_T)$. By this a priori estimate and
the local existence theorem, the solution is extended globally in time.

The entire solution is constructed as the limit of solutions of
initial-boundary value problems, following the stability method of
Valli \cite{Valli1983}. For each $n\ge1$, we solve the problem for
$t\ge-n$ with zero initial perturbation at $t=-n$. Here the given data
are modified on the time interval $[-n,-n+1]$ so that the compatibility
conditions are satisfied at $t=-n$, and they are not changed for
$t\ge-n+1$. By the uniform estimates and the decay estimate for the
difference of two solutions, these solutions form a Cauchy sequence on
every compact time interval as $n\to\infty$. The regularity of the limit
in $\mathcal X_4$ is recovered by the local existence and uniqueness
theorem. The uniqueness of the entire solution is proved by the same
estimate for the difference, by letting the initial time tend to
$-\infty$. The asymptotic stability is also obtained from this estimate,
by comparing two solutions for $t\ge0$.

The outline of this paper is as follows. In Section~\ref{sec:spaces}, we
introduce the homogeneous function spaces on the exterior domain and
collect the estimates in these spaces. In Section~\ref{sec:local}, we
prove the local existence of solutions. Section~\ref{sec:linear} is
devoted to the decay estimates and the energy estimates for the
linearized problem. In Section~\ref{sec:global}, we derive the global
estimates and the decay estimate for the difference of two solutions,
and we prove Theorem~\ref{mainthm} and
Corollary~\ref{cor:periodic-stationary}.

\section{Homogeneous function spaces on an exterior domain}\label{sec:spaces}
We collect the extension, product, and interpolation estimates used below.
Intersection norms are sums of the component norms.

We follow \cite{BahouriCheminDanchin2011} for homogeneous Besov spaces
on $\mathbb R^3$. Let $\mathcal S'(\mathbb R^3)$ be the tempered
distributions, and choose a radial $\chi\in C_c^\infty(\mathbb R^3)$ with
\[
    0\leq \chi\leq 1,\qquad
    \chi(\xi)=1 \quad \text{for } |\xi|\leq \frac{3}{4},
    \qquad
    \chi(\xi)=0 \quad \text{for } |\xi|\geq \frac{4}{3},
\]
and set
\[
    \varphi(\xi):=\chi(\xi/2)-\chi(\xi).
\]
Then
\[
    \operatorname{supp}\varphi
    \subset
    \left\{\xi\in\mathbb{R}^3:
        \frac{3}{4}\leq |\xi|\leq \frac{8}{3}
    \right\},
    \qquad
    \sum_{j\in\mathbb{Z}}\varphi(2^{-j}\xi)=1
    \quad \text{for } \xi\neq 0.
\]
For $j\in\mathbb Z$, define
\[
    \dot{\Delta}_j u
    :=\mathcal{F}^{-1}
        \bigl[\varphi(2^{-j}\cdot)\mathcal{F}u\bigr],
    \qquad
    \dot{S}_j u
    :=\mathcal{F}^{-1}
        \bigl[\chi(2^{-j}\cdot)\mathcal{F}u\bigr],
\]
where $\mathcal{F}$ denotes the Fourier transform.
We introduce the space
\[
    \mathcal{S}'_h(\mathbb{R}^3)
    :=
    \{
        u\in\mathcal{S}'(\mathbb{R}^3):
        \lim_{j\to-\infty}
        \|\dot{S}_j u\|_{L^\infty(\mathbb{R}^3)}=0
    \}.
\]
For every $u\in\mathcal{S}'_h(\mathbb{R}^3)$, the homogeneous
Littlewood--Paley decomposition
\[
    u=\sum_{j\in\mathbb{Z}}\dot{\Delta}_j u
\]
holds in $\mathcal{S}'(\mathbb{R}^3)$.

For $s\in\mathbb{R}$ and $1\leq p,r\leq\infty$, the homogeneous Besov space $\dot{B}^s_{p,r}(\mathbb{R}^3)$ is defined by
\[
    \dot{B}^s_{p,r}(\mathbb{R}^3)
    :=
    \{
        u\in\mathcal{S}'_h(\mathbb{R}^3):
        \|u\|_{\dot{B}^s_{p,r}(\mathbb{R}^3)}<\infty
    \},
\]
where
\[
    \|u\|_{\dot{B}^s_{p,r}(\mathbb{R}^3)}
    :=
    \|
        (
            2^{js}\|\dot{\Delta}_j u\|_{L^p(\mathbb{R}^3)}
        )_{j\in\mathbb{Z}}
    \|_{\ell^r(\mathbb{Z})}.
\]
Moreover, $\dot{B}^s_{p,r}(\mathbb{R}^3)$ is a Banach space whenever
\begin{equation}\label{banachrange}
    s<\frac{3}{p}
    \qquad\text{or}\qquad
    s=\frac{3}{p}\ \text{and}\ r=1.
\end{equation}

As in \cite{DanchinMucha2013}, we define the homogeneous Besov spaces on $\Omega$ by restriction; see \cite{Triebel1983} for function spaces on domains defined by restriction in the inhomogeneous case, and \cite{Gaudin2024} for homogeneous spaces on the half-space.
\begin{defi}
    Let $s\in\R$ and $1\leq p,r\leq \infty$. The homogeneous Besov space on $\Omega$ is given by 
    \[
        \dot{B}^s_{p,r}(\Omega)
        :=
        \{
            u\in\mathcal{D}'(\Omega):
            u=\tilde u|_{\Omega}
            \text{ for some }
            \tilde u\in\dot{B}^s_{p,r}(\mathbb{R}^3)
        \},
    \]
    equipped with the quotient norm
    \[
        \|u\|_{\dot{B}^s_{p,r}(\Omega)}
        :=
        \inf_{\substack{
            \tilde u\in\dot{B}^s_{p,r}(\mathbb{R}^3)\\
            \tilde u|_{\Omega}=u
        }}
        \|\tilde u\|_{\dot{B}^s_{p,r}(\mathbb{R}^3)}.
    \]
    In particular, the homogeneous Sobolev space on $\Omega$ is defined by
    $\dot{H}^s(\Omega):=\dot{B}^s_{2,2}(\Omega)$.
    For each integer $k\ge1$, we define the derivative-based space
    \begin{align}
       \dot H_1^k(\Omega)
       :=\left\{u\in\dot H^1(\Omega):
          \nabla^j u\in L^2(\Omega),\quad 2\le j\le k\right\},
    \end{align}
    equipped with the norm $\sum_{j=1}^k\|\nabla^j u\|_{L^2(\Omega)}$.
    The convention at $k=1$ is $\dot H_1^1=\dot H^1$.
    The space $\dot H_1^k(\mathbb R^3)$ is defined in the same way, with
    $\Omega$ replaced by $\mathbb R^3$.
\end{defi}

The dual of the zero-trace space $\dot H^1_0(\Omega)$ is the restriction
space $\dot H^{-1}(\Omega)$, with equivalent norms: zero extension is
an isometry into $\dot H^1(\mathbb R^3)$, and dual restriction is onto
by Hahn--Banach. We use this duality for the highest even-order data norm.
We also write $H^{-1}(\Omega)$ for the dual of $H^1_0(\Omega)$. Since
$C_c^\infty(\Omega)$ is dense in $H^1_0(\Omega)$ and in
$\dot H^1_0(\Omega)$, and $H^1_0(\Omega)\hookrightarrow\dot H^1_0(\Omega)$,
we have $\dot H^{-1}(\Omega)\hookrightarrow H^{-1}(\Omega)$.

\begin{prop}    
    Let $s\in\R$ and $1\leq p,r\leq \infty$ satisfy \eqref{banachrange}. Then $\dot{B}_{p,r}^s$ is a Banach space.
\end{prop}
\begin{proof}
    Under \eqref{banachrange},
    \[
        N:=\{u\in\dot{B}^s_{p,r}(\R^3):u|_{\Omega}=0\}
    \]
    is a closed subspace of the Banach space
    $\dot{B}^s_{p,r}(\R^3)$.
    The quotient norm makes restriction an isometric isomorphism
    \[
        \dot{B}^s_{p,r}(\R^3)/N
        \simeq
        \dot{B}^s_{p,r}.
    \]
    Hence the restriction space is Banach.
\end{proof}
\begin{prop}\label{fatou}
Let $1\le p,r\le\infty$ and $s<3/p$. If
$(u_n)$ is bounded in $\dot B^s_{p,r}(\Omega)$ and
$u_n\to u$ in $\mathcal D'(\Omega)$, then
\[
 u\in\dot B^s_{p,r}(\Omega),\qquad
 \|u\|_{\dot B^s_{p,r}(\Omega)}
 \le\liminf_{n\to\infty}\|u_n\|_{\dot B^s_{p,r}(\Omega)}.
\]
\end{prop}
\begin{proof}
Pass to a subsequence for which the norms tend to their lower limit
$L$, and choose extensions $v_n$ with
$\|v_n\|_{\dot B^s_{p,r}(\mathbb R^3)}
\le\|u_n\|_{\dot B^s_{p,r}(\Omega)}+1/n$.
Put $a=3/p-s>0$ and let $M$ bound their norms.
Bernstein's inequalities and diagonal extraction give locally uniform
convergence $\dot\Delta_jv_n\to g_j$ for each $j$, with smooth limits.
Their $L^p(\mathbb R^3)$ norms are lower semicontinuous, including at $p=1,\infty$.

The low-frequency tails satisfy
\[
 \sum_{j<J}\|\dot\Delta_jv_n\|_{L^\infty(\mathbb R^3)}
 \le CM\sum_{j<J}2^{ja}\le C_aM2^{Ja}.
\]
For the high-frequency tails, an annular cutoff equal to one on
the support of $\dot\Delta_j$ gives, for sufficiently large $N$
and every $\psi\in\mathcal S(\mathbb R^3)$,
\[
 |\langle\dot\Delta_jv_n,\psi\rangle|
 \le C_{N,\psi}M2^{-j(N+s)},\qquad j\ge0.
\]
Thus the tails converge uniformly in $n$ against every
$\psi\in\mathcal S(\mathbb R^3)$, so $v_n\to v:=\sum_jg_j$ in $\mathcal S'(\mathbb R^3)$
and $\dot\Delta_jv=g_j$.
Fatou's lemma for the sequence norm gives
$\|v\|_{\dot B^s_{p,r}(\mathbb R^3)}\le L$.
The same low-frequency estimate gives
$\|\dot S_Jv\|_{L^\infty(\mathbb R^3)}\le C M2^{Ja}\to0$ as $J\to-\infty$,
so $v$ belongs to the specified realization $\mathcal S'_h(\mathbb R^3)$.
Since $v|_\Omega=u$, the quotient norm proves the assertion.
\end{proof}

\begin{rem}
At $s=3/p$, $r=1$, completeness does not imply the preceding
Fatou property in $\mathcal D'$; see
\cite[Theorem~3.1(ii)]{Bourdaud2011}.
For example, choose $\psi\in C_c^\infty(\mathbb R^3)$ equal to
one near the origin and put $u_n(x)=\psi(2^{-n}x)|_\Omega$.
Dyadic scaling bounds $\|u_n\|_{\dot B^{3/p}_{p,1}(\Omega)}$
uniformly, whereas $u_n\to1$ in $\mathcal D'(\Omega)$.
The constant function on $\Omega$ has no extension in
$\mathcal S'_h(\mathbb R^3)$: every such extension would equal
$1+w$ with $w$ supported in the compact obstacle, and
$\dot S_Jw\to0$ uniformly as $J\to-\infty$, while
$\dot S_J1=1$.
\end{rem}

We shall use the following commutator estimate. For $\phi_0=\varphi$ it is
\cite[Lemma~2.100]{BahouriCheminDanchin2011} with $d=3$ and $p=p_1=2$,
combined with the embedding
$\dot B^{3/2}_{2,1}(\mathbb R^3)\hookrightarrow
\dot B^{3/2}_{2,\infty}(\mathbb R^3)\cap L^\infty(\mathbb R^3)$. The proof
given there uses only that the symbol is smooth and supported in an
annulus, so it applies to a general $\phi_0$.
\begin{lem} \label{commu}
    The Fourier multipliers in this lemma act on $\mathbb R^3$.
    Let $-3/2<s<5/2$ and $1\leq r\leq \infty$, and let
    $\phi_0\in C_c^\infty(\mathbb{R}^3)$ be supported in an annulus centered
    at the origin. For $v\in\mathcal{S}'(\mathbb R^3)$ and $j\in\mathbb{Z}$,
    put $\dot\Delta_j^{\phi_0}v:=\mathcal{F}^{-1}\left[ \phi_0(2^{-j}\cdot)\hat{v} \right]$.
    Then
    \begin{align}
        &\left\|\left(2^{js}\|[\dot\Delta_j^{\phi_0},h\partial_k]u\|_{L^2(\mathbb R^3)}\right)_{j\in\mathbb Z}\right\|_{\ell^r(\mathbb Z)}\notag\\
        &\qquad\lesssim_{s,\phi_0}
        \|\nabla h\|_{\dot B^{3/2}_{2,1}(\mathbb R^3)}
        \|u\|_{\dot B^s_{2,r}(\mathbb R^3)}
    \end{align}
    for $1\leq k \leq 3$ and all scalar functions
    $u\in\dot B^s_{2,r}(\mathbb R^3)$ and $h$ with
    $\nabla h\in\dot B^{3/2}_{2,1}(\mathbb R^3)$.
\end{lem}

Extension and paraproduct estimates give the following bounds
\cite{BahouriCheminDanchin2011,DanchinMucha2015}.
\begin{lem} \label{bilem}
    Let $1\leq r,r_1,r_2\leq \infty$ satisfy $1/r=1/r_1+1/r_2$. Then, for any $u\in\dot{B}^{s_1}_{2,r_1}$, $v\in\dot{B}^{s_2}_{2,r_2}$ with $s_1,s_2<3/2$ and $s_1+s_2>0$, we have $uv\in \dot{B}^{s_1+s_2-3/2}_{2,r}$ and
    \begin{align} \label{biesti1}
        \|uv\|_{\dot{B}^{s_1+s_2-\frac{3}{2}}_{2,r}}\lesssim \|u\|_{\dot{B}^{s_1}_{2,r_1}}\|v\|_{\dot{B}^{s_2}_{2,r_2}}.
    \end{align}
    If $s_1\leq 3/2$, $s_2<3/2$ and $s_1+s_2\geq 0$, then we obtain $uv\in \dot{B}^{s_1+s_2-\frac{3}{2}}_{2,\infty}$ and 
    \begin{align} \label{biesti2}
        \|uv\|_{\dot{B}^{s_1+s_2-\frac{3}{2}}_{2,\infty}}\lesssim \|u\|_{\dot{B}^{s_1}_{2,1}}\|v\|_{\dot{B}^{s_2}_{2,\infty}}.
    \end{align}
\end{lem}

\begin{proof}
 On $\mathbb R^3$, for positive total regularity, Bony's decomposition
 $ab=T_a b+T_b a+R(a,b)$ and dyadic convolution give
 \eqref{biesti1} \cite{BahouriCheminDanchin2011}.
 At the endpoint used below,
 \begin{equation}\label{eq:critical-endpoint-multiplier}
 \|ab\|_{\dot B^{-3/2}_{2,\infty}(\mathbb R^3)}
 \lesssim \|a\|_{\dot B^{3/2}_{2,1}(\mathbb R^3)}
             \|b\|_{\dot B^{-3/2}_{2,\infty}(\mathbb R^3)}.
 \end{equation}
 Put $a_j=2^{3j/2}\|\dot\Delta_j a\|_{L^2(\mathbb R^3)}$ and
 $b_j=2^{-3j/2}\|\dot\Delta_j b\|_{L^2(\mathbb R^3)}$, so that
 $A:=\sum_j a_j$ and $B:=\sup_j b_j$ are the corresponding norms.
 Bernstein's inequality gives
 \begin{align*}
 \|\dot S_{j-1}a\|_{L^\infty(\mathbb R^3)}&\lesssim A,\\
 \|\dot S_{j-1}b\|_{L^\infty(\mathbb R^3)}
   &\lesssim\sum_{k<j}2^{3k}b_k\lesssim 2^{3j}B.
 \end{align*}
 Annular localization of the paraproducts gives
 \begin{align*}
 \|T_ab\|_{\dot B^{-3/2}_{2,\infty}(\mathbb R^3)}&\lesssim AB,\\
 \|T_ba\|_{\dot B^{-3/2}_{2,\infty}(\mathbb R^3)}&\lesssim AB.
 \end{align*}
 The remainder involves $k\ge j-C$, so Bernstein's
 $L^1(\mathbb R^3)$--$L^2(\mathbb R^3)$ estimate gives
 \begin{align*}
 2^{-3j/2}\|\dot\Delta_jR(a,b)\|_{L^2(\mathbb R^3)}
 &\lesssim \sum_{k\ge j-C}
         \|\dot\Delta_k a\|_{L^2(\mathbb R^3)}
         \|\widetilde\Delta_k b\|_{L^2(\mathbb R^3)}
 \lesssim B\sum_{k\ge j-C}a_k\lesssim AB.
 \end{align*}
 This proves \eqref{eq:critical-endpoint-multiplier}.
 The other cases of \eqref{biesti2} use the same decomposition
 with the corresponding weights. At $s_1+s_2=0$, the first factor's
 $\ell^1$ summability controls the high--high remainder.

 Choose nearly optimal whole-space extensions of each factor.
 Their product restricts to the classical product on $\Omega$ whenever
 it is defined; taking infima gives the quotient-space bounds.
 In all endpoint applications below, the constitutive factors and data
 have enough additional Sobolev regularity to define this product.
\end{proof}

\begin{lem}
\label{lem:lorentz-mixed-bridge}
 On the smooth exterior domain $\Omega$ one has
 \begin{align}\label{eq:lorentz-product}
  \|ab\|_{L^2}
   \lesssim\|a\|_{\dot B^{1/2}_{2,\infty}}\|b\|_{\dot H^1},
 \end{align}
 whenever the right-hand side is finite. Moreover, for
 $1/2\le q<1$ and $h\in\dot B^{-3/2}_{2,\infty}\cap H^1$,
 \begin{align}\label{eq:joint-bridge}
  \|h\|_{\dot B^{q-2}_{2,\infty}}
   \lesssim \|h\|_{\dot B^{-3/2}_{2,\infty}}+\|h\|_{H^1}.
 \end{align}
 The constants depend only on $\Omega$ and $q$.
\end{lem}
\begin{proof}

 Take $(s_1,r_1)=(1/2,\infty)$ and $(s_2,r_2)=(1,2)$ in
 \eqref{biesti1}. Since $\dot B^0_{2,2}(\Omega)=L^2(\Omega)$
 with equivalent norms, this proves \eqref{eq:lorentz-product}.

 For \eqref{eq:joint-bridge}, let $h_B$ extend $h$ in
 $\dot B^{-3/2}_{2,\infty}(\mathbb R^3)$ and let
 $h_H\in H^1(\mathbb R^3)$ be a standard Sobolev extension.
 Choose $\zeta\in C_c^\infty(\mathbb R^3)$ equal to one on
 a neighborhood of $K$. As $h_B-h_H$ is supported in $K$,
 \[
    h_H=(1-\zeta)h_B+\zeta h_H
    \quad\text{in }\mathcal D'(\mathbb R^3).
 \]

 Since $\zeta\in\dot B^{3/2}_{2,1}(\mathbb R^3)$,
 \eqref{eq:critical-endpoint-multiplier} gives
 \[
  \|\zeta h_B\|_{\dot B^{-3/2}_{2,\infty}(\mathbb R^3)}
       \le C_\zeta\|h_B\|_{\dot B^{-3/2}_{2,\infty}(\mathbb R^3)}.
 \]
 Subtraction from the identity gives the same bound for $1-\zeta$.

 Together with $L^1(\mathbb R^3)\hookrightarrow
 \dot B^{-3/2}_{2,\infty}(\mathbb R^3)$, this yields
 \begin{align*}
  \|h_H\|_{\dot B^{-3/2}_{2,\infty}(\mathbb R^3)}
  &\lesssim\|h_B\|_{\dot B^{-3/2}_{2,\infty}(\mathbb R^3)}
       +\|\zeta h_H\|_{L^1(\mathbb R^3)}\\
  &\lesssim\|h_B\|_{\dot B^{-3/2}_{2,\infty}(\mathbb R^3)}
       +\|h_H\|_{H^1(\mathbb R^3)}.
 \end{align*}
 Thus $h_H$ is a common extension with both norms controlled.
 If $j\le0$, then $q-2\ge-3/2$ gives
 \[
   2^{j(q-2)}\|\dot\Delta_jh_H\|_{L^2(\mathbb R^3)}
    \le 2^{-3j/2}\|\dot\Delta_jh_H\|_{L^2(\mathbb R^3)};
 \]
 if $j>0$, $q-2<1$ gives
 \[
   2^{j(q-2)}\|\dot\Delta_jh_H\|_{L^2(\mathbb R^3)}
   \lesssim 2^j\|\dot\Delta_jh_H\|_{L^2(\mathbb R^3)}.
 \]
 Taking the supremum over $j$ and then nearly optimal
 extensions proves \eqref{eq:joint-bridge}.
\end{proof}

\begin{lem}\label{lem:critical-force-product}
 Let $1/2\le q<1$. For
 $a\in\dot B^{1/2}_{2,\infty}\cap\dot H^3_1$ and
 $F\in\dot B^{-3/2}_{2,\infty}\cap H^2$ one has
 \begin{align}\label{eq:force-bridge}
  \|aF\|_{\dot B^{q-2}_{2,\infty}\cap H^1}
  \lesssim
  \|a\|_{\dot H^3_1}
  \bigl(\|F\|_{\dot B^{-3/2}_{2,\infty}}
        +\|F\|_{H^2}\bigr).
 \end{align}
\end{lem}
\begin{proof}

 By the endpoint part of Lemma~\ref{bilem} and
 Corollary~\ref{cor:critical-multiplier-norm},
 \begin{align*}
  \|aF\|_{\dot B^{-3/2}_{2,\infty}}
  &\lesssim\|a\|_{\dot B^{3/2}_{2,1}}
             \|F\|_{\dot B^{-3/2}_{2,\infty}}\\
  &\lesssim\|a\|_{\dot H_1^2}
             \|F\|_{\dot B^{-3/2}_{2,\infty}}.
 \end{align*}

 Moreover, Sobolev and Gagliardo--Nirenberg inequalities give
 \begin{align*}
  \|aF\|_{H^1}
   &\lesssim \|a\|_{L^\infty}\|F\|_{H^1}
             +\|\nabla a\|_{L^2}\|F\|_{L^\infty}\\
   &\lesssim\|a\|_{\dot H^3_1}\|F\|_{H^2}.
 \end{align*}
 Together with \eqref{eq:joint-bridge} applied to $h=aF$, this proves
 \eqref{eq:force-bridge}.
\end{proof}

\begin{lem}\label{extend}
For every integer $k\ge0$ there is a linear extension operator
$E_k:L^1_{\mathrm{loc}}(\overline\Omega)
\to L^1_{\mathrm{loc}}(\mathbb R^3)$, where
$L^1_{\mathrm{loc}}(\overline\Omega)$ means integrability on
$\Omega\cap B_R$ for every finite $R$, such that $E_ku=u$ on
$\Omega$ and
\begin{align*}
 \|E_ku\|_{L^2(\mathbb R^3)}&\le C_k\|u\|_{L^2(\Omega)},\\
 \|E_ku\|_{\dot B^s_{2,r}(\mathbb R^3)}
 &\le C_{k,s,r}\|u\|_{\dot B^s_{2,r}(\Omega)},
       &&0<s<1,\quad1\le r\le\infty,\\
 \|E_ku\|_{\dot H_1^\ell(\mathbb R^3)}
 &\le C_k\|u\|_{\dot H_1^\ell(\Omega)},
       &&1\le\ell\le k.
\end{align*}
These bounds hold for the same operator whenever several of the
norms are finite. Its finite reflection and partition construction
also gives a bounded map
$E_k:C_b(\overline\Omega)\to C_b(\mathbb R^3)$.
Moreover, for every integer $\ell\ge1$,
\begin{align}\label{chara}
 \dot H_1^\ell(\Omega)&=\dot H^1(\Omega)\cap\dot H^\ell(\Omega),
 \notag\\
 \|u\|_{\dot H_1^\ell}
 &\simeq\|u\|_{\dot H^1}+\|u\|_{\dot H^\ell}
 \simeq\|\nabla u\|_2+\|\nabla^\ell u\|_2.
\end{align}
\end{lem}
\begin{proof}
Choose finitely many boundary charts, a subordinate partition of unity,
and a cutoff vanishing near the boundary and equal to one outside a
fixed ball. Localized functions are supported in smaller chart boxes.
After flattening, extend their zero continuations on the upper half-space by
\[
 (\mathcal R_kw)(y',y_3)=
 \begin{cases}
 w(y',y_3),&y_3>0,\\
 \displaystyle\sum_{j=1}^{k+1}c_jw(y',-j y_3),&y_3<0,
 \end{cases}
 \qquad
 \sum_{j=1}^{k+1}c_j(-j)^m=1\quad(0\le m\le k).
\]
The Vandermonde system has a unique solution. Trace matching eliminates
distributional jumps through the required orders. Push the reflected
functions back to their charts and extend by zero; their supports remain
inside the charts. Adding the interior piece defines $E_k$
\cite{Stein1970} and gives the $L^2$ bound and, for a fixed $R$,
\begin{align*}
 \|\nabla^\ell E_ku\|_{L^2(\mathbb R^3)}
 \le C_k\left(\|\nabla^\ell u\|_{L^2(\Omega)}
             +\sum_{j=0}^\ell
                   \|\nabla^j u\|_{L^2(\Omega\cap B_R)}\right),
 \qquad1\le\ell\le\max\{1,k\}.
\end{align*}

For $u\in\dot H^1(\Omega)$, restriction gives $u\in L^6(\Omega)$.
The exterior Sobolev inequality
\cite[Lemma~3.1]{CrispoMaremonti2004} states that
$\|u-c\|_6\le C\|\nabla u\|_2$ for some constant $c$.
Thus $c=0$, since $u,u-c\in L^6$ on the unbounded domain, and
\begin{align}\label{eq:exterior-gradient-norm}
 \|u\|_6\le C\|\nabla u\|_2,
 \qquad
 \|u\|_{\dot H^1(\Omega)}\simeq\|\nabla u\|_2.
\end{align}
For the reverse bound, the local derivative estimate for $E_k$
controls the compact zeroth-order term by $\|u\|_6$. Hence
$E_ku\in L^6(\mathbb R^3)$ with gradient in $L^2(\mathbb R^3)$,
so $E_ku\in\dot H^1(\mathbb R^3)$.
Similarly,
\[
 \|E_ku\|_{\dot H_1^\ell(\mathbb R^3)}
 \le C_k\sum_{j=1}^\ell\|\nabla^ju\|_2,
       \qquad1\le\ell\le k.
\]
Membership in $\mathcal S'_h(\mathbb R^3)$ is fixed by the
$L^6(\mathbb R^3)$ representative.

For the Besov bound set $\mathcal E_kw=E_k(w|_\Omega)$ on the whole
space. It is bounded both on $L^2(\mathbb R^3)$ and on
$\dot H^1(\mathbb R^3)$. Real interpolation gives its boundedness
on
\[
 (L^2(\mathbb R^3),\dot H^1(\mathbb R^3))_{s,r}
     =\dot B^s_{2,r}(\mathbb R^3),\qquad0<s<1.
\]
Applying this to any extension of $u$ and taking the infimum gives
the Besov bound for the same operator $E_k$.

Finally, if $u\in\dot H^1\cap\dot H^\ell$, restriction of the two
extensions controls $\nabla u$ and $\nabla^\ell u$ in $L^2$.
For $\ell\ge2$, Theorem~2.1 of \cite{CrispoMaremonti2004}, applied
to $w=\nabla u$ with $p=q=r=2$, gives
\begin{align}\label{gagli}
 \|\nabla^ju\|_2
 \le C_\ell\|\nabla u\|_2^{1-(j-1)/(\ell-1)}
                 \|\nabla^\ell u\|_2^{(j-1)/(\ell-1)},
      \qquad1\le j\le\ell.
\end{align}
The endpoints are immediate. This gives one direction of \eqref{chara};
the converse follows from the extension $E_\ell$.
For $\ell=1$, use
\eqref{eq:exterior-gradient-norm}.
\end{proof}

\begin{prop}
For every integer $k\ge1$, $\dot H_1^k(\Omega)$ is a Hilbert space
when equipped with the equivalent norm
$\bigl(\sum_{j=1}^k\|\nabla^ju\|_2^2\bigr)^{1/2}$.
\end{prop}
\begin{proof}
The inner product is
$\sum_{j=1}^k\langle\nabla^ju,\nabla^jw\rangle_{L^2(\Omega)}$.
A Cauchy sequence converges in $\dot H^1$ and $L^6$ by
\eqref{eq:exterior-gradient-norm}. Distributional convergence then
identifies the $L^2$ limits of its derivatives with those of the limit,
proving completeness. The two derivative norms are equivalent.
\end{proof}

\begin{cor}\label{cor:critical-multiplier-norm}
For $u\in\dot H_1^2(\Omega)$,
\begin{align}\label{eq:critical-multiplier-embedding}
 \|u\|_{\dot B^{3/2}_{2,1}(\Omega)}+\|u\|_{L^\infty(\Omega)}
       \le C\|u\|_{\dot H_1^2(\Omega)}.
\end{align}
Moreover, $u$ has a continuous representative on $\overline\Omega$
that tends to zero as $|x|\to\infty$.
\end{cor}
\begin{proof}
Use the single extension $w=E_2u$. Cauchy--Schwarz in the low and
high dyadic sums gives
\begin{align*}
 \sum_{j\in\mathbb Z}2^{3j/2}\|\dot\Delta_jw\|_{L^2(\mathbb R^3)}
 &\le\sum_{j\le0}2^{j/2}(2^j\|\dot\Delta_jw\|_{L^2(\mathbb R^3)})
       +\sum_{j>0}2^{-j/2}(2^{2j}\|\dot\Delta_jw\|_{L^2(\mathbb R^3)})\\
 &\le C(\|w\|_{\dot H^1(\mathbb R^3)}+\|w\|_{\dot H^2(\mathbb R^3)})
 \le C\|u\|_{\dot H_1^2(\Omega)}.
\end{align*}
Bernstein's inequality and the homogeneous reconstruction give
$\|w\|_{L^\infty(\mathbb R^3)}\le C\|w\|_{\dot B^{3/2}_{2,1}(\mathbb R^3)}$.
Each dyadic block has an integrable Fourier transform by its $L^2(\mathbb R^3)$
bound and compact Fourier support, so it is continuous and vanishes
at infinity. Uniform dyadic summability passes these properties to
$w$ and its restriction to $\overline\Omega$.
\end{proof}

\begin{lem}\label{besovinterp}
Let $0<s<1$. For every $\varepsilon>0$ there is a
$C_\varepsilon>0$ such that
\begin{equation}\label{eq:besovinterp}
 \|u\|_{\dot H^1(\Omega)}
 \le\varepsilon\|u\|_{\dot H_1^2(\Omega)}
       +C_\varepsilon\|u\|_{\dot B^s_{2,\infty}(\Omega)}
\end{equation}
for all $u\in\dot H_1^2(\Omega)\cap\dot B^s_{2,\infty}(\Omega)$.
\end{lem}
\begin{proof}
Choose the extension $E_2$ from Lemma~\ref{extend}.
The whole-space Littlewood--Paley decomposition, split at frequency
$2^J$, yields
\[
 \|E_2u\|_{\dot H^1(\mathbb R^3)}
 \lesssim 2^{J(1-s)}\|E_2u\|_{\dot B^s_{2,\infty}(\mathbb R^3)}
           +2^{-J}\|E_2u\|_{\dot H^2(\mathbb R^3)}.
\]
Using the extension bounds in Lemma~\ref{extend} and taking $J$ sufficiently
large proves \eqref{eq:besovinterp}.
\end{proof}

\section{Local existence}\label{sec:local}
In this section, we establish a local existence result for the initial value problem associated with \eqref{eq}. Let $0< T\leq\infty$ and $(\rho,v,\theta)$ be a solution of \eqref{eq} in $[0,T)\times \Omega$ with initial data $(\rho,v,\theta)|_{t=0}=(\rho_0,v_0,\theta_0)$. Then the perturbation $U=(\sigma,v,\eta)$ in \eqref{eq:perturbation}, defined with a lifting $\tilde{\eta}$ as in \eqref{eq:lifting}, satisfies the following system of equations:
\begin{equation}\label{eqlocal}
    \left\{
    \begin{aligned}
        &\partial_t\sigma+v\cdot\nabla \sigma=\mathcal{F}\quad\mathrm{in}\quad[0,T)\times\Omega,\\
        &\partial_t v
        -\frac{1}{\rho}
        \operatorname{div}\left(
            \mu\nabla v
            +(\mu+\mu')\operatorname{div}v\,I_3
        \right)
        =\mathcal{G}\quad\mathrm{in}\quad(0,T)\times\Omega,\\
        &\partial_t\eta-\frac{1}{\rho c_V}
        \operatorname{div}\left(\kappa\nabla\eta\right)
        =\mathcal{H}\quad\mathrm{in}\quad(0,T)\times\Omega,\\
        & v=0,\quad\eta=0\quad\mathrm{on}\quad (0,T)\times\p\Omega,\\
        &(\sigma,v,\eta)|_{t=0}=U_0:=(\rho_0-\rho_\infty,v_0,\theta_0-\tilde{\eta}(0)-\theta_\infty)\quad\mathrm{on}\quad\Omega,
    \end{aligned}
    \right.
\end{equation}
where $\mathcal{F}=\mathcal{F}[\sigma,v]$, $\mathcal{G}=\mathcal{G}[\sigma,v,\eta,\tilde{\eta},f]$ and $\mathcal{H}=\mathcal{H}[\sigma,v,\eta,\tilde\eta]$ are functionals given by
\begin{align}
    \mathcal{F}=-\rho\dive v,
\end{align}
\begin{align}
    \mathcal{G}=-v\cdot\nabla v-\frac{\nabla P}{\rho}+\frac{(\nabla v)^{\mathsf{T}}\nabla\mu-\dive v\nabla \mu}{\rho}+f,
\end{align}
and
\begin{align}
    \mathcal{H}=-v\cdot\nabla\eta
        -\frac{\theta\partial_\theta P}{\rho c_V}\operatorname{div}v+\frac{\Psi}{\rho c_V}
        -\partial_t\tilde{\eta}
        -v\cdot\nabla\tilde{\eta}
        +\frac{1}{\rho c_V}\operatorname{div}\left(\kappa\nabla\tilde{\eta}\right).
\end{align}
Let $r\geq 0$ be an integer. We say that the data satisfy the $r$-th
compatibility conditions if
$v_0=\eta_0=0$ on $\partial\Omega$ and, when $r\geq 1$,
\begin{equation}\label{compaticondi}
    \left.
    \partial_t^j
    \begin{pmatrix}
        \displaystyle
        \frac{1}{\rho}\operatorname{div}\left(
            \mu\nabla v
            +(\mu+\mu')\operatorname{div}v\,I_3
        \right)+\mathcal{G}\\
        \displaystyle
        \frac{1}{\rho c_V}
        \operatorname{div}(\kappa\nabla\eta)+\mathcal{H}
    \end{pmatrix}
    \right|_{t=0}
    =0
    \quad\text{on }\partial\Omega,
    \qquad j=0,\ldots,r-1.
\end{equation}
Here, time derivatives at $t=0$ are computed formally and recursively
using \eqref{eqlocal}.

We next define, for general $k$, the solution and data spaces whose
case $k=4$ appears in the Introduction.
Let $k\ge3$ be an integer, and put $N_k=\lfloor k/2\rfloor$.
We define
\begin{equation}\label{eq:Xspace}
 \mathcal X_{k,\mathcal I}
 :=\mathcal X_{L,\mathcal I}\cap\mathcal X_{k,H,\mathcal I},
\end{equation}
where
\begin{align*}
\mathcal X_{L,\mathcal I}
 :=\big\{&U=(\sigma,v,\eta)\in
 C_b(\mathcal I;\dot B^{1/2}_{2,\infty}\cap\dot H^1):
 (v,\eta)\in C_b(\mathcal I;\dot H^1_0)\big\},
\end{align*}
and
\begin{align*}
\mathcal X_{k,H,\mathcal I}:=\big\{U=(\sigma,v,\eta):\ &
 U\in C_b(\mathcal I;\dot H^k_1),\\
 &(v,\eta)\in C_b(\mathcal I;\dot H^1_0)
 \cap L^2_{\mathrm{loc}}(\mathcal I;\dot H^{k+1}_1),\\
 &\partial_t^j U\in C_b(\mathcal I;H^{k-2j})
 \cap L^2_{\mathrm{loc}}(\mathcal I;H^{k+1-2j}),\\
 &\hspace{35mm}1\le j\le N_k\big\}.
\end{align*}
We measure uniform size by
\begin{align}\label{eq:Xunif}
 \|U\|_{\mathcal X_{k,\mathcal I}}
 :=\ &\|U\|_{L^\infty(\mathcal I;
                  \dot B^{1/2}_{2,\infty}\cap\dot H^k_1)}
 +\sum_{j=1}^{N_k}\|\partial_t^j U\|_{L^\infty(\mathcal I;H^{k-2j})}.
\end{align}
For the component spaces we use the uniform sizes
\begin{align}\label{eq:Xcomponent-sizes}
 \|U\|_{\mathcal X_{L,\mathcal I}}
 &:=\|U\|_{L^\infty(\mathcal I;
                 \dot B^{1/2}_{2,\infty}\cap\dot H^1)},\notag\\
 \|U\|_{\mathcal X_{k,H,\mathcal I}}
 &:=\|U\|_{L^\infty(\mathcal I;\dot H_1^k)}
  +\sum_{j=1}^{N_k}
        \|\partial_t^jU\|_{L^\infty(\mathcal I;H^{k-2j})}.
\end{align}
Their sum is equivalent to \eqref{eq:Xunif}. The local $L^2$ conditions
are part of $\mathcal X_{k,\mathcal I}$ and are not controlled by this
uniform size.

For the highest time derivatives of the data, we use
\begin{equation}\label{eq:Ykdef}
 Y_k:=\begin{cases}
 \dot H^{-1}(\Omega),& k\text{ even},\\
 L^2(\Omega),& k\text{ odd}.
 \end{cases}
\end{equation}
We set
\begin{align}\label{eq:Yspace}
 \mathcal Y_{k,\mathcal I}:=\big\{(f,\tilde\eta):\ &
 (f,\partial_t\tilde\eta)\in
 C_b(\mathcal I;\dot B^{-3/2}_{2,\infty}\cap H^{k-1}),\notag\\
 &\tilde\eta\in C_b(\mathcal I;
              \dot B^{1/2}_{2,\infty}\cap\dot H^{k+1}_1),\notag\\
 &(\partial_t^j f,\partial_t^{j+1}\tilde\eta)
       \in C_b(\mathcal I;H^{k-1-2j}),\notag\\
 &\hspace{29mm}1\le j\le N_k-1,\notag\\
 &(\partial_t^{N_k}f,\partial_t^{N_k+1}\tilde\eta)
       \in C_b(\mathcal I;Y_k)\big\},
\end{align}
with norm
\begin{align}\label{eq:Ynorm}
 \|(f,\tilde\eta)\|_{\mathcal Y_{k,\mathcal I}}
 :=\ &\|(f,\partial_t\tilde\eta)\|_{L^\infty(\mathcal I;
               \dot B^{-3/2}_{2,\infty}\cap H^{k-1})}\notag\\
 &+\|\tilde\eta\|_{L^\infty(\mathcal I;
               \dot B^{1/2}_{2,\infty}\cap\dot H^{k+1}_1)}\notag\\
 &+\sum_{j=1}^{N_k-1}
 \|(\partial_t^j f,\partial_t^{j+1}\tilde\eta)\|_{
                        L^\infty(\mathcal I;H^{k-1-2j})}\notag\\
 &+\|(\partial_t^{N_k}f,\partial_t^{N_k+1}\tilde\eta)\|_{
                        L^\infty(\mathcal I;Y_k)}.
\end{align}
For $0<T\leq\infty$ we abbreviate
$\mathcal X_{k,T}:=\mathcal X_{k,[0,T)}$ and
$\mathcal Y_{k,T}:=\mathcal Y_{k,[0,T)}$; the same convention applies
to their low- and high-order components.
For $\mathcal I=\mathbb R$ we write
$\mathcal X_k:=\mathcal X_{k,\mathbb R}$ and
$\mathcal Y_k:=\mathcal Y_{k,\mathbb R}$.

We introduce the local solution space $X_{k,T}$ and data space
$Y_{k,T}$, $k\geq2$, by
\begin{align}
 X_{k,T}:=\Bigl\{U=(\sigma,v,\eta):\quad
 &U\in C([0,T];\Bi{1/2}\cap\dot H_1^k),\notag\\
 &(v,\eta)\in C([0,T];\dot H_0^1)
       \cap L^2(0,T;\dot H_1^{k+1}),\notag\\
 &\partial_t^jU\in C([0,T];H^{k-2j})
       \cap L^2(0,T;H^{k+1-2j}),\notag\\
 &\hspace{100pt}1\leq j\leq\floor{k/2}\Bigr\},
\end{align}
with norm
\begin{align}
 \|U\|_{X_{k,T}}:={}&
 \|U\|_{L^\infty(0,T;\Bi{1/2}\cap\dot H_1^k)}
 +\|(v,\eta)\|_{L^2(0,T;\dot H_1^{k+1})}\notag\\
 &+\sum_{j=1}^{\floor{k/2}}
 \|\partial_t^j U\|_{L^\infty(0,T;H^{k-2j})
                  \cap L^2(0,T;H^{k+1-2j})}.
\end{align}
We define
\begin{align}
 Y_{k,T}:=\Bigl\{(f,\tilde\eta):\quad
 &(f,\tilde\eta)\in
 C([0,T];\Bi{-3/2}\cap H^{k-1})
 \times C([0,T];\Bi{1/2}\cap\dot H_1^{k+1}),\notag\\
 &\partial_t^jf\in C([0,T];H^{k-1-2j}),
 \quad1\leq j\leq\floor{k/2},\notag\\
 &\partial_t^{j'}\tilde\eta\in C([0,T];H^{k+1-2j'}),
 \quad1\leq j'\leq\floor{k/2}+1\Bigr\}
\end{align}
with norm
\begin{align}
 \|(f,\tilde\eta)\|_{Y_{k,T}}:={}&
 \|f\|_{L^\infty(0,T;\Bi{-3/2}\cap H^{k-1})}
 +\|\tilde\eta\|_{L^\infty(0,T;\Bi{1/2}\cap\dot H_1^{k+1})}\notag\\
 &+\sum_{j=1}^{\floor{k/2}}
 \|\partial_t^jf\|_{L^\infty(0,T;H^{k-1-2j})}\notag\\
 &+\sum_{j'=1}^{\floor{k/2}+1}
 \|\partial_t^{j'}\tilde\eta\|_{L^\infty(0,T;H^{k+1-2j'})}.
\end{align}
For $0<T<\infty$, the spaces $\mathcal X_{k,\mathcal I}$ and
$\mathcal Y_{k,\mathcal I}$ are related to these local spaces by
\[
 \mathcal Y_{k,[0,T]}\hookrightarrow Y_{k,T},
 \qquad
 X_{k,T}\hookrightarrow\mathcal X_{k,[0,T]} .
\]
The first embedding uses $\dot H^{-1}(\Omega)\hookrightarrow H^{-1}(\Omega)$,
which follows from $H^1_0(\Omega)\hookrightarrow\dot H^1_0(\Omega)$ by duality;
the second is immediate from the definitions.
We shall prove the following local existence theorem.
\begin{thm}\label{localexisthm}
    Let $k\geq 2$ be an integer.
    There exist constants $\delta_k>0$ and $T_k\in(0,1]$, depending only
    on $k$, such that the following holds for every $0<T\leq T_k$.
    Suppose that
    \[
        U_0=(\sigma_0,v_0,\eta_0)
        \in \Bi{1/2}\cap\dot{H}_1^k
    \]
    and $(f,\tilde{\eta})\in Y_{k,T}$ satisfy
    \[
        \|U_0\|_{\Bi{1/2}\cap\dot{H}_1^k}
        +\|(f,\tilde{\eta})\|_{Y_{k,T}}
        \leq\delta_k
    \]
    and the $\lfloor(k-1)/2\rfloor$-th order compatibility conditions \eqref{compaticondi}.
    Then the initial value
    problem \eqref{eqlocal} admits a unique solution
    $U=(\sigma,v,\eta)\in X_{k,T}$, and
    \begin{align}
        \|U\|_{X_{k,T}}
        \lesssim_{k}
            \|U_0\|_{\Bi{1/2}\cap\dot{H}_1^k}
            +\|(f,\tilde{\eta})\|_{Y_{k,T}}.
    \end{align}
    In particular, the length $T_k$ of the existence interval does not
    depend on the data.
\end{thm}
We first show the existence result for the transport equation:
\begin{equation} \label{trans}
\left\{
    \begin{aligned}
        & \partial_t \sigma + v \cdot \nabla \sigma = F\ \ \ \mathrm{in}\ \ \ (0,T)\times \Omega,\\
        &\sigma|_{t=0}=\sigma_0\ \ \ \mathrm{on}\ \ \ \Omega,
    \end{aligned}
\right.
\end{equation}
where $T>0$, $\sigma:[0,T]\times\Omega\to\R$ is an unknown function and $v,F$ are given functions on $[0,T]\times \Omega$.

\begin{lem} \label{translem}
    Let $k\geq 1$. There exists a constant $\delta>0$, depending only on $k$, such that the following holds for every $T>0$. Suppose that $v\in C_b([0,T]\times \overline\Omega)\cap L^{1}(0,T;\dot{H}^{1}_0\cap\dot{H}_1^{\max\{3,k+1\}})$, $F\in  L^{1}(0,T;\Bi{1/2}\cap\dot{H}_1^k)$ and $\sigma_0\in \Bi{1/2}\cap\dot{H}^k_1$ satisfy
    \begin{align}
        \int_0^{T} \| v(\tau)\|_{\dot{H}_1^{\max\{3,k+1\}}} d\tau \leq\delta.
    \end{align}
    Then the transport equation \eqref{trans} admits a unique solution $\sigma\in C([0,T];\Bi{1/2}\cap\dot{H}^k_1)$, and
    \begin{align} \label{transesti}
        \|\sigma\|_{L^\infty(0,T;\Bi{\frac{1}{2}}\cap\dot{H}^{k}_1)}  \lesssim_k \|\sigma_0\|_{\Bi{\frac{1}{2}}\cap\dot{H}^{k}_1} + \|F\|_{L^{1}(0,T;\Bi{\frac{1}{2}}\cap\dot{H}_1^k)}.
    \end{align}
    In addition, suppose that $k\geq2$. Assume that 
\begin{align*}
    v&\in C([0,T];\dot H_1^k)
       \cap L^2(0,T;\dot H_1^{k+1}),\\
    \partial_t^jv
    &\in C([0,T];H^{k-2j})
       \cap L^2(0,T;H^{k+1-2j}),
       \qquad 1\leq j\leq \floor{\frac{k}{2}}-1,
\end{align*}
and
\begin{align}
    \partial_t^jF
    \in C([0,T];H^{k-2j-2})
       \cap L^2(0,T;H^{k-2j-1}),
    \qquad 0\leq j\leq \floor{\frac{k}{2}}-1.
\end{align}
Then
\begin{align}
    \partial_t^j\sigma
    \in C([0,T];H^{k-2j})
       \cap L^2(0,T;H^{k+1-2j}),
    \qquad 1\leq j\leq \floor{\frac{k}{2}},
\end{align}
and
\begin{align} \label{transptesti}
    &\sum_{j=1}^{\floor{\frac{k}{2}}}
        \|\partial_t^j\sigma\|_{L^\infty(0,T;H^{k-2j})\cap L^2(0,T;H^{k+1-2j})}\\
    &\quad\lesssim_k
    (1+\mathcal V_{k,T})^{\floor{\frac{k}{2}}-1}
    \Bigg[
        \mathcal V_{k,T}
        \left(
            \|\sigma_0\|_{\Bi{1/2}\cap\dot H_1^k}
            +\|F\|_{L^1(0,T;\Bi{1/2}\cap\dot H_1^k)}
        \right)
        \notag\\
    &\qquad\quad+\sum_{j=0}^{\floor{\frac{k}{2}}-1}
            \|\partial_t^jF\|_{L^\infty(0,T;H^{k-2j-2})
                  \cap L^2(0,T;H^{k-2j-1})}
        \Bigg],
\end{align}
where
\begin{align*}
    \mathcal V_{k,T}
    :=
    \|v\|_{L^\infty(0,T;\dot H_1^k)}
    +\|v\|_{L^2(0,T;\dot H_1^{k+1})}+\sum_{j=1}^{\floor{\frac{k}{2}}-1}
        \|\partial_t^jv\|_{L^\infty(0,T;H^{k-2j})\cap L^2(0,T;H^{k+1-2j})}.
\end{align*}
\end{lem}

\begin{proof}
    We shall construct the solution of \eqref{trans} using the method of characteristics.
    Set $m=\max\{3,k+1\}$ and let
    $\tilde{\sigma}_0=E_m\sigma_0$, $\tilde{v}=E_mv$ and $\tilde{F}=E_mF$,
    where $E_m$ is the extension operator constructed in Lemma \ref{extend}. Since
    \begin{align}
        \int_0^T\|\nabla\tilde v(\tau)\|_{L^\infty}d\tau
        \lesssim_m \int_0^T\|v(\tau)\|_{\dot H_1^m}d\tau
        \leq\delta,
    \end{align}
    the Cauchy–Lipschitz theorem implies that, for any $x\in\mathbb{R}^3$, the ordinary differential equation
    \begin{equation*} 
        \dot{y}(t)=\tilde{v}(t,y(t)),\ \ \ y(0)=x,
    \end{equation*}
    admits a unique solution $y(t)=:X_t(x)\in C^{1}([0,T];\mathbb{R}^3)$. Furthermore, the map $X_t:\mathbb{R}^3\to\mathbb{R}^3$ is a $C^{1}$-diffeomorphism and Gr\"{o}nwall's inequality leads to the estimate 
    \begin{align}
        \|\nabla_x X_t\|_{L^\infty}\leq \operatorname{exp}\left({\int
        _0^{t}\|\nabla \tv(\tau)\|_{L^{\infty}}d\tau}\right)\ \ \ \mathrm{for}\ \ \ \ 0\leq t\leq T.
    \end{align}
    Since $\tv=0$ on $\partial \Omega$, we have $X_t(\Omega)=\Omega$ for $0\leq t\leq T$, so that $\sigma=\ts|_\Omega$ where
    \begin{align} \label{transrepresigma}
        \ts(t,x) = \tilde{\sigma}_0(X_{t}^{-1}(x))+\int_{0}^{t}\tilde{F}(\tau,X_{\tau}(X_{t}^{-1}(x)))d\tau,\ \ \ (t,x)\in [0,T]\times \mathbb{R}^3
    \end{align}
    is a solution of \eqref{trans}. 
    The proof of \eqref{transesti} is carried out by using the Littlewood--Paley decomposition.
    For any $j\in\mathbb{Z}$, we have
    \begin{align} \label{delsig}
        \frac{1}{2}\partial_t \|\delj\ts\|_{L^2(\R^3)}^2 &= \langle \delj \partial_t\ts, \delj\ts\rangle \nonumber\\
        &= -\langle\tilde{v}\cdot\nabla\delj\ts,\delj\ts\rangle - \langle[\delj,\tilde{v}\cdot \nabla]\ts,\delj\ts\rangle + \langle\delj \tilde{F},\delj\ts\rangle.
    \end{align}
    By the divergence theorem,
    \begin{align} \label{divercalc}
        -\langle\tilde{v}\cdot\nabla\delj\ts,\delj\ts\rangle &= \frac{1}{2}\int_{\mathbb{R}^3}\dive\tilde{v}\, (\delj\ts)^2dx\nonumber \\
        &\lesssim \|\dive\tilde{v}\|_{L^\infty}\|\delj\ts\|_{L^2}^2.
    \end{align}
    Consequently, by \eqref{delsig}, \eqref{divercalc} and Lemma \ref{commu}, we obtain
    \begin{align}
        &\|\ts\|_{L^\infty(0,T;\dot{B}^{\frac{1}{2}}_{2,\infty}(\mathbb{R}^3))}^2 \lesssim \|\ts_0\|_{\dot{B}^{\frac{1}{2}}_{2,\infty}(\mathbb{R}^3)}^2 \\
        &\hspace{50pt}+\|\nabla\tv\|_{L^{1}(0,T;\dot{B}^{\frac{3}{2}}_{2,1}(\R^3))}\|\ts\|^2_{L^{\infty}(0,T;\dot{B}^{\frac{1}{2}}_{2,\infty}(\mathbb{R}^3))} + \|\tilde{F}\|^2_{L^{1}(0,T;\dot{B}^{\frac{1}{2}}_{2,\infty}(\mathbb{R}^3))}
    \end{align}
    if $\delta>0$ is small enough. Since
    \begin{align}
        &\frac{1}{2} \partial_t\|\nabla^\ell\ts\|_{L^2(\R^3)}^2=-\langle  \nabla^{\ell}(\tv\cdot\nabla\ts),\nabla^\ell\ts\rangle+\langle \nabla^\ell \tilde F,\nabla^\ell\ts\rangle \\
        &\hspace{10pt}\lesssim  (\|\tv\|_{ \dot H^{\max\{3,k+1\}}_1(\R^3)}\|\ts\|_{\dot{H}^\ell_1(\R^3)}+\|\tilde{F}\|_{\dot{H}^k_1(\R^3)})\|\nabla^\ell\ts\|_{L^2(\R^3)}
    \end{align}
    for $\ell=1,\ldots,k$, we have
    \begin{align}\label{1kestisigma}
        &\|\ts\|_{L^\infty(0,T;\dot{H}_1^{k}(\R^3))}^2\lesssim \|\ts_0\|_{\dot{H}^{k}_1(\mathbb{R}^3)}^2 \nonumber\\
        &\hspace{5pt}+\|\tv\|_{L^{1}(0,T;\dot{H}^{\max\{3,k+1\}}_1(\R^3))}\|\ts\|^2_{L^{\infty}(0,T;\dot{B}^{\frac{1}{2}}_{2,\infty}(\mathbb{R}^3)\cap\dot{H}_1^k(\R^3))} + \|\tilde{F}\|^2_{L^{1}(0,T;\dot{H}_1^{k}(\mathbb{R}^3))}.
    \end{align}
    Therefore, if $\delta>0$ is small, then Lemma \ref{extend} now yields \eqref{transesti}. For any multi index $J\in\mathbb{Z}_{\geq 0}^3$ with $1\leq |J|\leq k$, $\ts_J=\p^J\ts$ satisfies 
    \begin{align}
        \p_t\ts_J+\tv\cdot\nabla \ts_J=\p^J\tilde F-[\p^J,\tv\cdot\nabla]\ts\quad \mathrm{in}\quad (0,T)\times \R^3.
    \end{align}
    Thus, the characteristic representation applied to
    $\ts_J$ for $1\leq |J|\leq k$ yields
    $\sigma\in C([0,T];\dot H_1^k)$.
    Moreover, since
    \begin{align}
        \sigma(t)-\sigma_0-\int_0^t F(\tau)d\tau
        =-\int_0^t v(\tau)\cdot\nabla\sigma(\tau)d\tau,
    \end{align}
    and $v\cdot\nabla\sigma\in L^1(0,T;L^2)$, we have
    \begin{align}
        \sigma-\sigma_0-\int_0^{(\cdot)}F(\tau)d\tau
        \in C([0,T];L^2)\cap C([0,T];\dot H^1)
        =C([0,T];H^1).
    \end{align}
    By $H^1\hookrightarrow\Bi{1/2}$ and
    $F\in L^1(0,T;\Bi{1/2})$, we obtain
    $\sigma\in C([0,T];\Bi{1/2})$.
    The estimate \eqref{transptesti} follows by induction on $1\leq j\leq \floor{k/2}$, by directly estimating the right-hand side of the following identity
    \begin{align}
        \partial_t^j\sigma=\partial_t^{j-1}F-\sum_{i=0}^{j-1}\binom{j-1}{i}(\partial_t^iv)\cdot\nabla\partial_t^{j-1-i}\sigma.
    \end{align}
\end{proof}
\begin{rem}\label{rem:transport-zeroth}
Lemma \ref{translem} remains valid, with the same proof, for the equation
\[
    \partial_t\sigma+v\cdot\nabla\sigma+(\dive v)\,\sigma=F .
\]
Along the characteristics, the representation \eqref{transrepresigma}
acquires the factor $\exp\bigl(-\int\dive\tv\,d\tau\bigr)$, and the
additional terms in the energy identities are bounded by
Lemma \ref{bilem} and Corollary \ref{cor:critical-multiplier-norm}:
with $m=\max\{3,k+1\}$,
\begin{align*}
    \|\ts\,\dive\tv\|_{\Bi{1/2}(\R^3)}
    &\lesssim\|\nabla\tv\|_{\dot B^{3/2}_{2,1}(\R^3)}\|\ts\|_{\Bi{1/2}(\R^3)},\\
    \|\ts\,\dive\tv\|_{\dot H_1^k(\R^3)}
    &\lesssim\|\tv\|_{\dot H_1^{m}(\R^3)}
       \|\ts\|_{\Bi{1/2}(\R^3)\cap\dot H_1^k(\R^3)} .
\end{align*}
Both are absorbed for small $\delta$, exactly as the commutator terms.
The identity for $\partial_t^j\sigma$ acquires the terms
$-\partial_t^{j-1}\bigl((\dive v)\sigma\bigr)$, which are estimated in the
same way.
\end{rem}
We next show the existence result for the following parabolic equation:
\begin{equation} \label{quasi1}
\left\{
    \begin{aligned}
        & \partial_t w - \mathcal{A}_0w = G \ \ \ \mathrm{in}\ \ \ (0,T)\times \Omega,\\
        & w=0\ \ \ \mathrm{on}\ \ \ (0,T)\times \partial\Omega\\
        &w|_{t=0}=w_0\ \ \ \mathrm{on}\ \ \ \Omega,
    \end{aligned}
\right.
\end{equation}
where $T>0$, $w:[0,T)\times\Omega\to\R^3$ is an unknown function and 
\begin{align}
    \mathcal{A}_0=\nu \Delta+(\nu+\nu')\nabla\dive.
\end{align}
Here, $\nu$ and $\nu'$ are given constants which satisfy
\begin{align}
    \nu>0,\quad\frac{2}{3}\nu+\nu'\geq 0.
\end{align}
Lemmas~\ref{ellipticesti}--\ref{quasicclem} below are stated for
vector-valued $w$ and the operator $\mathcal A_0$. They remain valid, with
the same proofs, when $w$ is scalar-valued and $\mathcal A_0$ is replaced
by $\nu\Delta$ with a constant $\nu>0$; the terms containing $\dive$ are
then absent. We use them in this form for the temperature equation without
further comment.
We first show elliptic estimates for $\mathcal{A}_0$.
\begin{lem} \label{ellipticesti}
    Let $k\geq 0$. For any $u\in \dot{H}_0^1$, if $\mathcal{A}_0u\in {H}^{k}$, then we have $u\in \dot{H}^{k+2}_1$ and
    \begin{align}
        \|u\|_{\dot{H}^{k+2}_1}\lesssim \|\mathcal{A}_0u\|_{{H}^{k}}+\|u\|_{\dot{H}^1}.
    \end{align}
\end{lem}
\begin{proof}
Set 
\begin{align}
    M=\|\mathcal{A}_0 u\|_{H^k}+\|u\|_{\dot H^1}.
\end{align}
Choose $R>0$ such that $\mathbb R^3\setminus\Omega\subset B_R$,
and $\chi_R\in C_c^\infty(B_{2R})$ such that $\chi_R=1$ on $B_R$. Let $0\leq \ell\leq k$ and suppose that $u\in \dot{H}^{\ell+1}_1$ and
\begin{align}
    \| u\|_{\dot{H}^{\ell+1}_1}\leq C M,
\end{align}
where $C>0$ is a constant. Since $\mathcal A_0$ is strictly elliptic, the elliptic regularity theorem shows $\chi_R u\in H^{\ell+2}$ and
\begin{align}
    \|\chi_R u\|_{H^{\ell+2}}\lesssim \|\mathcal{A}_0(\chi_R u)\|_{H^\ell}\leq (1+C)M.
\end{align}
Let $w=(1-\chi_R)u$. Since $w$ satisfies
\begin{align} \label{A0weq}
    \mathcal A_0w=(1-\chi_R)\mathcal{A}_0u+[\mathcal A_0,1-\chi_R]u=:F\quad\mathrm{on}\quad \R^3,
\end{align}
by applying the Fourier transform to \eqref{A0weq}, we have the identity
\begin{align}
    \hat{w}(\xi)=-\frac{1}{\nu|\xi|^2}\left(\operatorname{I}_3-\frac{\xi\otimes\xi}{|\xi|^2}\right)\hat{F}(\xi)-\frac{1}{(2\nu+\nu')|\xi|^2}\frac{\xi\otimes\xi}{|\xi|^2}\hat{F}(\xi).
\end{align}
By the Plancherel theorem, we have
\begin{align}
    \|w\|_{\dot{H}^{\ell+2}(\R^3)}\lesssim  \|F\|_{\dot{H}^\ell(\R^3)}\lesssim (1+C)M.
\end{align}
Thus, $u\in \dot{H}^{\ell+2}_1$ and
\begin{align}
    \|u\|_{\dot{H}^{\ell+2}_1}\lesssim (1+C)M.
\end{align}
By induction on $\ell$, we obtain $u\in \dot{H}^{k+2}_1$ and
\begin{align}
    \|u\|_{\dot{H}^{k+2}_1}\lesssim M.
\end{align}
\end{proof}
The following lemma is a standard parabolic energy estimate; see \cite{LionsMagenes1972}.
\begin{lem} \label{quasicclowlem}
    Let $T>0$. Given $w_0\in L^2$ and $G\in L^{2}(0,T;H^{-1})$, there is a unique solution $w\in C([0,T];L^2)\cap L^{2}(0,T;H^1_0)$ of \eqref{quasi1} that satisfies $\p_t w\in L^{2}(0,T;H^{-1})$ and the energy identity
    \begin{align}
        \frac{1}{2}\|w(t)\|^2_{L^2}+\int_0^t\bigl(\nu\|\nabla w\|^2_{L^2}+(\nu+\nu')\|\dive w\|^2_{L^2}\bigr)d\tau=\frac{1}{2}\|w_0\|^2_{L^2}+\int_0^t\langle G,w\rangle d\tau
    \end{align}
    for $0\leq t\leq T$.
    Moreover, if $w_0\in H^1_0$ and $G\in L^{2}(0,T;L^2)$, then $w\in C([0,T];H^1_0)\cap L^2(0,T;H^2)$, $\p_t w\in L^{2}(0,T;L^2)$ and
    \begin{align}
        &\nu\|\nabla w(t)\|_{L^2}^2
        +(\nu+\nu')\|\dive w(t)\|_{L^2}^2
        +2\int_0^t\|\mathcal{A}_0w\|_{L^2}^2\,d\tau\notag\\
        &\qquad=\nu\|\nabla w_0\|_{L^2}^2
        +(\nu+\nu')\|\dive w_0\|_{L^2}^2
        -2\int_0^t\langle G,\mathcal{A}_0w\rangle\,d\tau
    \end{align}
    for $0\leq t\leq T$.
\end{lem}

\begin{lem}\label{quasicclem}
    Let $k\geq 2$ and $T_1>0$. Suppose that $0<T\leq T_1$,
    \begin{align}
        w_0\in \Bi{1/2}\cap\dot{H}_0^1\cap\dot{H}_1^k
    \end{align}
    and
    \begin{align}
        &\partial_t^jG
        \in C([0,T];H^{k-2j-2})
        \cap L^2(0,T;H^{k-2j-1}),
        \qquad 0\leq j\leq \floor{\frac{k}{2}}-1,\\
        &\partial_t^{\floor{\frac{k}{2}}}G
        \in L^2(0,T;H^{k-2\floor{\frac{k}{2}}-1}).
    \end{align}
    Define $w_j$ recursively by
    \begin{align}
        w_{j+1}=\mathcal{A}_0w_j+\partial_t^jG(0),
        \qquad 0\leq j\leq \floor{\frac{k}{2}}-1.
    \end{align}
    Assume that
    \begin{equation}\label{compatiA0}
        w_j\in \dot{H}_0^1,
        \qquad 0\leq j\leq \floor{\frac{k-1}{2}}.
    \end{equation}
    Then \eqref{quasi1} admits a unique solution $w$ satisfying
    \begin{align}
        w&\in C([0,T];
        \Bi{1/2}\cap\dot{H}_0^1\cap\dot{H}_1^k)
        \cap L^2(0,T;\dot{H}_1^{k+1}),\\
        \partial_t^jw
        &\in C([0,T];H^{k-2j})
        \cap L^2(0,T;H_0^1\cap H^{k+1-2j}),
        \qquad 1\leq j\leq \floor{\frac{k}{2}}.
    \end{align}
    Moreover, we have the estimate
    \begin{align}\label{quasicesti}
        &\|w\|_{L^\infty(0,T;
            \Bi{1/2}\cap\dot{H}_1^k)}
        +\|w\|_{L^2(0,T;\dot{H}_1^{k+1})}
        \nonumber\\
        &\quad
        +\sum_{j=1}^{\floor{\frac{k}{2}}}
        \left(
            \|\partial_t^jw\|_{L^\infty(0,T;H^{k-2j})}
            +\|\partial_t^jw\|_{L^2(0,T;H^{k+1-2j})}
        \right)
        \nonumber\\
        &\lesssim_{k,T_1}
        \|w_0\|_{\Bi{1/2}\cap\dot{H}_1^k}
        +\sum_{j=0}^{\floor{\frac{k}{2}}-1}
        \left(
            \|\partial_t^jG\|_{L^\infty(0,T;H^{k-2j-2})}
            +\|\partial_t^jG\|_{L^2(0,T;H^{k-2j-1})}
        \right)
        \notag\\
        &\qquad+\|\partial_t^{\floor{k/2}}G\|_{L^2(0,T;H^{k-2\floor{k/2}-1})}.
    \end{align}
\end{lem}

\begin{proof}
    Let $M_k$ denote the right-hand side of \eqref{quasicesti}.
    The definition of $w_j$ gives
    \[
        w_j=\mathcal{A}_0^jw_0
        +\sum_{i=0}^{j-1}\mathcal{A}_0^{j-1-i}\p_t^iG(0),
        \qquad 1\leq j\leq \floor{\frac{k}{2}}.
    \]
    Hence $w_j\in H^{k-2j}$ and
    \begin{align}
        \sum_{j=1}^{\floor{\frac{k}{2}}}\|w_j\|_{H^{k-2j}}
        \lesssim_k
        \|w_0\|_{\dot{H}_1^k}
        +\sum_{j=0}^{\floor{\frac{k}{2}}-1}\|\p_t^j G(0)\|_{H^{k-2j-2}}\leq M_k.
    \end{align}
    By Lemma \ref{quasicclowlem}, there exists a unique solution $u_{\floor{\frac{k}{2}}}$ of
    \begin{align}
        \left\{
        \begin{aligned}
            &\partial_tu_{\floor{\frac{k}{2}}}-\mathcal{A}_0u_{\floor{\frac{k}{2}}}=\p_t^{\floor{\frac{k}{2}}}G
            &&\text{in }(0,T)\times\Omega,\\
            &u_{\floor{\frac{k}{2}}}=0
            &&\text{on }(0,T)\times\partial\Omega,\\
            &u_{\floor{\frac{k}{2}}}(0)=w_{\floor{\frac{k}{2}}}
            &&\text{in }\Omega
        \end{aligned}
        \right.
    \end{align}
    such that 
    \begin{align}
         u_{\floor{\frac{k}{2}}}\in C([0,T];H^{k-2\floor{\frac{k}{2}}})
        \cap L^2(0,T;H_0^1\cap H^{k-2\floor{\frac{k}{2}}+1}),
        \quad
        \partial_tu_{\floor{\frac{k}{2}}}\in L^2(0,T;H^{k-2\floor{\frac{k}{2}}-1})
    \end{align}
    and
    \begin{align}
        &\|u_{\floor{\frac{k}{2}}}\|_{L^\infty(0,T;H^{k-2\floor{\frac{k}{2}}})}
        +\|u_{\floor{\frac{k}{2}}}\|_{L^2(0,T;H^{k-2\floor{\frac{k}{2}}+1})}
        +\|\partial_tu_{\floor{\frac{k}{2}}}\|_{L^2(0,T;H^{k-2\floor{\frac{k}{2}}-1})}\\
        &\qquad\lesssim_{T_1}
        \|w_{\floor{\frac{k}{2}}}\|_{H^{k-2\floor{\frac{k}{2}}}}
        +\|\p_t^{\floor{\frac{k}{2}}}G\|_{L^2(0,T;H^{k-2\floor{\frac{k}{2}}-1})}
        \lesssim_{k,T_1}M_k.
    \end{align}
    Define $u_j$ by
    \begin{align}
        u_j(t)=w_j+\int_0^t u_{j+1}(\tau)\,d\tau,
        \qquad j=1,\ldots,\floor{\frac{k}{2}}-1.
    \end{align}
    Since $w_j\in H_0^1$ for $1\leq j\leq \floor{k/2}-1$, we obtain
    \begin{align}
        &u_j\in C([0,T];H_0^1),
        \qquad 1\leq j\leq \floor{\frac{k}{2}}-1,
    \end{align}
    and
    \begin{align}
        \sum_{j=1}^{\floor{\frac{k}{2}}-1}
        \|u_j\|_{L^\infty(0,T;H^1)}
        +\sum_{j=1}^{\floor{\frac{k}{2}}}
        \|u_j\|_{L^2(0,T;H^1)}
        \lesssim_{k,T_1}M_k.
    \end{align}
    By using the relations
    \begin{equation*}
        \partial_tu_j=u_{j+1},
        \qquad
        \mathcal{A}_0u_j=u_{j+1}-\p_t^j G,
        \qquad 1\leq j\leq \floor{\frac{k}{2}}-1,
    \end{equation*}
    Lemma \ref{ellipticesti} shows 
    \begin{align}
        u_j\in C([0,T];H^{k-2j})
        \cap L^2(0,T;H_0^1\cap H^{k+1-2j})
    \end{align}
    and
    \begin{align}
        &\|u_j\|_{L^\infty(0,T;H^{k-2j})}
        +\|u_j\|_{L^2(0,T;H^{k+1-2j})}\\
        &\quad\lesssim_{k,T_1}
        \|u_j\|_{L^\infty(0,T;H^1)}
        +\|u_{j+1}\|_{L^\infty(0,T;H^{k-2j-2})}
        +\|u_{j+1}\|_{L^2(0,T;H^{k-2j-1})}\\
        &\qquad\qquad
        +\|\p_t^j G\|_{L^\infty(0,T;H^{k-2j-2})}
        +\|\p_t^j G\|_{L^2(0,T;H^{k-2j-1})}
    \end{align}
    for $1\leq j\leq\floor{\frac{k}{2}}-1$. Therefore, we obtain
    \begin{align}
        \sum_{j=1}^{\floor{\frac{k}{2}}}
        \left(
            \|u_j\|_{L^\infty(0,T;H^{k-2j})}
            +\|u_j\|_{L^2(0,T;H^{k+1-2j})}
        \right)
        \lesssim_{k,T_1}M_k.
    \end{align}
    Then
    \begin{align}
        w(t):=w_0+\int_0^t u_1(\tau)\,d\tau,\quad 0\leq t\leq T,
    \end{align}
    is a weak solution of \eqref{quasi1} that satisfies
    \begin{align}
        \sum_{j=1}^{\floor{\frac{k}{2}}}
        \left(
            \|\partial_t^jw\|_{L^\infty(0,T;H^{k-2j})}
            +\|\partial_t^jw\|_{L^2(0,T;H^{k+1-2j})}
        \right)
        \lesssim_{k,T_1} M_k.
    \end{align}
    Since $H^1\hookrightarrow\Bi{1/2}$, we have
    \begin{align}
        w\in C([0,T];\Bi{1/2}\cap\dot{H}_0^1)
    \end{align}
    with
    \begin{align}
        \|w\|_{L^\infty(0,T;
            \Bi{1/2}\cap\dot{H}^1)}
        \lesssim
        \|w_0\|_{\Bi{1/2}\cap\dot{H}^1}
        +T^{1/2}\|u_1\|_{L^2(0,T;H^1)}.
    \end{align}
    Applying Lemma \ref{ellipticesti} to
    $\mathcal{A}_0w=u_1-G$, we obtain
    \begin{align}
        w\in C([0,T];
        \Bi{1/2}\cap\dot{H}_0^1\cap\dot{H}_1^k)
        \cap L^2(0,T;\dot{H}_1^{k+1})
    \end{align}
    and
    \begin{align}
        \|w\|_{L^\infty(0,T;
            \Bi{1/2}\cap\dot{H}_1^k)}
        +\|w\|_{L^2(0,T;\dot{H}_1^{k+1})}
        \lesssim_{k,T_1}M_k.
    \end{align}
\end{proof}
\begin{proof}[Proof of Theorem \ref{localexisthm}]
    Let $k\geq 2$, $0<T\leq1$ and $\delta>0$; the upper bounds $T_k$ for $T$ and $\delta_k$ for $\delta$ are fixed below and depend only on $k$. Suppose that $U_0=(\sigma_0,v_0,\eta_0)\in \Bi{1/2}\cap\dot{H}^k_1$ and $(f,\tilde{\eta})\in Y_{k,T}$ satisfy
    \begin{align}
        D_k(T):=\|U_0\|_{\Bi{\frac{1}{2}}\cap\dot{H}^k_1}+\|(f,\tilde\eta)\|_{Y_{k,T}}\leq \delta
    \end{align}
    and the $\floor{(k-1)/2}$-th order compatibility conditions \eqref{compaticondi}. We shall construct a sequence $\{U_n\}_{n\geq 1}=\{(\sigma_n,v_n,\eta_n)\}$ of approximate solutions to \eqref{eqlocal} on the time interval $[0,T]$. Write \eqref{eqlocal} in the form $\partial_tU=\mathcal N(t,U)$, and define the formal initial time derivatives by $U_{0,0}=U_0$ and
    \begin{equation}
        U_{0,{j+1}}
        =\p_t^j\left.
    \mathcal{N}
    \right|_{\substack{t=0,\\ \p_t^\ell U(0)=U_{0,\ell},\ 0\leq \ell\leq j}}
    \end{equation}
    for $0\leq j\leq \floor{k/2}-1$. Then, the condition \eqref{compaticondi} implies $(v_{0,j},\eta_{0,j})\in\dot{H}^1_0$ for any $0\leq j\leq \floor{(k-1)/2}$. 
    Put
    \begin{align*}
        \mathcal{A}_{\infty}=\frac{\mu_\infty}{\rho_\infty}\Delta+\frac{\mu_\infty +\mu'_\infty}{\rho_\infty}\nabla\dive,\quad \mathcal{B}_{\infty}=\frac{\kappa_\infty}{c_\infty\rho_\infty}\Delta
    \end{align*}
    with
    \begin{align}
        \mu_\infty=\mu(\rho_\infty,\theta_\infty),\quad\mu_\infty'=\mu'(\rho_\infty,\theta_\infty),\quad \kappa_\infty=\kappa(\rho_\infty,\theta_\infty),\quad c_\infty=c_V(\rho_\infty,\theta_\infty).
    \end{align}
    For $0\leq j\leq \floor{k/2}-1$, define
    \begin{align*}
        g_j=\sum_{i=0}^j \binom{j}{i}(-\Delta)^{j-i}(v_{0,{i+1}}-\mathcal{A}_\infty v_{0,i}),\quad h_j=\sum_{i=0}^j \binom{j}{i}(-\Delta)^{j-i}(\eta_{0,{i+1}}-\mathcal{B}_\infty \eta_{0,i}),
    \end{align*}
    and set
    \begin{align}
        G^{*}=\sum_{j=0}^{\floor{\frac{k}{2}}-1} \frac{t^j}{j!}e^{t\Delta}E_{k-2}g_j,\quad H^{*}=\sum_{j=0}^{\floor{\frac{k}{2}}-1} \frac{t^j}{j!}e^{t\Delta}E_{k-2}h_j,
    \end{align}
    where $E_{k-2}$ is the extension operator defined in Lemma \ref{extend} and $e^{t\Delta}$ is the heat semigroup on $\R^3$. Then, for any $0\leq j\leq \floor{\frac{k}{2}}-1$, we have
    \begin{align}
        \partial_t^j(G^*,H^*)|_{t=0}=(v_{0,{j+1}}-\mathcal{A}_\infty v_{0,j},\ \eta_{0,{j+1}}-\mathcal{B}_\infty \eta_{0,j})\quad \mathrm{on}\quad\Omega,
    \end{align}
    so that the initial data $(v_0,\eta_0)$ satisfy the $\floor{(k-1)/2}$-th order compatibility conditions with respect to the equations:
    \begin{equation} \label{1eq}
            \left\{
        \begin{aligned}
            & \partial_t v_1 -\mathcal{A}_\infty v_1 ={G}^* \ \ \ \mathrm{in}\ \ \ (0,T)\times \Omega,\\
             & \partial_t \eta_1 - \mathcal{B}_{\infty} \eta_1 = {H}^*\ \ \ \mathrm{in}\ \ \ (0,T)\times \Omega,\\
            & v_1=0,\ \ \ \eta_1=0\ \ \ \mathrm{on}\ \ \ [0,T)\times \partial\Omega\\
            &(v_1,\eta_1)|_{t=0}=(v_0,\eta_0)\ \ \ \mathrm{on}\ \ \ \Omega.
        \end{aligned}
            \right.
    \end{equation} 
    By the energy estimate of $e^{t\Delta}$, we have
    \begin{align}
        &\partial_t^j
        ({G}^*,{H}^*)\in C([0,T];H^{k-2j-2})
        \cap L^2(0,T;H^{k-2j-1}),
        \qquad 0\leq j\leq \floor{\frac{k}{2}}-1,\\
        &\partial_t^{\floor{\frac{k}{2}}}({G}^*,{H}^*)
        \in L^2(0,T;H^{k-2\floor{\frac{k}{2}}-1})
    \end{align}
    with
    \begin{align}
        &\sum_{j=0}^{\floor{k/2}-1}
        \|\p_t^j(G^*,H^*)\|_{L^\infty(0,T;H^{k-2j-2})
                   \cap L^2(0,T;H^{k-2j-1})}\notag\\
        &\quad+\|\p_t^{\floor{k/2}}(G^*,H^*)\|_{L^2(0,T;H^{k-2\floor{k/2}-1})}
    \notag\\
    &\lesssim_k
    \sum_{j=0}^{\floor{\frac{k}{2}}-1}
    \|(g_j,h_j)\|_{H^{k-2j-2}}
    \lesssim_k D_k(T).
    \end{align}
     Thus, Lemma \ref{quasicclem} shows that there exists a solution $(v_1,\eta_1)$ of \eqref{1eq} such that
    \begin{align}
        (v_1,\eta_1)&\in C([0,T];
        \Bi{1/2}\cap\dot{H}_0^1\cap\dot{H}_1^k)
        \cap L^2(0,T;\dot{H}_1^{k+1}),\\
        \partial_t^j (v_1,\eta_1)
        &\in C([0,T];H^{k-2j})
        \cap L^2(0,T;H_0^1\cap H^{k+1-2j}),
        \qquad 1\leq j\leq \floor{\frac{k}{2}},
    \end{align}
    with
    \begin{align} \label{vetaesti1}
        &\|(v_1,\eta_1)\|_{L^\infty(0,T;
            \Bi{1/2}\cap\dot{H}_1^k)}
        +\|(v_1,\eta_1)\|_{L^2(0,T;\dot{H}_1^{k+1})}
        +\sum_{j=1}^{\floor{\frac{k}{2}}}
            \|\partial_t^j (v_1,\eta_1)\|_{L^\infty(0,T;H^{k-2j})
                      \cap L^2(0,T;H^{k+1-2j})}\notag\\
        &\lesssim_{k}D_{k}(T).
    \end{align}
    By Lemma \ref{translem}, Remark \ref{rem:transport-zeroth} and \eqref{vetaesti1}, if $D_k(T)$ is small, then the transport equation
    $\partial_t\sigma_1+v_1\cdot\nabla\sigma_1=\mathcal F[\sigma_1,v_1]$, that is,
    \begin{equation}
        \left\{
    \begin{aligned}
        & \partial_t \sigma_1 + v_1 \cdot \nabla \sigma_1 +(\dive v_1)\sigma_1= -\rho_\infty\dive v_1\ \ \ \mathrm{in}\ \ \ (0,T)\times \Omega,\\
        &\sigma_1|_{t=0}=\sigma_0\ \ \ \mathrm{on}\ \ \ \Omega.
    \end{aligned}
\right.
\end{equation}
admits a unique solution $\sigma_1\in C([0,T];\Bi{1/2}\cap\dot{H}_1^k)$ satisfying
\begin{align}
    \partial_t^j\sigma_1
    \in C([0,T];H^{k-2j})
       \cap L^2(0,T;H^{k+1-2j}),
    \qquad 1\leq j\leq \floor{\frac{k}{2}},
\end{align}
and
\begin{align} 
    \|\sigma_1\|_{L^\infty(0,T;\Bi{\frac{1}{2}}\cap\dot{H}^k_1)}+\sum_{j=1}^{\floor{\frac{k}{2}}}
        \|\partial_t^j\sigma_1\|_{L^\infty(0,T;H^{k-2j})\cap L^2(0,T;H^{k+1-2j})}\lesssim_k
            \|\sigma_0\|_{\Bi{1/2}\cap\dot H_1^k}
            +D_k(T).
\end{align}
    Set $U_1=(\sigma_1,v_1,\eta_1)$. Then, we have $U_1\in X_{k,T}$,
    \begin{align*}
        \|U_1\|_{X_{k,T}}\leq C_0 D_k(T),
    \quad
    \partial_t^jU_1(0)=U_{0,j},
    \quad 0\leq j\leq \floor{\frac{k}{2}},
    \end{align*}
    where $C_0>0$ is a constant.
    We next construct $U_n$, $n\geq 2$. Consider the system of equations: 
    \begin{equation} \label{iterationeq}
            \left\{
        \begin{aligned}
            & \partial_t \sigma_n + v_{n-1}\cdot\nabla \sigma_n= F_{n-1}\ \ \ \mathrm{in}\ \ \ (0,T)\times \Omega,\\
            & \partial_t v_n - \frac{1}{\rho_{\infty}}(\mu_\infty \Delta v_n+(\mu_\infty+\mu'_\infty)\nabla\dive v_n) =G_{n-1} \ \ \ \mathrm{in}\ \ \ (0,T)\times \Omega,\\
             & \partial_t \eta_n - \frac{\kappa_\infty}{c_\infty\rho_{\infty}}\Delta \eta_n =H_{n-1} \ \ \ \mathrm{in}\ \ \ (0,T)\times \Omega,\\
            & v_n=0,\ \ \ \eta_n=0\ \ \ \mathrm{on}\ \ \ [0,T)\times \partial\Omega\\
            &(\sigma_n,v_n,\eta_n)|_{t=0}=(\sigma_0,v_0,\eta_0)\ \ \ \mathrm{on}\ \ \ \Omega,
        \end{aligned}
            \right.
    \end{equation}
    where $n\geq 2$ and $F_{n-1}$, $G_{n-1}$ and $H_{n-1}$ are functions defined by
    \begin{align} 
        F_\ell &=-\rho_\ell\operatorname{div}v_\ell, \\
        G_\ell={}&-v_\ell\cdot\nabla v_\ell
            -\frac1{\rho_\ell}\nabla P(\rho_\ell,\theta_\ell)
            +\left(\frac{\mu_\ell}{\rho_\ell}-\frac{\mu_\infty}{\rho_\infty}\right)\Delta v_\ell\notag\\
        &+\left(\frac{\mu_\ell+\mu'_\ell}{\rho_\ell}
                  -\frac{\mu_\infty+\mu'_\infty}{\rho_\infty}\right)
                  \nabla\operatorname{div}v_\ell
            +\frac1{\rho_\ell}\nabla\mu_\ell\cdot\nabla v_\ell\notag\\
        &+\frac1{\rho_\ell}\nabla(\mu_\ell+\mu'_\ell)\operatorname{div}v_\ell
            +\frac{(\nabla v_\ell)^{\mathsf T}\nabla\mu_\ell
                        -(\dive v_\ell)\nabla\mu_\ell}{\rho_\ell}+f,\\
        H_\ell={}&-v_\ell\cdot\nabla\eta_\ell
             -\frac{\theta_\ell\partial_\theta P(\rho_\ell,\theta_\ell)}{\rho_\ell c_\ell}
                \operatorname{div}v_\ell+\frac{\Psi_\ell}{c_\ell\rho_\ell}\notag\\
        &+\left(\frac{\kappa_\ell}{\rho_\ell c_\ell}
                  -\frac{\kappa_\infty}{\rho_\infty c_\infty}\right)\Delta\eta_\ell
            +\frac{\nabla\kappa_\ell\cdot\nabla\eta_\ell}{\rho_\ell c_\ell}\notag\\
        &-\partial_t\tilde\eta-v_\ell\cdot\nabla\tilde\eta
             +\frac1{c_\ell\rho_\ell}\operatorname{div}(\kappa_\ell\nabla\tilde\eta)
    \end{align}
    for $\ell\geq 1$.
    Here 
    \begin{align}
        \rho_\ell=\rho_\infty+\sigma_\ell,\quad \theta_\ell=\theta_\infty+\eta_{\ell}+\tilde{\eta},
    \end{align}
    \begin{align}
        \mu_\ell=\mu(\rho_\ell,\theta_\ell),\quad \mu'_\ell=\mu'(\rho_\ell,\theta_\ell),\quad \kappa_\ell=\kappa(\rho_\ell,\theta_\ell),\quad c_\ell=c_V(\rho_\ell,\theta_\ell)
    \end{align}
    and
    \begin{align}
        \Psi_\ell=\Psi(\rho_\ell,v_\ell,\theta_\ell).
    \end{align}
    Define the source space $Z_{k,T}$ by
    \begin{align}
      Z_{k,T}:=\Bigl\{\Phi=(F,G,H):\quad
      &F\in L^1(0,T;\Bi{1/2}\cap\dot H_1^k),\notag\\
      &\partial_t^j\Phi\in C([0,T];H^{k-2j-2})
            \cap L^2(0,T;H^{k-2j-1}),\notag\\
      &\hspace{65pt}0\leq j\leq\floor{k/2}-1,\notag\\
      &\partial_t^{\floor{k/2}}(G,H)
         \in L^2(0,T;H^{k-2\floor{k/2}-1})\Bigr\}
    \end{align}
    with norm
    \begin{align}
      \|\Phi\|_{Z_{k,T}}:={}&
      \|F\|_{L^1(0,T;\Bi{1/2}\cap\dot H_1^k)}\notag\\
      &+\sum_{j=0}^{\floor{k/2}-1}
      \|\partial_t^j\Phi\|_{L^\infty(0,T;H^{k-2j-2})
                \cap L^2(0,T;H^{k-2j-1})}\notag\\
      &+\|\partial_t^{\floor{k/2}}(G,H)
           \|_{L^2(0,T;H^{k-2\floor{k/2}-1})}.
    \end{align}
    Let $n\geq 1$ and $C\geq C_0$. Assume that $U_n\in X_{k,T}$ satisfies
    \begin{align}
        \|U_n\|_{X_{k,T}}\leq C\delta,\quad \p_t^j U_n|_{t=0}=U_{0,j}, \quad 0\leq j\leq \floor{\frac{k}{2}};
    \end{align}
    for $n=1$ this holds by the construction of $U_1$. Then, we have
    \begin{align}
        \partial_t^jG_n(0)=v_{0,j+1}-\mathcal A_\infty v_{0,j},\quad\partial_t^jH_n(0)=\eta_{0,j+1}-\mathcal B_\infty\eta_{0,j},\quad 0\leq j\leq \floor{\frac{k}{2}}-1.
    \end{align}
    Write $\Phi_n=(F_n,G_n,H_n)=\mathcal L U_n+\mathcal D+\mathcal N_n$, where,
    with $p_1=P_\rho(\rho_\infty,\theta_\infty)$ and
    $p_2=P_\theta(\rho_\infty,\theta_\infty)$,
    \begin{align*}
        \mathcal L U&:=\Bigl(-\rho_\infty\dive v,\;
          -\frac{p_1}{\rho_\infty}\nabla\sigma-\frac{p_2}{\rho_\infty}\nabla\eta,\;
          -\frac{\theta_\infty p_2}{\rho_\infty c_\infty}\dive v\Bigr),\\
        \mathcal D&:=\Bigl(0,\;f-\frac{p_2}{\rho_\infty}\nabla\tilde\eta,\;
          -\partial_t\tilde\eta+\frac{\kappa_\infty}{\rho_\infty c_\infty}\Delta\tilde\eta\Bigr),
    \end{align*}
    and $\mathcal N_n$ collects the remaining terms, each of which contains a
    factor vanishing at $(U_n,\tilde\eta)=0$.
    Lemma \ref{bilem} and Corollary \ref{cor:critical-multiplier-norm} give
    $\|\mathcal N_n\|_{Z_{k,T}}\lesssim C\delta(\|U_n\|_{X_{k,T}}+\delta)$, and
    $\|\mathcal D\|_{Z_{k,T}}\lesssim\|(f,\tilde\eta)\|_{Y_{k,T}}\leq\delta$
    because $T\leq1$.
    The linear part carries no small coefficient; its $L^\infty$-in-time norms
    are estimated through the initial values. Since
    $\partial_t^jU_n(0)=U_{0,j}$, for $0\leq j\leq\floor{k/2}-1$ and
    $0\leq t\leq T$,
    \begin{align*}
        \|\partial_t^j\mathcal L U_n(t)\|_{H^{k-2j-2}}
        &\leq\|\mathcal L U_{0,j}\|_{H^{k-2j-2}}
          +\int_0^t\|\partial_t^{j+1}\mathcal L U_n\|_{H^{k-2j-2}}\,d\tau\\
        &\lesssim\delta+T^{\frac12}\|\partial_t^{j+1}U_n\|_{L^2(0,T;H^{k-2j-1})}.
    \end{align*}
    The remaining norms of $\mathcal L U_n$ in $Z_{k,T}$ are $L^1$ or $L^2$ in
    time of quantities bounded in $L^\infty(0,T)$ or $L^2(0,T)$ by
    $\|U_n\|_{X_{k,T}}$, so H\"older's inequality in time gives a factor
    $T^{1/2}$. Hence
    $\|\mathcal L U_n\|_{Z_{k,T}}\lesssim\delta+T^{1/2}\|U_n\|_{X_{k,T}}$.
    Consequently, there exists $C_1>0$ such that
    \begin{align}
        C_1^{-1}\|(F_n,G_n,H_n)\|_{Z_{k,T}}\leq  (T^{\frac{1}{2}}+C\delta)\|U_{n}\|_{X_{k,T}}+\delta \leq C(T^{\frac{1}{2}}+C\delta)\delta+\delta.
    \end{align}
    By the above values of $\partial_t^j(G_n,H_n)(0)$, the data of the system \eqref{iterationeq} with $n$ replaced by $n+1$ satisfy the $\floor{(k-1)/2}$-th order compatibility conditions.
     Hence Lemma \ref{translem} and Lemma \ref{quasicclem} show that this system has a unique solution $U_{n+1}\in X_{k,T}$, and that there is a constant $C_2>0$, depending only on $k$, such that
     \begin{align}
         \|U_{n+1}\|_{X_{k,T}}\leq C_2(\|U_0\|_{\Bi{\frac{1}{2}}\cap\dot{H}_1^k}+\|(F_n,G_n,H_n)\|_{Z_{k,T}})\leq C_2((1+C_1)+C_1C(T^{\frac{1}{2}}+C\delta))\delta.
     \end{align}
     Moreover, $\p_t^jU_{n+1}|_{t=0}=U_{0,j}$ for $0\leq j\leq\floor{k/2}$, by the equations \eqref{iterationeq} and the definition of $U_{0,j}$.
     Therefore, if we take $C$, $T$ and $\delta$ satisfying
    \begin{align}
         C\geq \max\{1,C_0,2C_2(1+C_1)\}
    \end{align}
    and
    \begin{align}
        C_1C_2(T^{\frac{1}{2}}+C\delta)\leq\frac{1}{2},
    \end{align}
    then, by induction, we obtain a sequence $\{U_n\}_{n\geq 1}\subset X_{k,T}$ such that $U_n$ is a solution of \eqref{iterationeq} for every $n\geq 2$ and
     \begin{align}
         \|U_n\|_{X_{k,T}}\leq C \delta,\qquad n\geq 1.
     \end{align}
     The sequence does not depend on $\delta$, and neither do the constants $C$, $C_1$ and $C_2$. Since the above conditions remain valid when $\delta$ is decreased, as long as $\delta\geq D_k(T)$, we also have $\|U_n\|_{X_{k,T}}\leq CD_k(T)$.
     Set 
     \begin{align}
         \tilde X_T=\{(\sigma,v,\eta)\mid \sigma\in C([0,T];\Bi{\frac{1}{2}}\cap\dot{H}^1),(v,\eta)\in C([0,T];\dot{H}^1_0)\cap L^2(0,T;\dot{H}_1^2)\}.
     \end{align}
     We next show the convergence of the sequence $\{U_n\}_{n\geq 1}$ in $\tilde X_T$ norm. Put
     \begin{align}
         \check{U}_n=(\check{\sigma}_n,\check{v}_n,\check{\eta}_n):=(\sigma_n-\sigma_{n-1},v_n-v_{n-1},\eta_n-\eta_{n-1})
     \end{align}
     for $n\geq 2$. Let $n\geq 3$. Since, by \eqref{iterationeq}, the function $\check{\sigma}_{n}$ is a solution of
    \begin{align}
        \left\{
        \begin{aligned}
            & \partial_t \check{\sigma}_n + v_{n-1} \cdot \nabla \check{\sigma}_n = -\check{v}_{n-1}\cdot \nabla \sigma_{n-1}+F_{n-1}-F_{n-2}\ \ \ \mathrm{in}\ \ \ (0,T)\times \Omega,\\
            &\check{\sigma}_n|_{t=0}=0\ \ \ \mathrm{on}\ \ \ \Omega,
        \end{aligned}
    \right.
    \end{align}
    Lemma \ref{translem} yields
    \begin{align}
        \|\check{\sigma}_n\|_{C([0,T];\Bi{\frac{1}{2}}\cap\dot{H}^1)}\lesssim \|-\check{v}_{n-1}\cdot \nabla \sigma_{n-1}+F_{n-1}-F_{n-2}\|_{L^1(0,T;\Bi{\frac{1}{2}}\cap\dot{H}^1)}\lesssim (\delta+T^{\frac{1}{2}})\|\check{U}_{n-1}\|_{\tilde X_T}. 
    \end{align}
    The functions $(\check{v}_n,\check{\eta}_n)$ are solutions of the parabolic equations
    \begin{align}
        \left\{
        \begin{aligned}
            & \partial_t \check{v}_n -\mathcal{A}_\infty\check{v}_n =G_{n-1}-G_{n-2} \ \ \ \mathrm{in}\ \ \ (0,T)\times \Omega,\\
             & \partial_t \check{\eta}_n - \mathcal{B}_\infty \check{\eta}_n =H_{n-1}-H_{n-2} \ \ \ \mathrm{in}\ \ \ (0,T)\times \Omega,\\
            & \check{v}_n=0,\ \ \ \check{\eta}_n=0\ \ \ \mathrm{on}\ \ \ [0,T)\times \partial\Omega\\
            &(\check{v}_n,\check{\eta}_n)|_{t=0}=0\ \ \ \mathrm{on}\ \ \ \Omega.
        \end{aligned}
    \right.
    \end{align}
    By Lemma \ref{bilem}, we have the estimate 
    \begin{align}
        \|(G_{n-1}-G_{n-2},H_{n-1}-H_{n-2})\|_{L^2(0,T;L^2)}\lesssim (\delta+T^{\frac{1}{2}})\|\check{U}_{n-1}\|_{\tilde X_T}.
    \end{align}
    Lemma \ref{quasicclowlem} shows $(\check{v}_n,\check{\eta}_n)\in L^\infty(0,T;{H}^1_0)\cap L^2(0,T;H^2)$ and
    \begin{align}
        \|(\check{v}_n,\check{\eta}_n)\|_{L^\infty(0,T;{H}^1_0)\cap L^2(0,T;H^2)}\lesssim (\delta+T^{\frac{1}{2}})\|\check{U}_{n-1}\|_{\tilde X_T}
    \end{align}
    for $n\geq 3$.
    We now fix $\delta_k$ and $T_k$, depending only on $k$, so small that for $\delta\leq\delta_k$ and $T\leq T_k$ the above conditions on $\delta$ and $T$ hold and $\|\check U_n\|_{\tilde X_T}\leq\frac12\|\check U_{n-1}\|_{\tilde X_T}$ for $n\geq 3$. Then $\{U_n\}_{n\geq 1}$ converges strongly in $\tilde{X}_T$ to some $U=(\sigma,v,\eta)$, which is a solution of \eqref{eqlocal}. Moreover, by weak compactness in the Hilbert spaces $L^2(0,T;\dot H_1^{k+1})$ and $L^2(0,T;H^{k+1-2j})$, we have
    \begin{align}
        \|(v,\eta)\|_{L^2(0,T;\dot{H}_1^{k+1})}+\sum_{j=1}^{\left\lfloor\frac{k}{2}\right\rfloor}\|\p_t^jU\|_{L^2(0,T;H^{k+1-2j})}\lesssim_{k} D_{k}(T).
    \end{align}
    By the fundamental theorem of calculus and the embedding
$H^{k-1}\hookrightarrow\Bi{1/2}$, we have
\begin{align*}
    \|U(t)-U(s)\|_{\Bi{1/2}}
    &\lesssim \int_s^t
    \|\partial_tU(\tau)\|_{H^{k-1}}\,d\tau\\
    &\lesssim_{k}|t-s|^{1/2}D_k(T)
\end{align*}
for $0\leq s<t\leq T$.
Hence $U\in C([0,T];\Bi{1/2})$.
Moreover, since
\begin{align}
    \nabla(v,\eta)\in L^2(0,T;H^k)
    \cap H^1(0,T;H^{k-2}),
\end{align}
the Lions--Magenes trace theorem \cite{LionsMagenes1972} yields
\begin{align}
    (v,\eta)\in
    C([0,T];\dot H_0^1\cap\dot H_1^k).
\end{align}
Lemma \ref{bilem} gives
$\mathcal F[\sigma,v]\in
L^1(0,T;\Bi{1/2}\cap\dot H_1^k)$.
Thus, Lemma \ref{translem} implies
$\sigma\in C([0,T];\Bi{1/2}\cap\dot H_1^k)$.
Finally, differentiating \eqref{eqlocal} and using
the assumptions on $(f,\tilde\eta)$ and Lemma \ref{bilem},
we obtain by induction
\begin{align}
    \partial_t^jU\in C([0,T];H^{k-2j}),
    \qquad 1\leq j\leq\floor{\frac{k}{2}}.
\end{align}
Therefore, we have $U\in X_{k,T}$ and
\begin{align}
    \|U\|_{X_{k,T}}\lesssim_{k}D_k(T).
\end{align}

It remains to prove the uniqueness. Let $U'=(\sigma',v',\eta')\in X_{k,T}$
be another solution of \eqref{eqlocal} with the same data, whose density
and temperature take values in the neighborhood of
$(\rho_\infty,\theta_\infty)$ on which the constitutive assumptions hold,
and put $\check U=(\check\sigma,\check v,\check\eta):=U-U'$.
Since $\check U(0)=0$ and $\partial_t\check U\in C([0,T];L^2)$, we have
$\check U\in C^1([0,T];L^2)$, although $U$ and $U'$ themselves need not be
square-integrable; moreover,
$(\check v,\check\eta)\in C([0,T];H^1_0)\cap L^2(0,T;H^2)$.
We subtract the two systems \eqref{eqlocal}, take the $L^2$ inner product
of the difference of the first equations with $\check\sigma$ and of the
differences of the second and third equations with $\check v$ and
$\check\eta$, and integrate by parts in the second-order terms and in the
terms containing derivatives of $\check\sigma$. Since $\mu$, $\mu+\mu'$,
$\kappa$, $c_V$ and the densities are bounded from below by positive
constants, the H\"older, Sobolev and Young inequalities give
\[
    \frac{d}{dt}\|\check U(t)\|_2^2
    +c\|\nabla(\check v,\check\eta)(t)\|_2^2
    \leq a(t)\|\check U(t)\|_2^2
    \qquad\text{for a.e. }t\in(0,T),
\]
where $c>0$ and
\[
    a(t)=C\bigl(1+\|(v,\eta)(t)\|_{\dot H_1^3}^2
               +\|(v',\eta')(t)\|_{\dot H_1^3}^2\bigr),
\]
with a constant $C$ depending on the norms of $U$ and $U'$ in
$L^\infty(0,T;\dot H_1^2)$ and of $\tilde\eta$ in
$L^\infty(0,T;\dot H_1^3)$; the force $f$ cancels in the difference.
Here we used
$\|\nabla w\|_\infty+\|\nabla^2w\|_3\lesssim\|w\|_{\dot H_1^3}$ for the
coefficients containing second derivatives of $(v',\eta',\tilde\eta)$ or
first derivatives of $(v,v',\eta',\tilde\eta)$.
Since $k\geq 2$, we have $a\in L^1(0,T)$, and Gr\"onwall's inequality
yields $\check U=0$.
\end{proof}

\section{Linear analysis}\label{sec:linear}
This section is devoted to deriving estimates for the linearized equations associated with \eqref{eq}. We begin by considering the following constant-coefficient linear system:
\begin{align} \label{linprob0}
        \left\{
            \begin{aligned}
                &\partial_t \sigma+\gamma\dive v= F\ \ \ \ \mathrm{in}\ \ \ (0,T)\times\Omega\\
                &\p_t v - \alpha\Delta v-(\alpha+\alpha')\nabla\dive v+\gamma\nabla\sigma+\omega\nabla\eta=G\ \ \ \mathrm{in}\ \ \ (0,T)\times\Omega \\
                &\p_t \eta +\omega \dive v- \beta \Delta \eta=H\ \ \ \mathrm{in}\ \ \ (0,T)\times\Omega\\
                & v=0,\ \ \ \eta=0\ \ \ \mathrm{on}\ \ \ [0,T)\times \partial\Omega\\
            &(\sigma,v,\eta)|_{t=0}=(\sigma_0,v_0,\eta_0)\ \ \ \mathrm{on}\ \ \Omega,
            \end{aligned}
        \right.
\end{align}
where $T>0$, $\sigma=\sigma(t,x)$, $v=(v^1,v^2,v^3)(t,x)$ and $\eta=\eta(t,x)$ are unknown functions. 
Here, $F=F(t,x)$, $G=(G^1,G^2,G^3)(t,x)$, $H=H(t,x)$ are given source terms and $\alpha,\beta,\gamma,\omega$ are positive constants and $\alpha'$ is a constant satisfying 
\begin{align}
    \frac{2}{3}\alpha+\alpha'\geq 0.
\end{align}
With $U=(\sigma,v,\eta)^\mathsf{T}$ and $\Phi=(F,G,H)^\mathsf{T}$, the system \eqref{linprob0} is written in the form
\begin{align}
    \left\{
            \begin{aligned}
                &\partial_t U-AU= \Phi\ \ \ \ \mathrm{in}\ \ \ (0,T)\times\Omega\\
                & v=0,\ \ \ \eta=0\ \ \ \mathrm{on}\ \ \ [0,T)\times \partial\Omega\\
                &U|_{t=0}=U_0\ \ \ \mathrm{on}\ \ \Omega,
            \end{aligned}
        \right.
\end{align}
where $U_0=(\sigma_0,v_0,\eta_0)^\mathsf{T}$ and $A$ is a linear operator defined by 
\begin{align}
    A=\left[\begin{matrix*}
        0 & -\gamma\dive & 0\\
        -\gamma \nabla & \alpha\Delta +(\alpha+\alpha')\nabla \dive  &- \omega\nabla\\
        0 & - \omega\dive & \beta\Delta
    \end{matrix*}\right].
\end{align}
For $a,b\in\mathbb{Z}$, we define the function spaces
$\dot{H}^{a,b}=\dot{H}^{a,b}(\Omega)$ and $H^{a,b}=H^{a,b}(\Omega)$ by
\begin{align}
        \dot{H}^{a,b}=\{(\sigma,v,\eta)\mid \sigma\in \dot{H}^a,(v,\eta)\in \dot{H}^b\}
\end{align}
and
\begin{align}
        H^{a,b}=\{(\sigma,v,\eta)\mid \sigma\in H^a,(v,\eta)\in H^b\}.
\end{align}

The following local energy-decay estimates are due to Kobayashi \cite{Kobayashi1997} and Kobayashi--Shibata \cite{KobayashiShibata1999}.
\begin{lem} \label{localdecaylem}
    The operator $A$ generates an analytic semigroup
    $\{e^{tA}\}_{t\geq0}$ on $H^{1,0}$, with domain
    \begin{align}
        \mathcal{D}(A)
        =
        \bigl\{
            (\sigma,v,\eta)\in H^{1,2}
            \bigm|
            (v,\eta)\in H_0^1
        \bigr\}.
    \end{align}
    For every $U_0\in H^{1,0}$, 
    \begin{align}
        \|e^{tA}U_0\|_{H^1}
        \lesssim
        t^{-\frac12}\|U_0\|_{H^{1,0}},
        \qquad 0<t\leq1.
    \end{align}
    Let $R>0$ be large enough so that
    $\mathbb R^3\setminus\Omega\subset B_R(0)$, and set
    \begin{align}
        \Omega_R:=\Omega\cap B_R(0).
    \end{align}
    Then, for every $U_0\in H^{1,0}$ satisfying
    $\operatorname{supp}U_0\subset\Omega_R$, we have
    \begin{align}
        \|A e^{tA}U_0\|_{H^{1,2}(\Omega_R)}
        \lesssim_R
        t^{-\frac32}\|U_0\|_{H^{1,0}},
        \qquad t\geq1.
    \end{align}
    If $U_0=(\sigma_0,v_0,\eta_0)$ satisfies 
    \begin{align}
        \int_\Omega\sigma_0\,dx=0,
    \end{align}
    then
    \begin{align}
        \|e^{tA}U_0\|_{H^{1,2}(\Omega_R)}
        \lesssim_R
        t^{-\frac32}\|U_0\|_{H^{1,0}},
        \qquad t\geq1.
    \end{align}
\end{lem}

We will use the following local existence result in $H^1$.
\begin{lem} \label{A1local}
    Let $T_1>0$. Suppose that $U_0=(\sigma_0,v_0,\eta_0)\in H^{1}$, $(v_0,\eta_0)\in H^1_0$ and $\Phi=(F,G,H)\in C([0,T_1];H^{1,0})$. Then, there exists $U=(\sigma,v,\eta)\in C([0,T_1];H^1)$ such that $(\sigma,v,\eta)$ is a solution of \eqref{linprob0} satisfying $(v,\eta)\in C([0,T_1];H^1_0)\cap L^2(0,T_1;H^{2})$ and
    \begin{align} \label{A1localesti1}
        \|U\|_{L^\infty(0,T_1;H^1)}+\|(v,\eta)\|_{L^2(0,T_1;H^{2})}\lesssim_{T_1} \|U_0\|_{H^1}+\|\Phi\|_{L^\infty(0,T_1;H^{1,0})}.
    \end{align}
\end{lem}

\begin{proof}
    Consider the map $(u,\zeta)=\mathcal{T}_{\Phi,T_0}(\tilde{u},\tilde{\zeta})$ with $T_0$, $0<T_0\leq T_1$ defined by 
    \begin{align} 
        \left\{
            \begin{aligned}
                &\p_t u - \alpha\Delta u-(\alpha+\alpha')\nabla\dive u=-\gamma\nabla\left(\sigma_0+\int_0^t(F-\gamma\dive\tilde{u}) d\tau \right)-\omega\nabla\tilde{\zeta}+G\ \ \ \mathrm{in}\ \ \ (0,T_0)\times\Omega \\
                &\p_t \zeta - \beta \Delta \zeta=-\omega \dive \tilde{u}+H \ \ \ \mathrm{in}\ \ \ (0,T_0)\times\Omega\\
                & u=0,\ \ \ \zeta=0\ \ \ \mathrm{on}\ \ \ [0,T_0)\times \partial\Omega\\
            &(u,\zeta)|_{t=0}=(v_0,\eta_0)\ \ \ \mathrm{on}\ \ \Omega
            \end{aligned}
        \right.
    \end{align}
    for $(\tilde{u},\tilde{\zeta})\in C([0,T_0];H^1_0)\cap L^2(0,T_0;H^{2})$. By Lemma \ref{quasicclowlem}, in its vector and scalar forms, the map $(u,\zeta)=\mathcal{T}_{\Phi,T_0}(\tilde{u},\tilde{\zeta})\in C([0,T_0];H_0^1)\cap L^2(0,T_0;H^2) $ is well-defined and satisfies
    \begin{align}
        \|(u,\zeta)\|_{L^\infty(0,T_0;H^1)\cap L^2(0,T_0;H^{2})}\lesssim_{T_1} \|U_0\|_{H^1} +\|(\tilde u,\tilde \zeta)\|_{L^\infty(0,T_0;H^1)\cap L^2(0,T_0;H^{2})}+\|\Phi\|_{L^\infty(0,T_0;H^{1,0})}
    \end{align}
    and
    \begin{align}
        \|(u_1,\zeta_1)-(u_2,\zeta_2)\|_{L^\infty(0,T_0;H^1)\cap L^2(0,T_0;H^2)}\leq C (T_0+T_0^{\frac{1}{2}})\|(\tilde{u}_1,\tilde{\zeta}_1)-(\tilde{u}_2,\tilde{\zeta}_2)\|_{L^\infty(0,T_0;H^1)\cap L^2(0,T_0;H^2)}
    \end{align}
    for $(u_1,\zeta_1)=\mathcal{T}_{\Phi,T_0}(\tilde{u}_1,\tilde{\zeta}_1)$, $(u_2,\zeta_2)=\mathcal{T}_{\Phi,T_0}(\tilde{u}_2,\tilde{\zeta}_2)$ with $(\tilde{u}_1,\tilde{\zeta}_1), (\tilde{u}_2,\tilde{\zeta}_2)\in C([0,T_0];H^1)\cap L^2(0,T_0;H^2)$. Here $C>0$ is a constant depending only on $T_1$ and the coefficients of \eqref{linprob0}. Fix $T_0\in(0,T_1]$ such that $C(T_0+T_0^{1/2})<1$. Then the contraction mapping principle implies that there exists a unique $(v,\eta)\in C([0,T_0];H^1_0)\cap L^2(0,T_0;H^2)$ such that $(v,\eta)=\mathcal{T}_{\Phi,T_0}(v,\eta)$. With
    \begin{align}
        \sigma(t)=\sigma_0+\int_0^t (F-\gamma \dive\,v )d\tau,
    \end{align}
    the triple $(\sigma,v,\eta)$ is a solution of \eqref{linprob0} on $[0,T_0]$, and its norm on the left-hand side of \eqref{A1localesti1}, with $T_1$ replaced by $T_0$, is bounded by a constant multiple of $\|U_0\|_{H^1}+\|\Phi\|_{L^\infty(0,T_0;H^{1,0})}$.
    Since the system is linear and $T_0$ does not depend on the data, the same argument applies successively on the intervals $[jT_0,(j+1)T_0]\cap[0,T_1]$, $j\geq 1$, with initial data $(\sigma,v,\eta)(jT_0)\in H^1$, $(v,\eta)(jT_0)\in H^1_0$. After finitely many steps we obtain a solution on $[0,T_1]$, and adding the estimates on the subintervals gives \eqref{A1localesti1}.
\end{proof}

On the whole space $\R^3$, the semigroup generated by $A$ is the Fourier multiplier
\begin{align}
    e^{t\hat A(D)}V:=\mathcal{F}^{-1}[e^{t\hat{A}(\xi)}\hat{V}],
\end{align}
where $V=(V_1,\ldots, V_5)\in \mathcal{S}'(\R^3)$ and $\hat{A}(\xi)$, $\xi\in\R^3$, is the matrix given by
\begin{align}
    \hat{A}(\xi)=\left[\begin{matrix*}
        0 & -i\gamma\xi^{\mathsf{T}}& 0\\
        -i\gamma \xi & -\alpha|\xi|^2 -(\alpha+\alpha')\xi\otimes \xi  &- i\omega\xi\\
        0 & - i\omega\xi^{\mathsf{T}} & -\beta|\xi|^2
    \end{matrix*}\right].
\end{align}
The notation $e^{tA}$ is reserved for the semigroup on the exterior domain $\Omega$ in Lemma \ref{localdecaylem}.
The matrix $e^{t\hat{A}(\xi)}$ satisfies the following estimate.
\begin{lem} \label{lambdalow}
 There exists a constant $c>0$ such that
    \begin{align} \label{xieesti}
        |e^{t\hat{A}(\xi)}|\lesssim e^{-c\frac{|\xi|^2}{1+|\xi|^2}t}
    \end{align}
    for any $\xi\in\R^3$ and $t\geq 0$.
\end{lem}
\begin{proof}
    Let $\xi\in\R^3$ and $V\in \mathbb{C}^5$. We set $W(t)=(\sigma,v,\eta)(t):=e^{t\hat{A}(\xi)}V$ and 
    \begin{align}
        E_{\ep}(t)=|W|^2+\frac{\ep}{1+|\xi|^2}\operatorname{Re}(v\cdot \overline{i\xi \sigma})
    \end{align}
    for $t\geq 0$ and $\ep>0$.
    If $\ep>0$ is small, then we have
    \begin{align}
        E_{\ep}\simeq|W|^2
    \end{align}
    and there is a constant $c>0$ such that
    \begin{align}
        \frac{d}{dt}E_\ep+c \frac{|\xi|^2}{1+|\xi|^2}E_\ep\leq 0.
    \end{align}
    Thus, Gr\"{o}nwall's inequality implies 
    \begin{align}
        |e^{t\hat{A}(\xi)}V|^{2}\lesssim e^{-c\frac{|\xi|^2}{1+|\xi|^2}t}|V|^2
    \end{align}
    for any $t\geq 0$.
\end{proof}

\begin{lem} \label{wholedecay}
    Let $s_0\leq s$ and $1\leq r\leq \infty$. Then, the following estimates hold.
    \begin{enumerate}
        \item[\textup{(i)}] 
        For any $V_0\in \Br{s_0}(\R^3)\cap \Br{s}(\R^3)$, we have
            \begin{align} \label{R3decay}
                \|e^{t\hat A(D)}V_0\|_{\Br{s}(\R^3)}\lesssim (1+t)^{-\frac{s-s_0}{2}}\|V_0\|_{\Br{s_0}(\R^3)\cap \Br{s}(\R^3)},\ \ \ t\geq 0.
            \end{align}
        For any $\Phi\in L^\infty(0,\infty;\Bi{s-2}(\R^3)\cap \dot{H}^{1,0}(\R^3))$, if $s< 1$, then 
            \begin{align} \label{R3duhamel}
                \left\|\int_0^t e^{\tau\hat A(D)}\Phi(t-\tau) d\tau \right\|_{L^{\infty}(0,\infty;\Bi{s}(\R^3)\cap\dot{H}^1(\R^3))}\lesssim \|\Phi\|_{ L^\infty(0,\infty;\Bi{s-2}(\R^3)\cap  \dot{H}^{1,0}(\R^3))}.
            \end{align}
        \item[\textup{(ii)}]
        Assume that $-3/2<s_0\leq1/2\leq  s< 1$ and
        \begin{align}
            \Phi \in L^\infty(0,\infty;\Bi{-\frac{3}{2}}(\R^3)\cap \dot{H}^{1,0}(\R^3)).
        \end{align}
        Then, for any $T>0$, we have
        \begin{align} \label{R3duhameldecay}
            \sup_{s_0\leq \tilde{s}\leq s}\sup_{0\leq t\leq T}(1+t)^{\frac{\tilde{s}-s_0}{2}}\left\|\int_0^t e^{\tau\hat A(D)}\Phi(t-\tau) d\tau \right\|_{\Bi{\tilde s}(\R^3)\cap\dot{H}^1(\R^3)}
            \lesssim D_{s,s_0}(T),
        \end{align}
        where
        \begin{align}
            D_{s,s_0}(T)=\sup_{\frac{1}{2}\leq\tilde{s}\leq s}\sup_{0\leq t\leq T}(1+t)^{\frac{\tilde{s}-s_0}{2}}\|\Phi(t)\|_{ \Bi{\tilde{s}-2}(\R^3)\cap \dot{H}^{1,0}(\R^3)}.
        \end{align}
    \end{enumerate}
\end{lem}

\begin{proof}
    Let $0<r_1<r_0$, and let $\psi_\ell,\psi_h\in C^{\infty}(\R^3)$ be non-negative cut-off functions satisfying $\operatorname{supp}\psi_{\ell}\subset B_{r_0}(0)$, $\psi_\ell=1$ on $B_{r_1}(0)$ and 
    \begin{align}
        \psi_\ell+\psi_h=1\ \ \ \mathrm{on}\ \ \ \R^3.
    \end{align}
    We set 
    \begin{align}
        e^{t\hat A(D)}_\ell U_0= \mathcal{F}^{-1} [\psi_\ell e^{t\hat{A}}\hat{U}_0],\ \ \ e^{t\hat A(D)}_h U_0= \mathcal{F}^{-1} [\psi_h e^{t\hat{A}}\hat{U}_0].
    \end{align}
    By Lemma \ref{lambdalow}, for any $j\in \mathbb{Z}$, we have
    \begin{align} \label{R3L}
        2^{js}\|\delj e^{t\hat A(D)}_\ell U_0\|_{L^2(\R^3)} \lesssim 2^{j(s-s_0)}e^{-c_1 2^{2j}t} 2^{js_0}\|\delj U_0\|_{L^2(\R^3)}
    \end{align}
    and
    \begin{align} \label{R3H}
        2^{js}\|\delj e^{t\hat A(D)}_h U_0\|_{L^2(\R^3)} \lesssim 2^{js}e^{-c_2 t} \|\delj U_0\|_{L^2(\R^3)}.
    \end{align}
    Since 
    \begin{align} \label{ejtweight}
        \sup_{j\in\mathbb{Z}}2^{j(s-s_0)}t^{\frac{s-s_0}{2}}e^{-c_1 2^{2j}t},\ \ \  \sup_{j\in \mathbb{Z}}\int_0^\infty 2^{2j}e^{-c_1 2^{2j}t} dt <\infty,
    \end{align}
    \eqref{R3L} and \eqref{R3H} imply the estimates \eqref{R3decay} and 
    \begin{align} \label{tempetal}
        \left\|\int_0^t e^{\tau\hat A(D)}_\ell \Phi(t-\tau) d\tau \right\|_{L^{\infty}(0,\infty;\Bi{s}(\R^3))}\lesssim \|\Phi\|_{ L^\infty(0,\infty;\Bi{s-2}(\R^3))}.
    \end{align}
    We show the estimate \eqref{R3duhameldecay} for $e^{t\hat A(D)}_\ell$. Let $T>0$ and take $\tilde{s}$ with $s_0\leq \tilde{s} \leq s$. Put
    \begin{align}
        \quad d_1=\frac{1}{4}-\frac{s_0}{2},\quad d_2=\frac{s-s_0}{2}
    \end{align}
    and
    \begin{align}
        W_\ell(t)=\int_0^te^{\tau\hat A(D)}_\ell\Phi(t-\tau)d\tau,\quad 0\leq t\leq T.
    \end{align}
    Note that $\delj e^{\tau\hat A(D)}_\ell=0$ unless $2^j\lesssim r_0$, that $\|\delj\Phi(t)\|_{L^2(\R^3)}\leq 2^{\frac32j}D_{s,s_0}(T)$, and that $\tilde s+3/2>0$. Hence \eqref{R3L} gives the estimate in $0\leq t\leq \min\{2,T\}$:
    \begin{align}
        \sup_{0\leq t\leq \min\{2,T\}}(1+t)^{\frac{\tilde{s}-s_0}{2}}\|W_\ell(t)\|_{\Bi{\tilde s}(\R^3)}
        \lesssim \sup_{2^j\lesssim r_0}2^{(\tilde s+\frac32)j}D_{s,s_0}(T)\lesssim D_{s,s_0}(T).
    \end{align}
    Thus, it suffices to show the case $2\leq t\leq T$. For any $j\in\mathbb{Z}$ with $t2^{2j}\leq 1$, by \eqref{R3L}, we have
    \begin{align}
        &t^{\frac{\tilde{s}-s_0}{2}}2^{\tilde s j}
               \|\delj W_\ell(t)\|_{L^2(\R^3)}\notag\\
        &\quad\lesssim t^{\frac{\tilde{s}-s_0}{2}}2^{(\tilde s+\frac32)j}
          \int_0^t e^{-c_1 2^{2j}(t-\tau)}(1+\tau)^{-d_1}d\tau\,D_{s,s_0}(T)\notag\\
        &\quad\lesssim (t2^{2j})^{\frac{2\tilde s+3}{4}}D_{s,s_0}(T)
            \leq D_{s,s_0}(T).
    \end{align}
    We next consider the case $t 2^{2j}>1$. We decompose $W_\ell(t)=W_{\ell,1}(t)+W_{\ell,2}(t)$, where 
    \begin{align}
        W_{\ell,1}(t)=\int_0^{\frac{t}{2}}e^{\tau\hat A(D)}_\ell\Phi(t-\tau)d\tau,\quad W_{\ell,2}(t)=\int_{\frac{t}{2}}^t e^{\tau\hat A(D)}_\ell\Phi(t-\tau)d\tau.
    \end{align}
    By \eqref{R3decay} and \eqref{ejtweight}, we have
    \begin{align}
        &t^{\frac{\tilde{s}-s_0}{2}}2^{\tilde s j}
            \|\delj W_{\ell,1}(t)\|_{L^2(\R^3)}\notag\\
        &\quad\lesssim t^{\frac{\tilde s-s_0}{2}}2^{(\tilde{s}+2-s)j}
             \left(1+\frac t2\right)^{-d_2}
             \int_0^{t/2}e^{-c_12^{2j}\tau}d\tau\,D_{s,s_0}(T)\notag\\
        &\quad\lesssim(t2^{2j})^{\frac{\tilde{s}-s}{2}}D_{s,s_0}(T)
             \lesssim D_{s,s_0}(T),
    \end{align}
    and, since $0\leq d_1<1$, we have
    \begin{align}
        &t^{\frac{\tilde{s}-s_0}{2}}2^{\tilde s j}
              \|\delj W_{\ell,2}(t)\|_{L^2(\R^3)}\notag\\
        &\quad\lesssim t^{\frac{\tilde s-s_0}{2}}2^{(\tilde{s}+\frac32)j}
             e^{-\frac{c_1}{2}2^{2j}t}
             \int_{t/2}^t(1+t-\tau)^{-d_1}d\tau\,D_{s,s_0}(T)\notag\\
        &\quad\lesssim (t2^{2j})^{\frac{2\tilde s+3}{4}+1}
               e^{-\frac{c_1}{2}2^{2j}t}D_{s,s_0}(T)
               \lesssim D_{s,s_0}(T).
    \end{align}
    Thus, we obtain
    \begin{align} \label{templowdecay}
        \sup_{0\leq t\leq T}t^{\frac{\tilde{s}-s_0}{2}}\|W_\ell(t)\|_{\Bi{\tilde{s}}(\R^3)}\lesssim D_{s,s_0}(T).
    \end{align}
    Moreover, since $s<1$ and the Fourier transform of $W_\ell(t)$ is supported in $B_{r_0}(0)$, we have
    \begin{align} \label{templowH1}
        \|W_\ell(t)\|_{\dot H^1(\R^3)}\lesssim \|W_\ell(t)\|_{\Bi{s}(\R^3)}.
    \end{align}
    We next consider $e^{t\hat A(D)}_h$. Set $\Phi_{h}=(F_h,G_h,H_h):=\mathcal F^{-1}[\psi_h\hat\Phi]$ and
    \begin{align}
        W_{h}(t)=(\sigma_h,v_h,\eta_h):=\int_0^t e^{\tau\hat A(D)}_h \Phi(t-\tau)d\tau,\quad 0\leq t\leq T.
    \end{align}
    Since $W_h$ is a solution of
    \begin{align} \label{linprob111}
        \left\{
            \begin{aligned}
                &\partial_t \sigma_h+\gamma\dive v_h= F_h\ \ \ \ \mathrm{in}\ \ \ (0,T)\times\R^3\\
                &\p_t v_h - \alpha\Delta v_h-(\alpha+\alpha')\nabla\dive v_h+\gamma\nabla\sigma_h+\omega\nabla\eta_h=G_h\ \ \ \mathrm{in}\ \ \ (0,T)\times\R^3 \\
                &\p_t \eta_h +\omega \dive v_h- \beta \Delta \eta_h=H_h\ \ \ \mathrm{in}\ \ \ (0,T)\times\R^3,
            \end{aligned}
        \right.
\end{align}
for any $0< t< T$, we have
    \begin{align}
        &\frac12\frac{d}{dt}\|\nabla W_h\|_{L^2(\R^3)}^2
        +\alpha\|\nabla^{2}v_h\|_{L^2(\R^3)}^2\notag\\
        &\quad+(\alpha+\alpha')\|\nabla\dive v_h\|_{L^2(\R^3)}^2
        +\beta\|\nabla^{2}\eta_h\|_{L^2(\R^3)}^2
        =\langle\nabla W_h,\nabla\Phi_h\rangle
    \end{align}
    and
    \begin{align}
        &\frac{d}{dt}\langle v_h,\nabla\sigma_h\rangle
           +\gamma\|\nabla\sigma_h\|_{L^2(\R^3)}^2\notag\\
        &\quad=\gamma\|\dive v_h\|_{L^2(\R^3)}^2
           +\langle v_h,\nabla F_h\rangle\notag\\
        &\qquad+\big\langle
           \alpha\Delta v_h+(\alpha+\alpha')\nabla\dive v_h
                    -\omega\nabla\eta_h+G_h,\nabla\sigma_h\big\rangle,
    \end{align}
    where the $(G_h,H_h)$-part of $\langle\nabla W_h,\nabla\Phi_h\rangle$ is understood as $-\langle\Delta(v_h,\eta_h),(G_h,H_h)\rangle$.
    We take $\ep>0$ and set
    \begin{align}
        E_{h}=\|\nabla W_h\|_{L^{2}(\R^3)}^2+\ep\langle v_h,\nabla\sigma_h\rangle.
    \end{align}
    Since the Fourier transforms of $W_h$ and $\Phi_h$ are supported in $\{|\xi|\geq r_1\}$, we have
    \begin{align}
        \|g\|_{L^2(\R^3)}\leq r_1^{-1}\|\nabla g\|_{L^2(\R^3)}
        \quad\text{for}\quad g\in\{v_h,\nabla v_h,\eta_h,\nabla\eta_h,F_h\}.
    \end{align}
    Hence, if $\ep>0$ is small enough, then
    \begin{align}
        E_{h}\simeq \|\nabla W_h\|_{L^2(\R^3)}^2
    \end{align}
    and there is a constant $c_3>0$ such that
    \begin{align}
        \frac{d}{dt}E_{h}+c_3E_{h}\lesssim \|\Phi\|_{\dot{H}^{1,0}(\R^3)}^2.
    \end{align}
    By Gr\"{o}nwall's inequality, 
    \begin{align} \label{tempgron1}
        E_{h}(t)\lesssim \int_{0}^t e^{-c_3 \tau}\|\Phi(t-\tau)\|_{\dot{H}^{1,0}(\R^3)}^2d\tau\lesssim \|\Phi\|_{L^\infty(0,\infty;\dot{H}^{1,0}(\R^3))}^2
    \end{align}
    for any $t>0$ and, under the assumptions of \textup{(ii)},
    \begin{align} \label{tempgron2}
        E_{h}(t)\lesssim \int_0^te^{-c_3\tau}(1+t-\tau)^{-(s-s_0)}d\tau D_{s,s_0}(T)^2\lesssim (1+t)^{-(s-s_0)}D_{s,s_0}(T)^2
    \end{align}
    for any $0\leq t\leq T$.
    Moreover, since the Fourier transform of $W_h$ is supported in $\{|\xi|\geq r_1\}$, we have
    \begin{align} \label{temphighBesov}
        \|W_h\|_{\Bi{\tilde s}(\R^3)}\lesssim\|W_h\|_{\dot H^1(\R^3)}
    \end{align}
    uniformly for $\tilde s$ in bounded subsets of $(-\infty,1]$.
    Therefore, the estimates \eqref{tempetal}, \eqref{templowH1}, \eqref{tempgron1} and \eqref{temphighBesov} lead to \eqref{R3duhamel}. Moreover, \eqref{templowdecay}, \eqref{templowH1}, \eqref{tempgron2} and \eqref{temphighBesov} give the estimate \eqref{R3duhameldecay}.
\end{proof}

We shall prove the following estimates for the linear system \eqref{linprob0}.
\begin{prop} \label{lowdecayprop}
    Let $T\geq 2$. The following assertions hold, with implicit constants independent of $T$, $U_0$ and $\Phi$.
    \begin{enumerate}
        \item[\textup{(i)}] Suppose that
        $U_0=(\sigma_0,v_0,\eta_0)\in\Bi{1/2}\cap\dot H^1$,
        $(v_0,\eta_0)\in\dot H_0^1$, and let $\Phi=(F,G,H)$ satisfy
        \[
        \Phi\in C([0,T];\Bi{-3/2}\cap\dot H^{1,0}).
        \]
        Then \eqref{linprob0} has a unique solution $U=(\sigma,v,\eta)$
        satisfying
        \[ U\in C([0,T];\Bi{1/2}\cap\dot H^1),\quad
             (v,\eta)\in C([0,T];\dot H_0^1)\]
        and
    \begin{align} \label{propesti}
        \|U\|_{L^\infty(0,T;\Bi{\frac{1}{2}}\cap \dot{H}^1)} \lesssim \|U_0\|_{\Bi{\frac{1}{2}}\cap \dot{H}^1}+ \|\Phi\|_{L^\infty(0,T;\Bi{-\frac{3}{2}}\cap \dot{H}^{1,0})}.
    \end{align}
        \item[\textup{(ii)}] Let $s,s_0\in \R$ satisfy $-3/2<s_0\leq1/2\leq s <1$. Suppose that $U_0$ and $\Phi$ satisfy the assumptions of \textup{(i)} and that $U_0\in\Bi{s_0}$.
        Then the solution $U$ of \eqref{linprob0} satisfies the time-weighted estimate 
        \begin{align} \label{propdecay}
            (1+t)^{\frac{\tilde s-s_0}{2}}\|U(t)\|_{\Bi{\tilde s}}\lesssim \|U_0\|_{\Bi{s_0}\cap\dot{H}^1} +D'_{s,s_0}(T),\quad 0\leq t\leq T,
        \end{align}
        for any $s_0\leq \tilde{s}\leq s$,  where
        \begin{align}
            D'_{s,s_0}(T):=\sup_{\frac{1}{2}\leq \tilde{s}\leq s}\sup_{0\leq t\leq T}(1+t)^{\frac{\tilde{s}-s_0}{2}}\|\Phi(t)\|_{ \Bi{\tilde{s}-2}\cap \dot H^{1,0}}.
        \end{align}
    \end{enumerate}
\end{prop}

Following \cite{KobayashiShibata1999}, we decompose a solution of \eqref{linprob0}. 
 Let $\chi_1,\chi_{\infty},\tilde{\chi}_1$ and $\tilde{\chi}_\infty$ be non-negative cut-off functions satisfying $\chi_1,\tilde{\chi}_1\in C_c^\infty(\mathbb{R}^3)$, 
\begin{align}
    \chi_1+\chi_\infty=\tilde{\chi}_1+\tilde{\chi}_\infty=1\ \ \ \mathrm{on}\ \ \ \R^3
\end{align}
and
\begin{align}
    \R^3\setminus\Omega\subset \operatorname{Int}\{\tilde{\chi}_1=1\},\ \ \ \operatorname{supp}\tilde{\chi}_1\subset \operatorname{Int}\{{\chi}_1=1\}.
\end{align}
We take $\chi_0\in C_c^\infty(\Omega)$ satisfying
\begin{align}
    \int_\Omega \chi_0 dx=1,\ \ \ \operatorname{supp}\chi_0\subset\operatorname{supp}{\chi}_1\cap\operatorname{Int}\{\tilde{\chi}_\infty=1\}.
\end{align}
Then, the solution $U=(\sigma,v,\eta)^\mathsf{T}$ of \eqref{linprob0} is decomposed as $U=U_1+\tilde{\chi}_\infty U_\infty$ where $U_1=(\sigma_1,v_1,\eta_1)^{\mathsf{T}}$ is a solution of
\begin{align} \label{U1eq}
    \left\{
        \begin{aligned}
            &\partial_t U_1-AU_1=[A,\tilde{\chi}_\infty]U_\infty +\Phi_1 \ \ \ \ \mathrm{in}\ \ \ (0,T)\times\Omega\\
            & v_1=0,\ \ \ \eta_1=0\ \ \ \mathrm{on}\ \ \ [0,T)\times \partial\Omega\\
        &U_1|_{t=0}=\left(\chi_1\sigma_0-\chi_0\int_\Omega\chi_1\sigma_0 dx,\ \chi_1 v_0,\ \chi_1 \eta_0\right)^{\mathsf{T}}\ \ \ \mathrm{on}\ \ \Omega,
        \end{aligned}
    \right.
\end{align}
and $U_\infty=(\sigma_\infty,v_\infty,\eta_\infty)^\mathsf{T}$ is a solution of 
\begin{align} \label{oneeq}
    \left\{
        \begin{aligned}
            &\partial_t U_\infty-AU_\infty= \Phi_\infty \ \ \ \ \mathrm{in}\ \ \ (0,T)\times\R^3\\
        &U_\infty|_{t=0}=\left(\chi_\infty\sigma_0+\chi_0\int_\Omega\chi_1\sigma_0 dx,\ \chi_\infty v_0,\ \chi_\infty \eta_0\right)^{\mathsf{T}}\ \ \ \mathrm{on}\ \ \R^3.
        \end{aligned}
    \right.
\end{align}
Here, $\Phi_1,\Phi_\infty$ are given by
\begin{align}
    \Phi_1=\left(\chi_1F-\chi_0\int_\Omega \chi_1 F dx,\ \chi_1 G,\ \chi_1 H\right)^{\mathsf{T}}
\end{align}
and
\begin{align}
    \Phi_\infty=\left(\chi_\infty F+\chi_0\int_\Omega \chi_1 F dx,\ \chi_\infty G,\ \chi_\infty H\right)^{\mathsf{T}}.
\end{align}

The following lemma gives the estimate for the Duhamel integral with respect to the semigroup $e^{tA}$ on $\Omega$.
\begin{lem} \label{A1inhom}
    Let $T\geq 2$. Suppose that $\Phi=(\Phi^1,\Phi^2,\Phi^3)\in C([0,T];H^{1,0})$ satisfies $\Phi^1=\Phi_1^1+\p_t \Phi_2^1$ with $\Phi_1^1,\Phi_2^1\in C([0,T];H^{1})$, $\Phi_2^1|_{t=0}=0$ and
    \begin{align}
        \int_\Omega \Phi_1^1 dx=0\ \ \ \mathrm{for\ any}\ \ \ 0\leq t\leq T.
    \end{align}
    Assume that $\operatorname{supp}\Phi,\operatorname{supp}\Phi_1^1,\operatorname{supp}\Phi_2^1 \subset B_{R_0}(0)$ for some $R_0>0$.
    Then, we have the estimate
    \begin{align} \label{A1inhomesti}
        \left\|\int_0^t e^{\tau A}\Phi(t-\tau) d\tau\right\|_{L^\infty(0,T;\Bi{\frac{1}{2}}\cap\dot{H}^1)}\lesssim I(T),
    \end{align} 
    where
    \begin{align}
        I(T)=\|\Phi\|_{L^\infty(0,T;H^{1,0})}+\|(\Phi_1^1,\Phi_2^1)\|_{L^\infty(0,T;H^{1})}.
    \end{align}
    Moreover, if $s,s_0\in\R$ satisfy $-3/2<s_0\leq 1/2\leq s<1$, then we have the time-weighted estimate
    \begin{align} \label{A1inhomdecay}
        \sup_{s_0\leq \tilde s\leq s}\sup_{0\leq t\leq T}(1+t)^{\frac{\tilde s-s_0}{2}}\left\|\int_0^t e^{\tau A}\Phi(t-\tau) d\tau\right\|_{\dot{B}^{\tilde s}_{2,\infty}}\lesssim J_{s,s_0}(T),
    \end{align}
    where 
    \begin{align}
        J_{s,s_0}(T):=\sup_{0\leq t\leq T}(1+t)^{\frac{s-s_0}{2}}
         \left(\|\Phi(t)\|_{H^{1,0}}+\|(\Phi_1^1,\Phi_2^1)(t)\|_{H^1}\right).
    \end{align}
\end{lem}
\begin{proof}
    Set
    \begin{align}
        \mathcal D(t)=\int_0^t e^{\tau A}\Phi(t-\tau) d\tau,\quad 0\leq t\leq T,
    \end{align}
    and write $I=I(T)$, $J=J_{s,s_0}(T)$ and $d=(s-s_0)/2$. Note that $0\leq d<5/4$.
    By Lemma \ref{A1local}, for any $0\leq t\leq 2$, we have
    \begin{align} \label{02esti}
        \left\|\mathcal D(t)\right\|_{H^1}\lesssim \|\Phi\|_{L^\infty(0,2;H^{1,0})}\lesssim \min\{I,J\}.
    \end{align}
    Let $\phi_R\in C_c^\infty(\R^3)$, $R> 2R_0$ be a nonnegative cut-off function satisfying 
    \begin{align}
        \R^3\setminus\Omega \subset B_\frac{R}{2}(0)\subset \operatorname{Int}\{\phi_R=1\},\ \ \ \operatorname{supp}\phi_R\subset B_R(0).
    \end{align}
    Put 
    \begin{align}
        V_{R}=\phi_R\mathcal D,\qquad W_R=(1-\phi_R)\mathcal D
    \end{align}
    for $0\leq t\leq T$. For $2\leq t\leq T$, we decompose $V_R=V_{R,1}+V_{R,2}$ by
    \begin{align}
        V_{R,1}=\phi_R \int_0^1 e^{\tau A}\Phi(t-\tau) d\tau,\quad V_{R,2}=\phi_R \int_1^t e^{\tau A}\Phi(t-\tau) d\tau.
    \end{align}
    Since $\int_0^1e^{\tau A}\Phi(t-\tau)d\tau$ is the value at time $t$ of the solution of \eqref{linprob0} on $[t-1,t]$ with zero data at time $t-1$, Lemma \ref{A1local} gives, for any $2\leq t\leq T$,
    \begin{align} \label{VR1esti}
        \left\|V_{R,1}(t)\right\|_{H^{1}} \lesssim \|\Phi\|_{L^{\infty}(t-1,t;H^{1,0})}\lesssim \min\{I,\ (1+t)^{-d}J\}.
    \end{align}
    Put $\Phi_a=(\Phi^1_1,\Phi^2,\Phi^3)$ and $\tilde{\Phi}=(\Phi^1_2,0,0)$, so that $\Phi=\Phi_a+\p_t\tilde\Phi$. Since $\Phi_2^1|_{t=0}=0$, we have
    \begin{align}
        \int_1^te^{\tau A}\p_t\tilde\Phi(t-\tau)d\tau=e^{A}\tilde{\Phi}(t-1)+\int_1^tAe^{\tau A}\tilde\Phi(t-\tau)d\tau.
    \end{align}
    The functions $\Phi_a(t)$ and $\tilde\Phi(t)$ are supported in $B_{R_0}(0)$, and the density component of $\Phi_a(t)$ has zero mean. Thus, by Lemma \ref{localdecaylem}, for any $2\leq t\leq T$, we obtain
    \begin{align} \label{VResti}
         \left\|V_{R,2}(t)\right\|_{H^{1}}\lesssim_R \left(1+ \int_1^t \tau^{-\frac{3}{2}} d\tau \right) I
         \lesssim  I
    \end{align}
    and 
    \begin{align} \label{VRdecay}
        \|V_{R,2}(t)\|_{H^{1}}\lesssim_R \left((1+t)^{-d}+ \int_1^t \tau^{-\frac{3}{2}}(1+t-\tau)^{-d} d\tau \right) J\lesssim (1+t)^{-d}J.
    \end{align}
    Here the last inequality uses $d<3/2$.
    The estimates \eqref{02esti}, \eqref{VR1esti}, \eqref{VResti} and \eqref{VRdecay} also hold with $R$ replaced by $2R$.

    We show the estimate for $W_R$. Since $(1-\phi_R)\Phi=0$ and $V_{2R}=\mathcal D$ on $\operatorname{supp}\nabla\phi_R$, the function $W_R$, extended by zero to $\R^3$, satisfies 
    \begin{align} 
    \left\{ 
        \begin{aligned}
            &\partial_t W_R-AW_R= -[A,1-\phi_R]V_{2R}\ \ \ \ \mathrm{in}\ \ \ (0,T)\times\R^3\\
            &W_R|_{t=0}=0\ \ \ \mathrm{on}\ \ \R^3.
        \end{aligned}
        \right.
    \end{align}
    For a scalar function $\psi$ and $U=(\sigma,v,\eta)$, the components of the commutator are given by
    \begin{align}\label{commutatorformula}
        ([A,\psi]U)^1&=-\gamma\nabla\psi\cdot v,\notag\\
        ([A,\psi]U)^2&=\alpha(2\nabla\psi\cdot\nabla v+\Delta\psi\,v)
            +(\alpha+\alpha')(\nabla(\nabla\psi\cdot v)+\nabla\psi\,\dive v)
            -\gamma\sigma\nabla\psi-\omega\eta\nabla\psi,\\
        ([A,\psi]U)^3&=-\omega\nabla\psi\cdot v+\beta(2\nabla\psi\cdot\nabla\eta+\Delta\psi\,\eta).\notag
    \end{align}
    Hence $[A,1-\phi_R]V_{2R}$ is supported in $B_R(0)$, and its $H^{1,0}(\R^3)$-norm is bounded by $C\|V_{2R}\|_{H^1}$. Since $L^q(\R^3)\hookrightarrow\Bi{r-2}(\R^3)$ for $1/q=1/2+(2-r)/3$, $1/2\leq r<1$, and since $\|g\|_{L^q(\R^3)}\lesssim_R\|g\|_{L^2(\R^3)}$ for $g$ supported in $B_R(0)$, we have
    \begin{align}
        \|[A,1-\phi_R]V_{2R}\|_{\Bi{r-2}(\R^3)\cap \dot{H}^{1,0}(\R^3)}\lesssim_R \|V_{2R}\|_{H^{1}}
    \end{align}
    for any $1/2\leq r\leq s$.
     Thus, Lemma \ref{wholedecay}, \eqref{02esti}, \eqref{VR1esti}, \eqref{VResti} and \eqref{VRdecay} lead to the estimates
    \begin{align} \label{WResti}
        \|W_R\|_{L^\infty(0,T;\Bi{\frac{1}{2}}\cap \dot{H}^1)}\lesssim I
    \end{align}
    and
    \begin{align} \label{WRdecay}
        \sup_{s_0\leq \tilde s\leq s}\sup_{0\leq t\leq T}(1+t)^{\frac{\tilde s-s_0}{2}}\left\|W_R(t)\right\|_{\Bi{\tilde s}}\lesssim J.
    \end{align}
    Finally, $V_R(t)\in H^1(\Omega)$ is supported in $\overline{\Omega_R}$. For such functions $g$ we have $\|g\|_{\Bi{\tilde s}}\lesssim_R\|g\|_{H^1}$ uniformly in $s_0\leq\tilde s\leq s$; for $\tilde s\leq0$ this follows from the zero extension and $L^q(\R^3)\hookrightarrow\Bi{\tilde s}(\R^3)$ with $1/q=1/2-\tilde s/3$, and for $\tilde s>0$ from a compactly supported $H^1$-extension. Since $\mathcal D=V_R+W_R$, the estimates \eqref{02esti}, \eqref{VR1esti}, \eqref{VResti}, \eqref{VRdecay}, \eqref{WResti} and \eqref{WRdecay} give \eqref{A1inhomesti} and \eqref{A1inhomdecay}.
\end{proof}

\begin{proof}[Proof of Proposition \ref{lowdecayprop}]
    Let $-3/2< s_0\leq 1/2\leq s<1$. By Lemma \ref{bilem} on $\R^3$, multiplication by $\chi_\infty=1-\chi_1$ is bounded on $\Bi{b}(\R^3)$ for $-3/2\leq b<3/2$, and \eqref{eq:exterior-gradient-norm} gives $\|g\|_{L^2(\operatorname{supp}\chi_1)}\lesssim\|g\|_{L^6}\lesssim\|g\|_{\dot H^1}$. Hence the data and the source of \eqref{oneeq} satisfy
    \begin{align}
        \|U_\infty(0)\|_{\Bi{b}(\R^3)\cap\dot H^1(\R^3)}&\lesssim\|U_0\|_{\Bi{b}\cap\dot H^1},
          &&b\in\{s_0,1/2\},\notag\\
        \|\Phi_\infty(t)\|_{\Bi{b-2}(\R^3)\cap\dot H^{1,0}(\R^3)}&\lesssim\|\Phi(t)\|_{\Bi{b-2}\cap\dot H^{1,0}},
          &&1/2\leq b\leq s,
    \end{align}
    where the case $b=s_0$ is used only under the assumption $U_0\in\Bi{s_0}$ of \textup{(ii)}.
    Therefore, by Lemma \ref{wholedecay}, the solution $U_\infty$ of \eqref{oneeq} satisfies
    \begin{align} \label{wholeestiprop}
        \|U_\infty\|_{L^\infty(0,T;\Bi{\frac{1}{2}}(\R^3)\cap \dot{H}^1(\R^3))} \lesssim \|U_0\|_{\Bi{\frac{1}{2}}\cap \dot{H}^1}+ \|\Phi\|_{L^\infty(0,T;\Bi{-\frac{3}{2}}\cap \dot{H}^{1,0})}
    \end{align}
    and, when $U_0\in\Bi{s_0}$,
    \begin{align} \label{wholedecayprop}
        \sup_{s_0\leq \tilde s\leq s}\sup_{0\leq t\leq T}(1+t)^{\frac{\tilde s-s_0}{2}}\|U_\infty(t)\|_{\Bi{\tilde s}(\R^3)\cap\dot{H}^1(\R^3)} \lesssim \|U_0\|_{\Bi{s_0}\cap \dot{H}^1}+ D'_{s,s_0}(T).
    \end{align}
    For the homogeneous part $e^{t\hat A(D)}U_\infty(0)$ in \eqref{wholedecayprop}, we used \eqref{R3decay}, the inclusion $\Bi{s_0}(\R^3)\cap\dot H^1(\R^3)\subset\Bi{\tilde s}(\R^3)$ for $s_0\leq\tilde s\leq1$, the fact that the $\dot H^1$-norm of its low-frequency part is bounded by the $\Bi{s}$-norm because $s<1$, and the exponential decay \eqref{R3H} of its high-frequency part in $\dot H^1$.

    We show the estimate for a solution to \eqref{U1eq}. The component $([A,\tilde{\chi}_\infty]U_\infty)^1$ is written as
    \begin{align}
        ([A,\tilde{\chi}_\infty]U_\infty)^1= \Psi_1^1+\p_t\Psi_2^1,
    \end{align}
    where
    \begin{align}
        \Psi_1^1=-\gamma\nabla\tilde{\chi}_\infty\cdot v_\infty +\gamma\chi_0 \int_\Omega \nabla\tilde\chi_\infty\cdot v_\infty dx
    \end{align}
    and
    \begin{align}
        \Psi_2^1=\chi_0\int_{\R^3} \tilde\chi_1\sigma_\infty dx.
    \end{align}
    We have $\Psi^1_1,\Psi^1_2\in C([0,T];H^1)$, $\Psi^1_2|_{t=0}=0$ and
    \begin{align}
        \int_\Omega \Psi^1_1(t,x) dx=0,\ \ \  0\leq t\leq T.
    \end{align}
    Moreover, by \eqref{commutatorformula} and $\|g\|_{L^2(B)}\lesssim\|g\|_{L^6(\R^3)}\lesssim\|g\|_{\dot H^1(\R^3)}$ for bounded sets $B$, we have
    \begin{align}\label{U1sourceesti}
        &\|\Phi_1(t)\|_{H^{1,0}}+\|[A,\tilde\chi_\infty]U_\infty(t)\|_{H^{1,0}}
        +\|(\Psi^1_1,\Psi^1_2)(t)\|_{H^1}\notag\\
        &\qquad\lesssim\|\Phi(t)\|_{\dot H^{1,0}}+\|U_\infty(t)\|_{\dot H^1(\R^3)},\qquad 0\leq t\leq T.
    \end{align}
    Hence Lemma \ref{A1inhom} applies to the Duhamel term of $U_1$, with
    \begin{align}
        \Phi^1_1=\chi_1F-\chi_0\int_\Omega\chi_1F\,dx+\Psi^1_1,\qquad \Phi^1_2=\Psi^1_2,
    \end{align}
    and with $R_0$ chosen so that $\operatorname{supp}\chi_1\subset B_{R_0}(0)$.
    The initial data $U_1(0)$ belong to $H^1$, are compactly supported, their density component has zero mean, their $(v,\eta)$-components belong to $H^1_0$, and $\|U_1(0)\|_{H^1}\lesssim\|U_0\|_{\dot H^1}$.
    For the homogeneous term $V(t)=e^{tA}U_1(0)$, Lemmas \ref{A1local} and \ref{localdecaylem} give
    \begin{align}
        \|V(t)\|_{H^1(\Omega_{2R})}\lesssim_R(1+t)^{-\frac32}\|U_0\|_{\dot H^1},\qquad t\geq0,
    \end{align}
    where $R$ is as in the proof of Lemma \ref{A1inhom}.
    Applying the cut-off argument in the proof of Lemma \ref{A1inhom} to $V$, with zero initial data for the far-field part, and using $(s-s_0)/2<3/2$, gives the corresponding global Besov estimates.
    Together with Lemma \ref{A1inhom} and \eqref{U1sourceesti} for the Duhamel term, this shows that there exists a unique solution $U_1\in C([0,T];\Bi{1/2}\cap\dot{H}^1)$ of \eqref{U1eq} such that
    \begin{align} \label{localestiprop}
        \|U_1\|_{L^\infty(0,T;\Bi{\frac{1}{2}}\cap\dot{H}^1)}\lesssim \|U_0\|_{\Bi{\frac{1}{2}}\cap\dot{H}^1} + \|U_\infty\|_{L^\infty(0,T;\dot{H}^1(\R^3))}+\|\Phi\|_{L^\infty(0,T;\Bi{-\frac{3}{2}}\cap \dot{H}^{1,0})}
    \end{align}
    and, when $U_0\in\Bi{s_0}$,
    \begin{align} \label{localdecayprop}
        &\sup_{s_0\leq \tilde{s}\leq s}\sup_{0\leq t\leq T}(1+t)^{\frac{\tilde{s}-s_0}{2}}\|U_1(t)\|_{\Bi{\tilde s}}\notag\\
        &\qquad\lesssim \|U_0\|_{\Bi{s_0}\cap \dot{H}^1}+ \sup_{0\leq t\leq T}(1+t)^{\frac{s-s_0}{2}}\|U_\infty(t)\|_{\dot{H}^1(\R^3)}+D'_{s,s_0}(T).
    \end{align}
    Since $\|\tilde\chi_\infty U_\infty(t)\|_{\Bi{\tilde s}}\lesssim\|U_\infty(t)\|_{\Bi{\tilde s}(\R^3)}$ by Lemma \ref{bilem} and $\|\tilde\chi_\infty U_\infty(t)\|_{\dot H^1}\lesssim\|U_\infty(t)\|_{\dot H^1(\R^3)}$, the estimates \eqref{wholeestiprop}, \eqref{wholedecayprop}, \eqref{localestiprop} and \eqref{localdecayprop} give \eqref{propesti} and \eqref{propdecay}.
\end{proof}
We next derive the estimate for a solution to the following system:
\begin{align} \label{linprob2}
        \left\{
            \begin{aligned}
                &\partial_t \sigma+\dive((\tilde{v}+v) \sigma )+\gamma\dive v= F\ \ \ \ \mathrm{in}\ \ \ (0,T)\times\Omega\\
                &\p_t v - {\alpha}\Delta v-({\alpha}+{\alpha}')\nabla\dive v+\gamma\nabla\sigma+\omega\nabla\eta=G\ \ \ \mathrm{in}\ \ \ (0,T)\times\Omega \\
                &\p_t \eta +\omega \dive v- \beta\Delta\eta=H \ \ \ \mathrm{in}\ \ \ (0,T)\times\Omega\\
                & v=0,\ \ \ \eta=0\ \ \ \mathrm{on}\ \ \ [0,T)\times \partial\Omega\\
            &(\sigma,v,\eta)|_{t=0}=(\sigma_0,v_0,\eta_0)\ \ \ \mathrm{on}\ \ \Omega,
            \end{aligned}
        \right.
\end{align}
where $0<T<\infty$, $\tilde{v}=(\tilde{v}^1,\tilde{v}^2,\tilde{v}^3)(t,x)$ and $\Phi=(F,G,H)$ are given functions, and the constants $\alpha,\alpha',\beta,\gamma,\omega$ are as in \eqref{linprob0}. The space $Y_k$ is defined in \eqref{eq:Ykdef}.
\begin{prop} \label{energyprop}
    Let $k\geq 3$. There exist constants $\delta_k>0$ and $C_k>0$, depending only on $k$, such that the following holds for every $0<T<\infty$.
    Let $U=(\sigma,v,\eta)$ be a solution of \eqref{linprob2} with initial data $U_0=(\sigma_0,v_0,\eta_0)$ satisfying $U\in C([0,T];\dot{H}_1^k)$, $(v,\eta)\in C([0,T];\dot{H}^1_0)\cap L^2(0,T;\dot{H}^{k+1}_1)$ and
    \begin{align*}
        \quad \p_t^jU\in C([0,T];H^{k-2j})\cap L^2(0,T;H^{k+1-2j}),\quad 1\leq j\leq \floor{\frac{k}{2}}. 
    \end{align*}
    Suppose that $\Phi=(F,G,H)$ and $\tilde v\in C([0,T];\dot{H}^1_0\cap\dot{H}^{k+1}_1)$ satisfy
    \begin{align}
        &\p_t^j\Phi\in L^2(0,T;H^{k-2j,k-2j-1}),\quad 0\leq j\leq \floor{\frac{k}{2}}-1,\\
        &\p_t^{\floor{k/2}}(G,H)\in L^2(0,T;Y_k),\\
        &\partial_t^j\tilde{v}\in C([0,T];H^{k+1-2j}),\quad 1\leq j\leq  \floor{\frac{k}{2}}-1.
    \end{align}
    Put
    \begin{align}
        \widetilde{\mathcal V}_{k,T}=\|\tilde{v}\|_{L^\infty(0,T;\dot{H}_1^{k+1})}+\sum_{j=1}^{\floor{\frac{k}{2}}-1}
        \|\partial_t^j\tilde{v}\|_
        {L^\infty(0,T;H^{k-2j+1})}
    \end{align}
    and
    \begin{align}
        \mathcal{R}_{k}(t)&=\sum_{j=0}^{\floor{\frac{k}{2}}-1}\|\partial_t^j\Phi(t)\|_{H^{k-2j,k-2j-1}}^{2},\\
        \mathcal{R}_{k}^-(t)&=\sum_{j=0}^{\floor{\frac{k}{2}}-1}\|\partial_t^j\Phi(t)\|_{H^{k-2j-1,k-2j-2}}^{2}
        \quad\text{for a.e. }t\in(0,T).
    \end{align}
    If
    \begin{align}
        \widetilde{\mathcal V}_{k,T}+\|U\|_{L^\infty(0,T;\dot{H}^k_1)}+\sum_{j=1}^{\floor{\frac{k}{2}}}\|\p_t^j U \|_{L^\infty(0,T;H^{k-2j})}\leq \delta_k,
    \end{align}
    then there exists a functional $E_k=E_k[U]\in W^{1,1}(0,T)$, with $E_k(t)$ depending only on $\p_t^jU(t)$, $0\leq j\leq\floor{k/2}$, such that, for a.e. $t\in(0,T)$,
    \begin{align}
        &\|U(t)\|_{\dot H_1^k}^{2}+\sum_{j=1}^{\floor{\frac{k}{2}}}\|\partial_t^jU(t)\|_{H^{k-2j}}^{2}\lesssim_k E_k(t)+\mathcal R_k^-(t),\\
        &E_k(t)\lesssim_k \|U(t)\|_{\dot H_1^k}^{2}
        +\sum_{j=1}^{\floor{\frac{k}{2}}}\|\partial_t^jU(t)\|_{H^{k-2j}}^{2}
        \lesssim_k \|U(t)\|_{\dot H_1^k}^{2}+\mathcal R_k^-(t),
    \end{align}
    and
    \begin{align}
        \frac{d}{dt}E_k(t)+C_k\left(\|\sigma(t)\|_{\dot H_1^k}^{2}+\|(v,\eta)(t)\|_{\dot H_1^{k+1}}^{2}\right)\lesssim_k \|U(t)\|_{\dot H^1}^{2}+\mathcal{R}_{k}(t)+\|\partial_t^{\floor{\frac{k}{2}}}(G,H)(t)\|_{Y_k}^{2}.
    \end{align}
    The implicit constants are independent of $T$, $U$, $\tilde v$ and $\Phi$.
\end{prop}

\begin{proof}
We give the proof only for the case $k=3$.
The following energy estimates are understood in the weak sense
and can be justified by standard regularization arguments.
Let $d=d(x)$ be the signed distance function from
$\partial\Omega$, where the sign is chosen so that
\[
    \nabla d(x)=n_{\partial\Omega}(x)
    \qquad\text{for }x\in\partial\Omega,
\]
with $n_{\partial\Omega}$ denoting the outward unit normal
vector on $\partial\Omega$.
Since $\partial\Omega$ is smooth, $d$ is smooth in a tubular
neighborhood $\mathcal O$ of $\partial\Omega$ and satisfies $|\nabla d|=1$
there.
We choose $n\in C_c^\infty(\mathbb R^3;\mathbb R^3)$ such that $n=\nabla d$ in $\mathcal O$, and we write $\p_n=n\cdot\nabla$.
Then, we have
\[
    \p_n n
    =\nabla^2d\,\nabla d
    =\frac12\nabla|\nabla d|^2=0
    \quad\text{in }\quad \mathcal O.
\]
We set
\[
    \mathcal P_N=n\otimes n,
    \qquad \mathcal P_T=I_3-n\otimes n,
\]
and decompose $\nabla=\nabla_N+\nabla_T$ by
\[
    \nabla_N=\mathcal P_N\nabla=n(n\cdot\nabla),
    \qquad
    \nabla_T=\mathcal P_T\nabla
      =(\p_{T_1},\p_{T_2},\p_{T_3})^{\mathsf T}.
\]
For any multi-index $I=(i_1,\ldots,i_m)$,
write $\p_T^I=\p_{T_{i_1}}\cdots\p_{T_{i_m}}$. Take $\zeta\in C_c^\infty(\mathcal O)$ equal to one near $\partial\Omega$.
Since $\p_T^I(v,\eta)=0$ on $\partial\Omega$, for any $\ep>0$, we have the following tangential and interior estimate:
\begin{align}
    &\frac12\frac d{dt}\left(
        \sum_{|I|=3}\|\zeta\p_T^IU\|_2^2
        +\sum_{|J|=3}\|(1-\zeta)\p^JU\|_2^2
    \right)\notag\\
    &\quad+c\left(
        \sum_{|I|=3}\|\nabla(\zeta\p_T^I(v,\eta))\|_2^2
        +\sum_{|J|=3}
            \|\nabla((1-\zeta)\p^J(v,\eta))\|_2^2
    \right)\notag\\
    &\lesssim (\varepsilon+\delta_3)\left(
        \|\sigma\|_{\dot H_1^3}^2
        +\|(v,\eta)\|_{\dot H_1^4}^2
    \right)\notag\\
    &\quad+C_\varepsilon\left(
        \|U\|_{\dot H_1^2}^2
        +\|(v,\eta)\|_{\dot H_1^3}^2
        +\|\Phi\|_{H^{3,2}}^2
    \right),
    \label{k3r:tangential}
\end{align}
where $C_\ep>0$ is a constant.
Here, we use the identity
\[
    \langle\dive((\tilde v+v)\phi),\phi\rangle
    =\frac12\int_\Omega\dive(\tilde v+v)\phi^2\,dx,
\]
where $\phi$ is a function on $[0,T]\times\Omega$.
We also have the estimates
\begin{align}
    &\frac12\frac d{dt}\|\nabla\sigma\|_2^2
    \lesssim\|U\|_{\dot H_1^2}^2+\|F\|_{H^1}^2,
   \\
    &\frac12\frac d{dt}\left(
        \alpha\|\nabla v\|_2^2
        +(\alpha+\alpha')\|\dive v\|_2^2
        +\beta\|\nabla\eta\|_2^2
    \right)\notag\\
    &\qquad+\|\nabla^2(v,\eta)\|_2^2
    \lesssim\|(G,H)\|_2^2+\|U\|_{\dot H^1}^2.
\end{align}
Let
\[
    \mathcal A_0v
    =
    {\alpha}\Delta v
    +({\alpha+\alpha'})\nabla\dive v.
\]
Put
\[
    \dot{\sigma}
    =
    \p_t\sigma+(\tilde v+v)\cdot\nabla\sigma.
\]
Then, we have 
\begin{align} \label{dotsigmaeq}
    &\frac{2\alpha+\alpha'}{\gamma}
        \p_n\dot{\sigma}
        +\gamma\p_n\sigma
        \nonumber\\
    &=
        -n\cdot\p_t v
        +n\cdot\mathcal A_0v
      -({2\alpha+\alpha'})
        \p_n\dive v
        -\omega\p_n\eta+n\cdot G
        \\
    &\quad
        +\frac{2\alpha+\alpha'}{\gamma}
        \p_n
        \left(
            F-\sigma\dive(\tilde v+v)
        \right).
\end{align}
Since
\begin{align}
    &n\cdot\mathcal A_0v
      -(2\alpha+\alpha')
        \p_n\dive v
        \notag\\
    &\quad=
    \alpha
    \left(
        n\cdot\sum_{i=1}^3\p_{T_i}^2v
        +(\dive n)n\cdot\p_n v
        -\p_n\sum_{i=1}^3\p_{T_i}v^i
    \right)
    \quad\text{in }\mathcal O,
    \label{k3r:cancellation}
\end{align}
the equation \eqref{dotsigmaeq}
contains no second normal derivative of $v$ in $\mathcal O$.
We apply $\zeta\p_T^I\p_n^{\ell-1}$ with $|I|=3-\ell$ to \eqref{dotsigmaeq}.
Then the first and the last terms in \eqref{k3r:cancellation} give
$\p_T^{5-\ell}\p_n^{\ell-1}v$ and $\p_T^{4-\ell}\p_n^\ell v$, respectively.
The latter contains fewer than three tangential derivatives if $\ell=2,3$,
and so does the former if $\ell=3$.
We estimate the latter as in \cite[Lemma~4.12]{MatsumuraNishida1983}.
Let $\ell=2,3$, and put $(v_\ell,\sigma_\ell)=\zeta\p_T^{4-\ell}(v,\sigma)$.
Since $\p_T^{4-\ell}v=0$ on $\partial\Omega$, it follows from
\eqref{linprob2} that $(v_\ell,\sigma_\ell)$ satisfies the Stokes system
\[
    \left\{
    \begin{aligned}
        &-\alpha\Delta v_\ell+\gamma\nabla\sigma_\ell
        =\zeta\p_T^{4-\ell}\bigl(-\p_t v+(\alpha+\alpha')\nabla\dive v
            -\omega\nabla\eta+G\bigr)+R_\ell
        &&\text{in }\Omega,\\
        &\dive v_\ell=\zeta\p_T^{4-\ell}\dive v+R'_\ell
        &&\text{in }\Omega,\\
        &v_\ell=0
        &&\text{on }\partial\Omega,
    \end{aligned}
    \right.
\]
where
$R_\ell=-\alpha[\zeta\p_T^{4-\ell},\Delta]v+\gamma[\zeta\p_T^{4-\ell},\nabla]\sigma$
and $R'_\ell=[\dive,\zeta\p_T^{4-\ell}]v$.
The commutators $R_\ell$ and $R'_\ell$ contain at most $5-\ell$ derivatives
of $v$ and at most $4-\ell$ derivatives of $\sigma$, and no undifferentiated
$v$ or $\sigma$.
By the estimate for the Stokes system \cite[Lemma~4.3]{MatsumuraNishida1983}
for the derivatives of order $\ell$ of $v_\ell$, which holds also in our
setting since $\sigma$ enters the system and the estimate only through its
derivatives, we have
\[
    \|\nabla^\ell v_\ell\|_2+\|\nabla^{\ell-1}\sigma_\ell\|_2
    \lesssim
        \|\zeta\p_T^{4-\ell}\dive v\|_{H^{\ell-1}}
        +\|\p_t v\|_{H^2}
        +\|\eta\|_{\dot H_1^3}
        +\|G\|_{H^2}
        +\|v\|_{\dot H_1^3}
        +\|U\|_{\dot H_1^2}.
\]
Up to lower-order terms, the derivatives of order $\ell-1$ of
$\zeta\p_T^{4-\ell}\dive v$ are of the form $\zeta\p_T^I\p_n^q\dive v$ with
$|I|=3-q$ and $0\leq q\leq\ell-1$.
For $q=0$, they are bounded by $\|\nabla(\zeta\p_T^Iv)\|_2$, and for
$q\geq1$, we use $\gamma\dive v=F-\sigma\dive(\tilde v+v)-\dot\sigma$.
Since $\|\zeta\p_T^{4-\ell}\p_n^\ell v\|_2\lesssim\|\nabla^\ell v_\ell\|_2
+\|v\|_{\dot H_1^3}$, we obtain
\begin{align*}
    \|\zeta\p_T^{4-\ell}\p_n^\ell v\|_2
    \lesssim{}&
        \sum_{|I|=3}\|\nabla(\zeta\p_T^Iv)\|_2
        +\sum_{q=1}^{\ell-1}\sum_{|I|=3-q}
            \|\zeta\p_T^I\p_n^q\dot\sigma\|_2
        +\|\p_t v\|_{H^2}
        +\|\eta\|_{\dot H_1^3}
        \\
    &+\|\Phi\|_{H^{3,2}}
        +\|v\|_{\dot H_1^3}
        +\|U\|_{\dot H_1^2}
        +\delta_3\left(\|\sigma\|_{\dot H_1^3}+\|v\|_{\dot H_1^4}\right).
\end{align*}
For $\ell=3$, the former term $\p_T^2\p_n^2v$ is estimated by this inequality
with $\ell=2$, whose right-hand side contains $\dot\sigma$ only with $q=1$.
Thus, there exists $C>0$ such that, for $\ell=1,2,3$,
\begin{align}
    &\frac d{dt}
    \sum_{|I|=3-\ell}
        \|\zeta\p_T^I\p_n^\ell\sigma\|_2^2
    +C
    \sum_{|I|=3-\ell}
    \left(
        \|\zeta\p_T^I\p_n^\ell\sigma\|_2^2
        +\|\zeta\p_T^I\p_n^\ell\dot{\sigma}\|_2^2
    \right)
    \notag\\
    &\lesssim
        \sum_{|I|=3}
            \|\nabla(\zeta\p_T^Iv)\|_2^2
        +\sum_{q=1}^{\ell-1}
            \sum_{|I|=3-q}
            \left(
                \|\zeta\p_T^I\p_n^q\sigma\|_2^2
                +\|\zeta\p_T^I\p_n^q\dot{\sigma}\|_2^2
            \right)
        \notag\\
    &\quad
        +\|\p_t v\|_{H^2}^2
        +\|(v,\eta)\|_{\dot H_1^3}^2
        +\|\Phi\|_{H^{3,2}}^2
        +\|U\|_{\dot H_1^2}^2
        \notag\\
    &\quad
        +\delta_3
        \left(
            \|\sigma\|_{\dot H_1^3}^2
            +\|(v,\eta)\|_{\dot H_1^4}^2
        \right).
    \label{k3r:normal-energy}
\end{align}
We next estimate $\nabla^4v$ and $\nabla^3\sigma$.
As in \cite[Lemmas~4.7 and~4.12]{MatsumuraNishida1983}, we regard
$(v,\sigma)$ as a solution of the Stokes system
\[
    -\alpha\Delta v+\gamma\nabla\sigma
    =-\p_t v+(\alpha+\alpha')\nabla\dive v-\omega\nabla\eta+G,
    \qquad
    \gamma\dive v=F-\sigma\dive(\tilde v+v)-\dot\sigma
\]
in $\Omega$ with $v=0$ on $\partial\Omega$, where $\sigma$ plays the role of
the pressure.
By the estimate for the Stokes system
\cite[Lemma~4.3]{MatsumuraNishida1983} again, we have
\[
    \|\nabla^4v\|_2+\|\nabla^3\sigma\|_2
    \lesssim
        \|\p_t v\|_{H^2}
        +\|\dive v\|_{H^3}
        +\|\eta\|_{\dot H_1^3}
        +\|G\|_{H^2}
        +\|\nabla v\|_2.
\]
Near the boundary, $\|\zeta\p_T^I\dive v\|_2$ with $|I|=3$ is bounded by
$\|\nabla(\zeta\p_T^Iv)\|_2$ up to lower-order terms, and the third derivatives
of $\dive v$ containing $\p_n$ are given by those of $\dot\sigma$ through the
second equation.
Away from the boundary, the third derivatives of $\dive v$ are bounded by
$\|\nabla((1-\zeta)\p^Jv)\|_2$ with $|J|=3$ up to lower-order terms.
Therefore, if $\delta_3>0$ is small, then
\begin{align}
    \|\sigma\|_{\dot H_1^3}^2
    +\|v\|_{\dot H_1^4}^2
    \lesssim{}&
        \sum_{|I|=3}
            \|\nabla(\zeta\p_T^Iv)\|_2^2
        +\sum_{|J|=3}
            \|\nabla((1-\zeta)\p^Jv)\|_2^2
        \notag\\
    &+
        \sum_{\ell=1}^3
        \sum_{|I|=3-\ell}
            \|\zeta\p_T^I\p_n^\ell\dot\sigma\|_2^2
        +\|\p_t v\|_{H^2}^2
        +\|\eta\|_{\dot H_1^3}^2
        \notag\\
    &+\|v\|_{\dot H_1^3}^2
        +\|\Phi\|_{H^{3,2}}^2
        +\|U\|_{\dot H_1^2}^2.
    \label{k3r:v-recovery}
\end{align}
By Lemma~\ref{ellipticesti}, we have the following elliptic estimate for $\eta$:
\begin{align}
    \|\eta\|_{\dot H_1^4}^2
    \lesssim&
        \|\p_t\eta\|_{H^2}^2
        +\|v\|_{\dot H_1^3}^2
        +\|H\|_{H^2}^2
        +\|U\|_{\dot H_1^2}^2.
    \label{k3r:eta-recovery}
\end{align}
Let $b_1,b_2,b_3,K>0$, and we set
\begin{align*}
    \tilde E={}&
        \frac12\sum_{|I|=3}\|\zeta\p_T^IU\|_2^2
        +\frac12\sum_{|J|=3}\|(1-\zeta)\p^JU\|_2^2
        \\
    &+
        \sum_{\ell=1}^3 b_\ell
        \sum_{|I|=3-\ell}
            \|\zeta\p_T^I\p_n^\ell\sigma\|_2^2
        \\
    &+
        K\left(
            \|\nabla\sigma\|_2^2
            +\alpha\|\nabla v\|_2^2
            +(\alpha+\alpha')
                \|\dive v\|_2^2
            +\beta\|\nabla\eta\|_2^2
        \right).
\end{align*}
Then, there is a constant $C>0$ such that
\begin{align}
    &\frac d{dt} \tilde E
        +C\left(
            \|\sigma\|_{\dot H_1^3}^2
            +\|(v,\eta)\|_{\dot H_1^4}^2
        \right)
        \notag\\
    &\qquad\lesssim
        \|\p_t(v,\eta)\|_{H^2}^2
        +\|U\|_{\dot H_1^2}^2
        +\|(v,\eta)\|_{\dot H_1^3}^2
        +\|\Phi\|_{H^{3,2}}^2.
    \label{k3r:spatial-energy}
\end{align}
Here, we take $K>0$ sufficiently large and choose the weights $b_1,b_2,b_3$ successively with $0< b_3 \ll b_2 \ll b_1\ll 1$, so that the lower-order normal derivative terms on the right-hand side of \eqref{k3r:normal-energy} are absorbed.
Moreover, we have
\begin{align}
    \|\sigma\|_{\dot H_1^3}^2
        +\|(v,\eta)\|_{\dot H^1}^2
    \lesssim
        \tilde E
    \lesssim
        \|U\|_{\dot H_1^3}^2.
    \label{k3r:E1-comparison}
\end{align}
Next, we estimate the time derivatives. From the continuity equation in \eqref{linprob2}, we have
\begin{align}
    \|\p_t\sigma\|_{H^1}
    \lesssim
        \|F\|_{H^1}
        +\|U\|_{\dot H_1^2}.
    \label{k3r:sigma-time}
\end{align}
Using \eqref{linprob2}, we obtain
\begin{align}
    &\frac12\frac d{dt}\left(
        \alpha\|\nabla\p_t v\|_2^2
        +(\alpha+\alpha')
            \|\dive\p_t v\|_2^2
        +\beta
            \|\nabla\p_t\eta\|_2^2
    \right)
    \notag\\
    &\qquad
        +C\|\nabla^2\p_t(v,\eta)\|_2^2
        \notag\\
    &\lesssim
        \varepsilon\left(
            \|\sigma\|_{\dot H_1^3}^2
            +\|(v,\eta)\|_{\dot H_1^4}^2
        \right)
        \notag\\
    &\qquad
        +C_\varepsilon\left(
            \|\Phi\|_{H^{3,2}}^2
            +\|\p_t(G,H)\|_2^2
            +\|U\|_{\dot H^1}^2
        \right),
    \label{k3r:time-energy}
\end{align}
where $\ep>0$ is arbitrary and $C,C_\ep>0$ are constants. By interpolation, we have
\begin{align}
    &\|\p_t(v,\eta)\|_{H^2}^2
        +\|U\|_{\dot H_1^2}^2
        +\|(v,\eta)\|_{\dot H_1^3}^2
        \notag\\
    &\qquad\lesssim
        \|\nabla^2\p_t(v,\eta)\|_2^2
        +\varepsilon\left(
            \|\sigma\|_{\dot H_1^3}^2
            +\|(v,\eta)\|_{\dot H_1^4}^2
        \right)
        \notag\\
    &\qquad\quad
        +C_\varepsilon\left(
            \|\Phi\|_{H^{3,2}}^2
            +\|U\|_{\dot H^1}^2
        \right),
    \label{k3r:interpolation}
\end{align}
where $\ep>0$ is arbitrary and $C_\ep>0$ is a constant.
Therefore, taking $M>0$ sufficiently large and
$\ep>0$ sufficiently small, and setting
\begin{align*}
     E
    = \tilde E
    +M\left(
        \alpha\|\nabla\p_t v\|_2^2
        +(\alpha+\alpha')
            \|\dive\p_t v\|_2^2
        +\beta
            \|\nabla\p_t\eta\|_2^2
    \right),
\end{align*}
we obtain
\begin{align}
    &\frac d{dt} E
        +C\left(
            \|\sigma\|_{\dot H_1^3}^2
            +\|(v,\eta)\|_{\dot H_1^4}^2
            +\|\nabla^2\p_t(v,\eta)\|_2^2
        \right)
        \notag\\
    &\qquad\lesssim
        \|\Phi\|_{H^{3,2}}^2
        +\|\p_t(G,H)\|_2^2
        +\|U\|_{\dot H^1}^2,
    \label{total-energy}
\end{align}
where $C>0$ is a constant. From \eqref{linprob2},
\begin{align*}
    \|\p_t(v,\eta)\|_2
    &\lesssim \|U\|_{\dot H_1^2}+\|(G,H)\|_2,\\
    \|\p_t U\|_{H^1}
    &\lesssim \|U\|_{\dot H_1^3}+\|\Phi\|_{H^{2,1}}.
\end{align*}
By Lemma \ref{ellipticesti}, we have
\begin{align*}
    \|(v,\eta)\|_{\dot H_1^3}
    \lesssim \|\nabla\p_t(v,\eta)\|_2
        +\|U\|_{\dot H_1^2}+\|(G,H)\|_{H^1}.
\end{align*}
Using interpolation and \eqref{k3r:E1-comparison} to absorb the
lower-order spatial norms, we obtain
\begin{align}
    &\|U\|_{\dot H_1^3}^2+\|\p_tU\|_{H^1}^2
    \lesssim E+\|\Phi\|_{H^{2,1}}^2,
        \label{k3r:final-comparison}\\
    &E\lesssim \|U\|_{\dot H_1^3}^2+\|\p_tU\|_{H^1}^2
    \lesssim \|U\|_{\dot H_1^3}^2+\|\Phi\|_{H^{2,1}}^2.
        \notag
\end{align}
For general $k$, the analogous energy controls
$\|\sigma\|_{\dot H_1^k}^2$, $\|(v,\eta)\|_{\dot H^1}^2$ and
$\|\nabla^{k-2\floor{k/2}}\p_t^{\floor{k/2}}(v,\eta)\|_2^2$.
Successive use of \eqref{linprob2} bounds the lower-order time derivatives
$\p_t^jU$ in $H^{k-1-2j}$, $1\leq j\leq\floor{(k-1)/2}$,
by $\|U\|_{\dot H_1^{k-1}}+(\mathcal R_k^-)^{1/2}$.
Applying Lemma \ref{ellipticesti} to $\p_t^j(v,\eta)$ in decreasing
order of $j$ and using interpolation gives the lower comparison.
The upper comparison follows from the definition of $E_k$ and successive
use of \eqref{linprob2}.
\end{proof}

\section{Global existence}\label{sec:global}
In this section, we first study the global existence of solutions to the initial value problem. We then obtain the entire solution of \eqref{eq}--\eqref{eq:boundary} from the result for the initial value problem.
Throughout this section, the smallness constants and the implicit constants depend only on the indicated parameters, on $\Omega$, and on the constitutive functions and the reference state; in particular, they do not depend on $T$, on the solutions or on the data.

\subsection{Initial value problem}
We use the solution and data spaces $\mathcal X_{k,T}$ and
$\mathcal Y_{k,T}$ defined in Section~\ref{sec:local}.

The following proposition shows an a priori estimate for a solution of \eqref{eqlocal} in $\mathcal X_{L,T}$.
\begin{prop}\label{lowapriprop}
 Let $k\ge3$. There exist constants $\bar\delta>0$ and $C>0$, depending
 only on $k$, such that the following holds for every $0<T\le\infty$ and
 every $0<\delta\le\bar\delta$.
 Let $U=(\sigma,v,\eta)\in\mathcal X_{k,T}$
 solve \eqref{eqlocal} with $U(0)=U_0$ and
 $(f,\tilde\eta)\in\mathcal Y_{k,T}$. If
 \begin{align}\label{eq:modified-small}
  \|U\|_{\mathcal X_{k,T}}+
  \|(f,\tilde\eta)\|_{\mathcal Y_{k,T}}\le\delta,
 \end{align}
 then
 \begin{align}\label{eq:modified-low-conclusion}
  \|U\|_{\mathcal X_{L,T}}
   \le C\big(&\|U_0\|_{\dot B^{1/2}_{2,\infty}\cap\dot H^1}
   +\|(f,\tilde\eta)\|_{\mathcal Y_{k,T}}\notag\\
   &+\delta\|U\|_{\mathcal X_{k,T}}\big).
 \end{align}
\end{prop}

\begin{proof}
 Set $c_\infty=c_V(\rho_\infty,\theta_\infty)$,
 $p_1=P_\rho(\rho_\infty,\theta_\infty)$,
 $p_2=P_\theta(\rho_\infty,\theta_\infty)$ and
 $P_\infty=P(\rho_\infty,\theta_\infty)$.
 Let $e_\infty=e(\rho_\infty,\theta_\infty)$ and define
 \begin{align}\label{eq:energy-enthalpy}
  h_\infty
   :=e_\infty+\rho_\infty\partial_\rho e(\rho_\infty,\theta_\infty)
   =e_\infty+\frac{P_\infty-\theta_\infty p_2}{\rho_\infty}.
 \end{align}
 Write $m=\rho v$ and $\Theta=\theta-\theta_\infty=\eta+\tilde\eta$;
 recall that $\sigma=\rho-\rho_\infty$. We use the modified energy functional
 \begin{align}\label{eq:new-energy-density}
  \mathscr E
   :=\frac12\rho|v|^2+\rho e(\rho,\theta)
        -\rho_\infty e_\infty-h_\infty\sigma.
 \end{align}
 The density derivative of $\mathscr E$ vanishes at
 $(\rho,\theta,v)=(\rho_\infty,\theta_\infty,0)$. Setting
 \begin{align}\label{eq:new-remainders}
  \mathscr R&:=\mathscr E-\rho_\infty c_\infty\Theta,\\
  Q_P&:=P(\rho,\theta)-P_\infty-p_1\sigma-p_2\Theta,
 \end{align}
 Taylor's formula gives
 $\mathscr R=O(|\sigma|^2+|\Theta|^2+|v|^2)$ and
 $Q_P=O(|\sigma|^2+|\Theta|^2)$ near the reference state.

 The thermodynamic identity and temperature equation give
 \begin{align}\label{eq:modified-internal}
  \partial_t(\rho e)+\dive(\rho e v)
      +P\dive v=\dive(\kappa\nabla\theta)+\Psi.
 \end{align}
 The momentum equation tested against $v$ and mass conservation give
 \begin{align}\label{eq:modified-kinetic}
  \partial_t\Big(\tfrac12\rho|v|^2\Big)
  +\dive\Big(\tfrac12\rho|v|^2v\Big)
  +v\cdot\nabla P=v\cdot\dive\mathbb S+\rho f\cdot v.
 \end{align}
 Adding these identities, with $\Psi=\mathbb S:\nabla v$ and
 $\mathbb S$ symmetric, yields
 \begin{align}\label{eq:modified-total}
  &\partial_t\big(\rho e+\tfrac12\rho|v|^2\big)
   +\dive\big((\rho e+\tfrac12\rho|v|^2+P)v\big)\notag\\
  &\hspace{28mm}=\dive(\kappa\nabla\theta+\mathbb S v)
       +\rho f\cdot v.
 \end{align}
 Using \eqref{eq:new-energy-density}, mass conservation, and
 $\rho_\infty(h_\infty-e_\infty)=P_\infty-\theta_\infty p_2$, we obtain
 \begin{align}\label{eq:modified-exact-energy}
  \partial_t\mathscr E-\kappa_\infty\Delta\theta
   +\theta_\infty p_2\dive v=\dive\mathcal J+\rho f\cdot v,
 \end{align}
 where $\kappa_\infty=\kappa(\rho_\infty,\theta_\infty)$ and
 \begin{align}\label{eq:modified-flux}
  \mathcal J:=(\kappa-\kappa_\infty)\nabla\theta
    +\mathbb S v-(\mathscr E+P-P_\infty)v.
 \end{align}

 Choose $\chi_b\in C_c^\infty(\mathbb R^3)$ equal to $1$
 in a neighborhood of $\partial\Omega$. Define the boundary remainder
 \begin{align}\label{eq:modified-boundary-remainder}
  \mathscr R_b
   :=\rho e(\rho,\theta_\infty+\tilde\eta)
     -\rho_\infty e_\infty-h_\infty\sigma
     -\rho_\infty c_\infty\tilde\eta
 \end{align}
 and introduce the modified density and thermal variables
 \begin{align}\label{eq:modified-variables}
  \widehat\sigma
   :=\sigma+\frac{p_2}{p_1}\tilde\eta,
  \qquad
  W:=\mathscr E-\rho_\infty c_\infty\tilde\eta-\chi_b\mathscr R_b
   =\rho_\infty c_\infty\eta+\mathscr R-\chi_b\mathscr R_b.
 \end{align}
 The remainder $\mathscr R_b$ is quadratic in $(\sigma,\tilde\eta)$,
 and $v=\eta=0$ on $\partial\Omega$ gives
 \begin{align}\label{eq:modified-boundary-zero}
  m|_{\partial\Omega}=0,\qquad W|_{\partial\Omega}=0.
 \end{align}
 The density correction removes $p_2\nabla\tilde\eta$ from the
 linear momentum equation.

 Let $\mu_\infty=\mu(\rho_\infty,\theta_\infty)$,
 $\mu_\infty'=\mu'(\rho_\infty,\theta_\infty)$ and
 \begin{align*}
  \mathcal A_\infty w
    =\frac{\mu_\infty}{\rho_\infty}\Delta w
      +\frac{\mu_\infty+\mu'_\infty}{\rho_\infty}\nabla\dive w
 \end{align*}
 be as in the proof of Theorem~\ref{localexisthm}, and put
 $d_\infty:=\kappa_\infty/(\rho_\infty c_\infty)$.
 Substituting \eqref{eq:modified-variables} into the mass, momentum,
 and energy equations gives the constant-coefficient system
 \begin{equation}\label{energychap3}
  \left\{
  \begin{aligned}
   &\partial_t\widehat\sigma+\dive m
     =\frac{p_2}{p_1}\partial_t\tilde\eta,\\
   &\partial_t m-\mathcal A_\infty m
     +p_1\nabla\widehat\sigma
     +\frac{p_2}{\rho_\infty c_\infty}\nabla W=\mathcal G,\\
   &\partial_t W-d_\infty\Delta W
     +\frac{\theta_\infty p_2}{\rho_\infty}\dive m=\mathcal H,
  \end{aligned}
  \right.
 \end{equation}
 with sources
 \begin{align}\label{eq:modified-source-G}
 \mathcal G={}&\rho f-\dive(m\otimes v)-\nabla Q_P
  +\frac{p_2}{\rho_\infty c_\infty}\nabla(\mathscr R-\chi_b\mathscr R_b)
  \notag\\
  &+\dive\bigl[(\mu-\mu_\infty)
    (\nabla v+(\nabla v)^\top)
    +(\mu'-\mu'_\infty)(\dive v)I\bigr]
  \notag\\
  &-\mathcal A_\infty(\sigma v)
 \end{align}
 and
 \begin{align}\label{eq:modified-source-H}
 \mathcal H={}&\dive\mathcal J+\rho f\cdot v
      -\rho_\infty c_\infty\partial_t\tilde\eta
      +\kappa_\infty\Delta\tilde\eta
      \notag\\
  &-\partial_t(\chi_b\mathscr R_b)
      -d_\infty\Delta\mathscr R
      +d_\infty\Delta(\chi_b\mathscr R_b)
      +\frac{\theta_\infty p_2}{\rho_\infty}\dive(\sigma v).
 \end{align}
 These identities allow variable $c_V$. Lemma~\ref{bilem} and
 Corollary~\ref{cor:critical-multiplier-norm} give
 \begin{align}\label{eq:modified-products}
  \|ab\|_{\dot B^{-1/2}_{2,\infty}}
   &\lesssim\|a\|_{\dot B^{1/2}_{2,\infty}}
               \|b\|_{\dot B^{1/2}_{2,\infty}},\\
  \|ab\|_{\dot B^s_{2,\infty}}
   &\lesssim\|a\|_{\dot B^{3/2}_{2,1}}
               \|b\|_{\dot B^s_{2,\infty}},
          \quad -\tfrac32\le s<\tfrac32,\\
  \|a\|_{\dot B^{3/2}_{2,1}}
   &\lesssim\|a\|_{\dot H_1^2}.
 \end{align}
 Set
 \begin{align*}
  M(t)&:=\|U(t)\|_{\dot B^{1/2}_{2,\infty}\cap\dot H_1^2},\\
  D_\eta(t)&:=\|\tilde\eta(t)\|_{\dot B^{1/2}_{2,\infty}\cap\dot H_1^2}.
 \end{align*}
 Taylor's integral formula, smooth composition, and the above
 product estimates give, if $\sup_t(M(t)+D_\eta(t))\le\delta$,
 \begin{align}\label{eq:modified-quadratic}
  &\|Q_P\|_{\dot B^{-1/2}_{2,\infty}\cap\dot B^{1/2}_{2,\infty}}
  +\|\mathscr R\|_{\dot B^{-1/2}_{2,\infty}\cap\dot B^{1/2}_{2,\infty}}
  \notag\\
  &\quad+\|\chi_b\mathscr R_b\|_{\dot B^{-1/2}_{2,\infty}\cap\dot B^{1/2}_{2,\infty}}
  +\|\nabla(Q_P,\mathscr R,\chi_b\mathscr R_b)\|_{L^2}
  \notag\\
  &\quad+\|\Delta(\mathscr R,\chi_b\mathscr R_b)\|_{L^2}
   \lesssim\delta\big(M(t)+D_\eta(t)\big).
 \end{align}
 Differentiation, the embedding
 $\dot H^1\cap\dot H^2\hookrightarrow L^\infty$, and
 Gagliardo--Nirenberg inequalities give the $L^2$ bounds.

 For the three terms of \eqref{eq:modified-flux}, put
 \begin{align*}
  N(t):=M(t)+D_\eta(t),\qquad
  A:=\mathscr E+P-P_\infty.
 \end{align*}
 All constants below are uniform in $t,T$ when $N(t)\le\delta$.
 Smooth composition, \eqref{eq:modified-products}, and
 Sobolev--Gagliardo--Nirenberg inequalities give
 \begin{align}\label{eq:modified-flux-prelim}
  &\|\kappa-\kappa_\infty\|_{\dot B^{3/2}_{2,1}\cap L^\infty}
   +\|\nabla\kappa\|_{L^3}
   +\|v\|_{\dot B^{3/2}_{2,1}\cap L^\infty}
   \lesssim N(t),\notag\\
  &\|\nabla\Theta\|_{\dot B^{-1/2}_{2,\infty}}
    +\|\nabla\Theta\|_{L^6}
    +\|\Delta\Theta\|_{L^2}\lesssim N(t),\notag\\
  &\|A\|_{\dot B^{1/2}_{2,\infty}\cap L^\infty}
     +\|\nabla A\|_{L^2}\lesssim N(t).
 \end{align}
 The last bound uses
 $A=p_1\sigma+(\rho_\infty c_\infty+p_2)\Theta+\mathscr R+Q_P$
 and \eqref{eq:modified-quadratic}.

 For $F_\kappa:=\dive((\kappa-\kappa_\infty)\nabla\Theta)$,
 \eqref{eq:modified-products} with $s=-1/2$ gives
 \begin{align}\label{eq:modified-flux-heat-besov}
  \|F_\kappa\|_{\dot B^{-3/2}_{2,\infty}}
  &\lesssim\|(\kappa-\kappa_\infty)\nabla\Theta\|_{\dot B^{-1/2}_{2,\infty}}\notag\\
  &\lesssim\|\kappa-\kappa_\infty\|_{\dot B^{3/2}_{2,1}}
      \|\nabla\Theta\|_{\dot B^{-1/2}_{2,\infty}}
   \lesssim N(t)^2.
 \end{align}
 Also, by differentiating the product,
 \begin{align}\label{eq:modified-flux-heat-L2}
  \|F_\kappa\|_{L^2}
  &\lesssim\|\kappa-\kappa_\infty\|_{L^\infty}
                  \|\Delta\Theta\|_{L^2}
        +\|\nabla\kappa\|_{L^3}\|\nabla\Theta\|_{L^6}
   \lesssim N(t)^2.
 \end{align}

 For $F_{\mathbb S}:=\dive(\mathbb S v)$, decompose
 $\mathbb S=\mathbb S_\infty+\mathbb S_{\rm var}$ with
 \begin{align*}
  \mathbb S_\infty
   &=\mu_\infty(\nabla v+(\nabla v)^\top)
       +\mu'_\infty(\dive v)I,\\
  \mathbb S_{\rm var}
   &=(\mu-\mu_\infty)(\nabla v+(\nabla v)^\top)
       +(\mu'-\mu'_\infty)(\dive v)I.
 \end{align*}
 The same multiplier bound implies
 \begin{align}\label{eq:modified-stress-prelim}
  \|\mathbb S\|_{\dot B^{-1/2}_{2,\infty}}
  &\lesssim\left(1+\|\mu-\mu_\infty\|_{\dot B^{3/2}_{2,1}}
                   +\|\mu'-\mu'_\infty\|_{\dot B^{3/2}_{2,1}}\right)
                   \|v\|_{\dot B^{1/2}_{2,\infty}}
   \lesssim M(t),\notag\\
  \|\dive\mathbb S\|_{L^2}
  &\lesssim\|\nabla^2v\|_{L^2}
       +\bigl(\|\nabla\mu\|_{L^3}
             +\|\nabla\mu'\|_{L^3}\bigr)\|\nabla v\|_{L^6}
   \lesssim M(t).
 \end{align}
 Consequently, the endpoint multiplier estimate gives
 \begin{align}\label{eq:modified-flux-stress-besov}
  \|F_{\mathbb S}\|_{\dot B^{-3/2}_{2,\infty}}
  &\lesssim\|\mathbb S v\|_{\dot B^{-1/2}_{2,\infty}}\notag\\
  &\lesssim\|v\|_{\dot B^{3/2}_{2,1}}
             \|\mathbb S\|_{\dot B^{-1/2}_{2,\infty}}
   \lesssim N(t)^2.
 \end{align}
 Since $\mathbb S$ is symmetric, we also have
 \begin{align}\label{eq:modified-flux-stress-L2}
  \|F_{\mathbb S}\|_{L^2}
  &\le\|v\|_{L^\infty}\|\dive\mathbb S\|_{L^2}
        +\|\mathbb S:\nabla v\|_{L^2}\notag\\
  &\lesssim\|v\|_{L^\infty}\|\dive\mathbb S\|_{L^2}
        +\|\nabla v\|_{L^4}^2
   \lesssim N(t)^2.
 \end{align}
 Here $\|\nabla v\|_{L^4}^2\lesssim
 \|\nabla v\|_{L^2}^{1/2}\|\nabla v\|_{L^6}^{3/2}$.

 For $F_E:=\dive(Av)$, the product law
 \eqref{eq:modified-products} with $s_1=s_2=1/2$ gives
 \begin{align}\label{eq:modified-flux-energy-besov}
  \|F_E\|_{\dot B^{-3/2}_{2,\infty}}
  &\lesssim\|Av\|_{\dot B^{-1/2}_{2,\infty}}\notag\\
  &\lesssim\|A\|_{\dot B^{1/2}_{2,\infty}}
              \|v\|_{\dot B^{1/2}_{2,\infty}}
   \lesssim N(t)^2.
 \end{align}
 Direct differentiation gives
 \begin{align}\label{eq:modified-flux-energy-L2}
  \|F_E\|_{L^2}
  &\lesssim\|A\|_{L^\infty}\|\nabla v\|_{L^2}
      +\|v\|_{L^\infty}\|\nabla A\|_{L^2}
   \lesssim N(t)^2.
 \end{align}
 These bounds yield
 \begin{align}\label{eq:modified-flux-control}
  \|\dive\mathcal J(t)\|_{\dot B^{-3/2}_{2,\infty}\cap L^2}
  \lesssim N(t)^2\lesssim\delta N(t).
 \end{align}

 Since $\partial_t\sigma=-\dive m$ and both first derivatives
 of $\mathscr R_b$ vanish at $(0,0)$, compact support and
 $L^1(\mathbb R^3)\hookrightarrow\dot B^{-3/2}_{2,\infty}(\mathbb R^3)$
 give
 \begin{align}\label{eq:modified-boundary-time}
  \|\partial_t(\chi_b\mathscr R_b)\|_{
       \dot B^{-3/2}_{2,\infty}\cap L^2}
   \lesssim\delta\bigl(\|m\|_{\dot H^1}
                    +\|\partial_t\tilde\eta\|_{L^2}\bigr).
 \end{align}
 Here the $L^1\cap L^2$ bound applies to
 $\chi_b\{\partial_\sigma\mathscr R_b\,(-\dive m)
 +\partial_{\tilde\eta}\mathscr R_b\,\partial_t\tilde\eta\}$,
 supported in a fixed collar.

 Applying these estimates and the product bounds below to
 \eqref{eq:modified-source-G}--\eqref{eq:modified-source-H} gives
 \begin{align}\label{eq:modified-source-estimate}
  &\|\mathcal G(t)\|_{\dot B^{-3/2}_{2,\infty}\cap L^2}
  +\|\mathcal H(t)\|_{\dot B^{-3/2}_{2,\infty}\cap L^2}
  \notag\\
  &\quad\lesssim\delta M(t)
   +\|f(t)\|_{\dot B^{-3/2}_{2,\infty}\cap H^2}
   +D_\eta(t)
   +\|\partial_t\tilde\eta(t)\|_{\dot B^{-3/2}_{2,\infty}\cap L^2}.
 \end{align}
 The second-order term $\Delta\mathscr R$ satisfies
 \begin{align*}
  \|\Delta\mathscr R\|_{\dot B^{-3/2}_{2,\infty}}
  \lesssim\delta(M+D_\eta).
 \end{align*}
 The remaining differentiated products in
 \eqref{eq:modified-source-G} satisfy
 \begin{align}\label{eq:modified-other-source-products}
  &\|\mathcal A_\infty(\sigma v)\|_{\dot B^{-3/2}_{2,\infty}}
   +\|\dive\mathbb S_{\rm var}\|_{\dot B^{-3/2}_{2,\infty}}\notag\\
  &\quad\lesssim
     \|\sigma\|_{\dot B^{3/2}_{2,1}}
          \|v\|_{\dot B^{1/2}_{2,\infty}}
     +\bigl(\|\mu-\mu_\infty\|_{\dot B^{3/2}_{2,1}}
            +\|\mu'-\mu'_\infty\|_{\dot B^{3/2}_{2,1}}\bigr)
          \|v\|_{\dot B^{1/2}_{2,\infty}}
    \lesssim N(t)^2.
 \end{align}
 Their $L^2$ bounds follow by differentiating the products
 and using $\dot H^1\cap\dot H^2\hookrightarrow L^\infty$
 and $\|\nabla U\|_{L^4}^2\lesssim N(t)^2$.
 For the force terms, Lemma~\ref{lem:critical-force-product}
 with $q=1/2$ and $F=f$ gives
 \begin{align}\label{eq:modified-force-endpoint}
  \|\sigma f\|_{\dot B^{-3/2}_{2,\infty}\cap L^2}
  \lesssim\|\sigma\|_{\dot H_1^3}
   \|f\|_{\dot B^{-3/2}_{2,\infty}\cap H^2},
 \end{align}
 and $\|\sigma(t)\|_{\dot H_1^3}\le\delta$ by \eqref{eq:modified-small},
 since $k\ge3$.
 The term $\rho f\cdot v=(\rho_\infty+\sigma)(f\cdot v)$
 is estimated by the same lemma, separating the constant factor
 and using the product bounds above.
 Together with \eqref{eq:modified-quadratic},
 \eqref{eq:modified-boundary-time}, and \eqref{eq:modified-flux-control},
 this proves \eqref{eq:modified-source-estimate}.

 Finally introduce the normalized unknown
 \begin{align}\label{eq:modified-normalize}
  Z:=\left(\sqrt{p_1}\widehat\sigma,\;
           m,\;\frac{W}{\sqrt{c_\infty\theta_\infty}}\right).
 \end{align}
 In terms of $Z$, system \eqref{energychap3} takes the form
 \eqref{linprob0} with
 \begin{align*}
  \gamma&=\sqrt{p_1}, &\omega&=\frac{p_2}{\rho_\infty}
                                  \sqrt{\frac{\theta_\infty}{c_\infty}},\\
  \alpha&=\frac{\mu_\infty}{\rho_\infty}, &
  \alpha'&=\frac{\mu'_\infty}{\rho_\infty}, &
  \beta&=\frac{\kappa_\infty}{\rho_\infty c_\infty},
 \end{align*}
 and source
 \begin{align*}
  \Phi_Z=\left(\frac{p_2}{\sqrt{p_1}}\partial_t\tilde\eta,
              \mathcal G,\frac{\mathcal H}{\sqrt{c_\infty\theta_\infty}}\right).
 \end{align*}
 We have $m=W=0$ on $\partial\Omega$, and $k\ge3$ places the first
 source component in $\dot B^{-3/2}_{2,\infty}\cap H^1$.
 Apply Proposition~\ref{lowdecayprop}(i) directly on $[0,S]$
 when $2\le S<T$. For $0<S<T$ with $S<2$, extend $\Phi_Z$
 to $[0,2]$ by its value at $S$, preserving its supremum norm.
 Uniqueness for the linear initial-boundary value problem
 identifies the extended solution with $Z$ on $[0,S]$. The bound is independent
 of $S$; taking the supremum over $S<T$ covers $0<T\le\infty$.
 Together with \eqref{eq:modified-source-estimate}, this gives
 \begin{align*}
  &\|Z\|_{L^\infty(0,T;\dot B^{1/2}_{2,\infty}\cap\dot H^1)}\\
  &\quad\lesssim
   \|Z(0)\|_{\dot B^{1/2}_{2,\infty}\cap\dot H^1}
   +\delta\|U\|_{\mathcal X_{k,T}}
   +\|(f,\tilde\eta)\|_{\mathcal Y_{k,T}}.
 \end{align*}
 By \eqref{eq:modified-variables} and
 \eqref{eq:modified-quadratic}, the original variables satisfy
 \begin{align*}
  \|U\|_{\mathcal X_{L,T}}
   \lesssim\ &\|Z\|_{L^\infty(0,T;
                      \dot B^{1/2}_{2,\infty}\cap\dot H^1)}\\
      &+\|\tilde\eta\|_{L^\infty(0,T;
                       \dot B^{1/2}_{2,\infty}\cap\dot H^1)}
       +\delta\|U\|_{\mathcal X_{k,T}}.
 \end{align*}
 The corresponding initial-norm comparison proves
 \eqref{eq:modified-low-conclusion}.
\end{proof}

The following proposition gives a higher-order a priori estimate for solutions of \eqref{eqlocal}.
\begin{prop} \label{highapriprop}
    Let $k\geq 3$. There exists a constant $\delta>0$, depending only on $k$, such that the following holds for every $0<T\leq \infty$. Let $U=(\sigma,v,\eta)\in \mathcal X_{k,T}$ be a solution of \eqref{eqlocal} in $(0,T)\times\Omega$ with initial data $U_0$ and with $(f,\tilde{\eta})\in \mathcal Y_{k,T}$. If
    \begin{align}
        \|U\|_{\mathcal X_{k,T}}+\|(f,\tilde{\eta})\|_{\mathcal{Y}_{k,T}}\leq \delta,
    \end{align}
    then we have the estimate
    \begin{align} \label{highapriesti}
        \|U\|_{\mathcal X_{k,H,T}}
        \lesssim_k \|U_0\|_{\dot{H}^k_1}+\|U\|_{L^\infty(0,T;\dot{H}^1)}+\|(f,\tilde{\eta})\|_{\mathcal{Y}_{k,T}}.
    \end{align}
\end{prop}
\begin{proof}
    We rewrite the equations in \eqref{eqlocal} in a form suitable for applying Proposition \ref{energyprop}. Set
    \begin{align}
        p_1=P_\rho(\rho_\infty,\theta_\infty),\quad
        p_2=P_\theta(\rho_\infty,\theta_\infty),\quad
        c_{\infty}=c_V(\rho_\infty,\theta_\infty),
    \end{align}
    and introduce the normalized variables
    \begin{align}
        \varsigma
        =\frac{\sqrt{p_1}}{\rho_\infty}\sigma,
        \qquad
        \vartheta
        =\sqrt{\frac{c_{\infty}}{\theta_\infty}}\eta.
    \end{align}
    Then the equations in \eqref{eqlocal} are written as
    \begin{equation} \label{highnormalized}
\left\{
\begin{aligned}
&\partial_t{\varsigma}+\dive(v{\varsigma})+\gamma\dive v=0,\\
&\partial_t v-\frac{\mu_\infty}{\rho_\infty}\Delta v-\frac{\mu_\infty+\mu'_\infty}{\rho_\infty}\nabla\dive v
 +\gamma\nabla{\varsigma}
 +\omega\nabla{\vartheta}
 =G_2,
\\
&\partial_t{\vartheta}
 +\omega\dive v
 -\frac{\kappa_\infty}{\rho_\infty c_\infty}
       \Delta{\vartheta}
 =\sqrt{\frac{c_{\infty}}{\theta_\infty}}\,H_2,
\end{aligned}
\right.
\end{equation}
where $\kappa_\infty=\kappa(\rho_\infty,\theta_\infty)$, $\mu_\infty=\mu(\rho_\infty,\theta_\infty)$, $\mu'_\infty=\mu'(\rho_\infty,\theta_\infty)$,
\begin{align}
    \gamma=\sqrt{p_1},
    \qquad
    \omega
    =\frac{p_2}{\rho_\infty}
      \sqrt{\frac{\theta_\infty}{c_{\infty}}}.
\end{align}

Here,
\begin{align}
G_2={}&-v\cdot\nabla v
+\left(
\frac{\mu}{\rho}-\frac{\mu_\infty}{\rho_\infty}
\right)\Delta v+\left(
\frac{\mu+\mu'}{\rho}
-\frac{\mu_\infty+\mu'_\infty}{\rho_\infty}
\right)\nabla\operatorname{div}v
\\
&+\frac{
\bigl(\nabla v+(\nabla v)^{\mathsf T}\bigr)\nabla\mu
+(\operatorname{div}v)\nabla\mu'
}{\rho}
-\left(
\frac{P_\rho}{\rho}-\frac{p_1}{\rho_\infty}
\right)\nabla\sigma
\\
&-\left(
\frac{P_\theta}{\rho}-\frac{p_2}{\rho_\infty}
\right)\nabla\eta
-\frac{P_\theta}{\rho}\nabla\tilde\eta+f,
\end{align}
and
\begin{align}
H_2=&-\partial_t\tilde\eta-v\cdot\nabla(\eta+\tilde\eta)-\left(
\frac{\theta P_\theta}{\rho c_V}
-\frac{\theta_\infty p_2}{\rho_\infty c_\infty}
\right)\operatorname{div}v
\\
&+\left(
\frac{\kappa}{\rho c_V}
-\frac{\kappa_\infty}{\rho_\infty c_\infty}
\right)\Delta\eta
+\frac{\nabla\kappa\cdot\nabla\eta}{\rho c_V}+\frac{
\operatorname{div}(\kappa\nabla\tilde\eta)+\Psi
}{\rho c_V}.
\end{align}
Put 
    \begin{align*}
        \mathcal U(t)=\|U(t)\|_{\dot H_1^k}^{2}+\sum_{j=1}^{\floor{\frac{k}{2}}}\|\partial_t^jU(t)\|_{H^{k-2j}}^{2}.
    \end{align*}
    Set $D_T=\|(f,\tilde\eta)\|_{\mathcal Y_{k,T}}$ and
    $\Phi_2=(0,G_2,\sqrt{c_\infty/\theta_\infty}\,H_2)$.
    With $\mathcal R_k$ and $\mathcal R_k^-$ evaluated at $\Phi_2$,
    the product estimates and successive use of \eqref{highnormalized} give
    \begin{align}
        &\mathcal R_k^-(t)\lesssim_k \delta^2\mathcal U(t)+D_T^2,\\
        &\mathcal R_k(t)+\|\p_t^{\floor{k/2}}(G_2,H_2)(t)\|_{Y_k}^2
        \lesssim_k \delta^2\bigl(\mathcal U(t)+\|(v,\eta)(t)\|_{\dot H_1^{k+1}}^2\bigr)+D_T^2.
    \end{align}
    
    Let $\delta>0$ be small enough. We apply Proposition \ref{energyprop}, with $\tilde v=0$, to $(\varsigma,v,\vartheta)$ on $(0,T')$ for every finite $T'<T$. Since the value of the energy functional at time $t$ is determined by $\p_t^j(\varsigma,v,\vartheta)(t)$, $0\leq j\leq\floor{k/2}$, and since the constants in that proposition do not depend on $T'$, we obtain a functional $E_k\in W^{1,1}_{\mathrm{loc}}([0,T))$ such that, for a.e. $t\in(0,T)$,
    \begin{align} \label{Eknp}
        &\mathcal U(t)\lesssim_k E_k(t)+D_T^2,\notag\\
        &E_k(t)\lesssim_k \|U(t)\|_{\dot H_1^k}^{2}+D_T^2,
    \end{align}
    and
    \begin{align} 
        \frac{d}{dt}E_k(t)+C_k\left(\|\sigma(t)\|_{\dot H_1^k}^{2}+\|(v,\eta)(t)\|_{\dot H_1^{k+1}}^{2}\right)\lesssim_k \|U(t)\|_{\dot H^1}^{2}+\delta^2\mathcal{U}(t)+D_T^2.
    \end{align}
    By \eqref{Eknp} and interpolation, decreasing $C_k>0$ if necessary
    and taking $\delta$ sufficiently small, we obtain
    \begin{align}
        \frac{d}{dt}E_k(t)+C_kE_k(t)\lesssim_k \|U(t)\|_{\dot H^1}^{2}+D_T^2
    \end{align}
    for a.e. $t\in(0,T)$. Since $E_k\in W^{1,1}_{\mathrm{loc}}([0,T))$ and
    $U\in C([0,T);\dot H_1^k)$, \eqref{Eknp} yields
    \[
        E_k(0)\lesssim_k
        \|U_0\|_{\dot H_1^k}^2+D_T^2.
    \]
    Thus, Gr\"onwall's inequality and \eqref{Eknp}
    yield \eqref{highapriesti}.
\end{proof}
Proposition \ref{lowapriprop} and Proposition \ref{highapriprop} imply the following a priori estimate in the $\mathcal X_{k,T}$ norm.
\begin{prop} \label{aprioriprop}
    Let $k\geq 3$. There exists a constant $\delta>0$, depending only on $k$, such that the following holds for every $0<T\leq\infty$. Let $U=(\sigma,v,\eta)\in\mathcal X_{k,T}$ be a solution of \eqref{eqlocal} in $(0,T)\times\Omega$ with $U_0=(\sigma_0,v_0,\eta_0)\in \Bi{1/2}\cap\dot{H}^k_1$ and $(f,\tilde{\eta})\in \mathcal Y_{k,T}$.
    If
    \begin{align}
        \|U\|_{\mathcal X_{k,T}}+\|(f,\tilde \eta)\|_{\mathcal Y_{k,T}}\leq \delta,
    \end{align}
    then we have the estimate
    \begin{align}
        \|U\|_{\mathcal X_{k,T}}\lesssim_k \|U_0\|_{\Bi{\frac{1}{2}}\cap\dot{H}^k_1}+\|(f,\tilde{\eta})\|_{\mathcal Y_{k,T}}.
    \end{align}
\end{prop}
We now prove the global existence result of \eqref{eqlocal}.
\begin{prop} \label{gloexisiniprop}
    Let $k\geq 3$. There exists $\delta>0$ such that if $U_0=(\sigma_0,v_0,\eta_0)\in \Bi{1/2}\cap\dot{H}^k_1$ and $(f,\tilde{\eta})\in \mathcal Y_{k,\infty}$ satisfy the $\floor{(k-1)/2}$-th order compatibility conditions \eqref{compaticondi} and
    \begin{align}
        \|U_0\|_{\Bi{1/2}\cap\dot{H}^k_1}+\|(f,\tilde{\eta})\|_{\mathcal Y_{k,\infty}}\leq \delta,
    \end{align}
    then the initial value problem \eqref{eqlocal} admits a unique global solution $ U=(\sigma,v,\eta)\in \mathcal{X}_{k,\infty}$ such that
    \begin{align}
        \|U\|_{\mathcal X_{k,\infty}}\lesssim \|U_0\|_{\Bi{\frac{1}{2}}\cap\dot{H}^k_1}+\|(f,\tilde{\eta})\|_{\mathcal Y_{k,\infty}}.
    \end{align}
\end{prop}

\begin{proof}
    Let $T:=T_k/3$, where $T_k$ is the constant in Theorem \ref{localexisthm}. By that theorem and the embeddings $\mathcal Y_{k,[0,3T]}\hookrightarrow Y_{k,3T}$ and $X_{k,3T}\hookrightarrow\mathcal X_{k,[0,3T]}$, there are constants $\delta_1,C_1>0$, depending only on $k$, such that if
    \begin{align}
        D_0:=\|U_0\|_{\Bi{\frac{1}{2}}\cap\dot{H}^k_1}+\|(f,\tilde{\eta})\|_{\mathcal Y_{k,\infty}}\leq \delta_1
    \end{align}
    and the compatibility conditions hold, then \eqref{eqlocal} has a unique solution $U\in X_{k,3T}$ in $(0,3T)\times\Omega$, which satisfies
    \begin{align}
        \|U\|_{\mathcal X_{k,3T}}\leq C_1 D_0.
    \end{align}
    The system is invariant under translations in time, and the norm of $(f,\tilde\eta)(\cdot+t_0)$ in $\mathcal Y_{k,\infty}$ does not exceed that of $(f,\tilde\eta)$ for $t_0\geq 0$. Hence the same statement holds, with the same $T$, $\delta_1$ and $C_1$, for the problem with initial time $t_0$.
    In addition, by Proposition \ref{aprioriprop}, there exist $\delta_2>0$ and $C_2>C_1$ such that any solution $U\in \mathcal X_{k,S}$, $0<S\leq\infty$ of \eqref{eqlocal} in $(0,S)\times\Omega$, satisfying
    \begin{align}
        \|U\|_{\mathcal X_{k,S}}\leq\delta_2
    \end{align}
    obeys
    \begin{align} \label{C2esti}
        \|U\|_{\mathcal X_{k,S}}\leq C_2{D}_0.
    \end{align}
    We take $\delta>0$ sufficiently small, so that
    \begin{align}
        (C_2+1)\delta\leq\delta_1,\quad (C_2+C_1(C_2+1))\delta\leq \delta_2.
    \end{align}
    We construct the global solution by induction. Let $\ell\geq 2$ and suppose that a solution $U\in \mathcal X_{k,\ell T}$ has been constructed in $(0,\ell T)\times\Omega$ and satisfies
    \begin{align}
        \|U\|_{\mathcal X_{k,\ell T}}\leq C_2 D_0.
    \end{align}
    Since 
    \begin{align}
        \|U((\ell-1)T)\|_{\Bi{\frac{1}{2}}\cap\dot{H}^k_1}+\|(f,\tilde{\eta})\|_{\mathcal Y_{k,\infty}}\leq (C_2+1)D_0\leq \delta_1
    \end{align}
    and $U((\ell-1)T)$, $(f,\tilde \eta)((\ell-1)T)$ satisfy the $\floor{(k-1)/2}$-th order compatibility conditions, Theorem \ref{localexisthm} applied at $t=(\ell-1)T$, extends the solution $U$ uniquely to $(0,(\ell+2)T)\times\Omega$ that satisfies $U\in \mathcal X_{k,(\ell+2)T}$ and
    \begin{align}
        \|U\|_{\mathcal X_{k,(\ell+2)T}}\leq C_2D_0+C_1(C_2+1)D_0\leq (C_2+C_1(C_2+1))\delta\leq \delta_2.
    \end{align}
    Then, \eqref{C2esti} shows
    \begin{align}
        \|U\|_{\mathcal X_{k,(\ell+2)T}}\leq C_2 D_0.
    \end{align}
    Therefore, we obtain the global solution $U\in\mathcal X_{k,\infty}$ satisfying 
    \begin{align}
        \|U\|_{\mathcal{X}_{k,\infty}}\leq C_2 D_0.
    \end{align}

\end{proof}

The rest of this subsection is devoted to deriving the decay estimate for the difference of two solutions of \eqref{eqlocal}.
\begin{prop} \label{inidecayprop}
    Let $s_0,s\in \R$ satisfy $-3/2<s_0\leq 1/2\leq s<1$. There exists a constant $\delta>0$, depending only on $s_0$ and $s$, such that the following holds.
    Let $U_1=(\sigma_1,v_1,\eta_1), U_2=(\sigma_2,v_2,\eta_2)\in  \mathcal X_{4,\infty}$ be two solutions of \eqref{eqlocal} with the same data $(f,\tilde\eta)\in\mathcal Y_{4,\infty}$ and with initial data $U_{1,0}=(\sigma_{1,0},v_{1,0},\eta_{1,0})$ and $U_{2,0}=(\sigma_{2,0},v_{2,0},\eta_{2,0})$, respectively. If 
    \begin{align}
        \|U_1\|_{\mathcal X_{3,\infty}}+\|U_2\|_{\mathcal X_{4,\infty}}+\|(f,\tilde{\eta})\|_{\mathcal Y_{4,\infty}}\leq \delta
    \end{align}
    and 
    \begin{align}
        U_{1,0}-U_{2,0}\in \Bi{s_0}\cap \dot{H}^{3}_1,
    \end{align}
    then we have the decay estimate
    \begin{align} \label{Upesti}
        \|U_1(t)-U_2(t)\|_{\Bi{s}\cap\dot{H}^{3}_1}\lesssim_{s_0,s} (1+t)^{-\frac{s-s_0}{2}}\|U_{1,0}-U_{2,0}\|_{\Bi{s_0}\cap\dot{H}_1^3},\quad t\geq 0.
    \end{align}
\end{prop}
\begin{proof}
    Use the modified energy variables introduced in the proof of
    Proposition~\ref{lowapriprop} for the two solutions $U_i$,
    $i=1,2$. With $\rho_i=\rho_\infty+\sigma_i$, set
    \begin{align*}
      m_i&=\rho_i v_i,
      \qquad
      \widehat\sigma_i=\sigma_i+\frac{p_2}{p_1}\tilde\eta,\\
      W_i&=\mathscr E[U_i]-\rho_\infty c_\infty\tilde\eta-\chi_b\mathscr R_b[U_i].
    \end{align*}
    Since the external data and lifting agree, the corrected-density
    difference equals $\widehat\sigma_1-\widehat\sigma_2
    =\sigma_1-\sigma_2=:\sigma'$. Write
    $m'=m_1-m_2$, $W'=W_1-W_2$, and
    $U'=(\sigma',v',\eta'):=U_1-U_2$.
    Subtracting \eqref{energychap3}, we obtain
    \begin{equation}\label{energychap3p}
     \left\{
     \begin{aligned}
      &\partial_t\sigma'+\dive m'=0,\\
      &\partial_t m'-\mathcal A_\infty m'
        +p_1\nabla\sigma'+\frac{p_2}{\rho_\infty c_\infty}\nabla W'=G_3,\\
      &\partial_t W'-d_\infty\Delta W'
        +\frac{\theta_\infty p_2}{\rho_\infty}\dive m'=H_3,
     \end{aligned}
     \right.
    \end{equation}
    where
    \begin{align}
     G_3:=\mathcal G[U_1]-\mathcal G[U_2],\qquad
     H_3:=\mathcal H[U_1]-\mathcal H[U_2],
    \end{align}
    with $\mathcal G$ and $\mathcal H$ given by
    \eqref{eq:modified-source-G}--\eqref{eq:modified-source-H}.
    The common lifting cancels in the first equation and in the
    linear terms of the source; in particular, the force contribution
    to $G_3$ is $\sigma' f$.
    Take $s_1$ satisfying $s<s_1<1$. By Lemmas \ref{bilem} and \ref{lem:critical-force-product}, we have
    \begin{align}\label{G3H3esti}
        \|(G_3,H_3)\|_{\Bi{\tilde{s}-2}\cap H^{1}}\lesssim \delta \| U'\|_{\Bi{\tilde{s}}\cap \dot{H}_1^3},\quad \frac{1}{2}\leq \tilde s\leq s_1.
    \end{align}
    Set
    \begin{align}
        Z'=\left(\sqrt{p_1}\sigma',m',\frac{W'}{\sqrt{c_\infty\theta_\infty}}\right),
    \end{align}
    which is the difference of the normalized unknowns \eqref{eq:modified-normalize} of the two solutions.
    By \eqref{energychap3p}, $Z'$ solves \eqref{linprob0}, with the constants given in the proof of Proposition \ref{lowapriprop} and with the source $(0,G_3,H_3/\sqrt{c_\infty\theta_\infty})$, and $m'=W'=0$ on $\partial\Omega$.
    Moreover,
    \begin{align}
        m'-\rho_\infty v'=\sigma_1v'+\sigma'v_2,\qquad
        W'-\rho_\infty c_\infty\eta'=(\mathscr R[U_1]-\mathscr R[U_2])-\chi_b(\mathscr R_b[U_1]-\mathscr R_b[U_2])
    \end{align}
    are sums of products of the components of $U'$ with functions whose $\dot B^{3/2}_{2,1}$-norms are bounded by $C\delta$, by Taylor's formula and Corollary \ref{cor:critical-multiplier-norm}. Hence Lemma \ref{bilem} and Sobolev's inequality give, if $\delta$ is small,
    \begin{align}\label{Vprimeequiv}
        \|Z'\|_{\Bi{b}}\simeq\|U'\|_{\Bi{b}}\quad(-3/2<b<3/2),\qquad
        \|Z'\|_{\dot H^1}\simeq\|U'\|_{\dot H^1}.
    \end{align}
    Let $T\geq2$. Applying Proposition \ref{lowdecayprop} \textup{(ii)} to $Z'$, with $s$ replaced by $s_1$, and using \eqref{G3H3esti} and \eqref{Vprimeequiv}, we obtain, for any $1/2\leq \tilde s\leq s_1$ and $0\leq t\leq T$, the time-weighted estimate
    \begin{align} \label{Uplowesti}
        &(1+t)^{\frac{\tilde s-s_0}{2}}\|U'(t)\|_{\Bi{\tilde s}}
         \lesssim \|U'(0)\|_{\Bi{s_0}\cap\dot H^1}\notag\\
        &\quad+\delta \sup_{1/2\leq s'\leq s_1}\sup_{0\leq t'\leq T}
          (1+t')^{\frac{s'-s_0}{2}}
          \|U'(t')\|_{\Bi{s'}\cap\dot H_1^3}.
    \end{align}
    Next, let $(\varsigma_i,v_i,\vartheta_i)$, $i=1,2$, be the normalized variables of $U_i$ introduced in the proof of Proposition \ref{highapriprop}, and write
    \begin{align}
        V'=(\varsigma',v',\vartheta'):=(\varsigma_1-\varsigma_2,v_1-v_2,\vartheta_1-\vartheta_2)
        =\left(\frac{\sqrt{p_1}}{\rho_\infty}\sigma',v',\sqrt{\frac{c_\infty}{\theta_\infty}}\eta'\right).
    \end{align}
    By \eqref{highnormalized}, $V'$ is a solution of the system
    \begin{equation} \label{highnormalizedp}
        \left\{
        \begin{aligned}
        &\partial_t\varsigma'
        +\operatorname{div}\bigl((v_2+v')\varsigma'\bigr)
        +\gamma\operatorname{div}v'
        =F_4,
        \\
        &\partial_t v'
        -\frac{\mu_\infty}{\rho_\infty}\Delta v'
        -\frac{\mu_\infty+\mu'_\infty}{\rho_\infty}
         \nabla\operatorname{div}v'
        +\gamma\nabla\varsigma'
        +\omega\nabla\vartheta'
        =G_4,
        \\
        &\partial_t\vartheta'
        +\omega\operatorname{div}v'
        -\frac{\kappa_\infty}{\rho_\infty c_\infty}\Delta\vartheta'
        =\sqrt{\frac{c_\infty}{\theta_\infty}}\,H_4,
        \end{aligned}
        \right.
    \end{equation}
    where
    \begin{align}
        F_4=-\frac{\gamma}{\rho_\infty}\dive(\sigma_2 v'),\ G_4=G_2[U_1]-G_2[U_2],\ H_4=H_2[U_1]-H_2[U_2].
    \end{align}
    Let $\Phi_4=(F_4,G_4,\sqrt{c_\infty/\theta_\infty}\,H_4)$.
    By the product estimates and \eqref{highnormalizedp}, we have
    \begin{align}
        &\|\Phi_4\|_{H^{2,1}}\lesssim \delta\|U'\|_{\dot H_1^3},\\
        &\|\Phi_4\|_{H^{3,2}}+\|\p_t(G_4,H_4)\|_{L^2}\lesssim \delta(\|U'\|_{\dot{H}^3_1}+\|(v',\eta')\|_{\dot{H}^4_1}).
    \end{align}
    Applying Proposition \ref{energyprop} to $V'$ on $(0,T)$, with $\tilde v=v_2$ and $k=3$, and
    absorbing the small terms in the comparison and dissipation estimates,
    we obtain $\tilde E_3\in W^{1,1}(0,T)$ such that, for a.e. $t\in(0,T)$,
    \begin{align} \label{e3esti}
        \|U'\|_{\dot H_1^3}^{2}
        +\|\partial_tU'\|_{H^1}^{2}
        \lesssim \tilde E_3
        \lesssim \|U'\|_{\dot H_1^3}^{2}
    \end{align}
    and
    \begin{align} \label{tile3esti}
        \frac{d}{dt}\tilde E_3(t)+C\left(\|\sigma'(t)\|_{\dot H_1^3}^{2}+\|(v',\eta')(t)\|_{\dot H_1^{4}}^{2}\right)\lesssim \|U'(t)\|_{\dot H^1}^{2},
    \end{align}
    where $C>0$ is a constant. The comparison \eqref{e3esti} extends to
    $t=0$ by continuity. By Lemma~\ref{besovinterp}, for any $\ep>0$, there exists a constant $C_\ep>0$ such that
    \begin{align}
        \|U'\|_{\dot{H}^1}\leq \ep\|U'\|_{\dot{H}^2_1}+C_\ep \|U'\|_{\Bi{s_1}},
    \end{align}
    so that \eqref{e3esti} and \eqref{tile3esti} yield
    \begin{align}
        \frac{d}{dt}\tilde E_3(t)+C\tilde E_3(t)\lesssim_\ep \|U'(t)\|_{\Bi{s_1}}^{2}
    \end{align}
    when $\ep>0$ is small enough. By the Gr\"{o}nwall inequality, 
    \begin{align}
        \tilde E_3(t)&\lesssim e^{-Ct}\tilde E_3(0)+\int_0^t e^{-C(t-\tau)}\|U'(\tau)\|_{\Bi{s_1}}^2d\tau
    \end{align}
    for $0\leq t\leq T$. Hence \eqref{e3esti} shows
    \begin{align} \label{Uphighesti}
        &\sup_{0\leq t\leq T}(1+t)^{\frac{s_1-s_0}{2}}
          \|U'(t)\|_{\dot H_1^3}\notag\\
        &\quad+\sup_{0\leq t\leq T}(1+t)^{\frac{s_1-s_0}{2}}
          \|\partial_tU'(t)\|_{H^1}\notag\\
        &\lesssim \|U'(0)\|_{\dot H_1^3}
          +\sup_{0\leq t\leq T}(1+t)^{\frac{s_1-s_0}{2}}
           \|U'(t)\|_{\Bi{s_1}}.
    \end{align}
    Let $N(T)$ denote the sum of the left-hand side of \eqref{Uphighesti} and
    \begin{align}
        \sup_{1/2\leq\tilde s\leq s_1}\sup_{0\leq t\leq T}(1+t)^{\frac{\tilde s-s_0}{2}}\|U'(t)\|_{\Bi{\tilde s}}.
    \end{align}
    This quantity is finite, since $U'\in C_b([0,\infty);\Bi{1/2}\cap\dot H_1^3)$, $\p_tU'\in C_b([0,\infty);H^1)$ and $\Bi{1/2}\cap\dot H^1\subset\Bi{\tilde s}$ for $1/2\leq\tilde s\leq1$.
    By \eqref{Uplowesti} and \eqref{Uphighesti}, there is a constant $C>0$ independent of $T$ such that
    \begin{align}
        N(T)\leq C\|U'(0)\|_{\Bi{s_0}\cap\dot H_1^3}+C\delta N(T).
    \end{align}
    Taking $\delta$ small, we obtain $N(T)\leq 2C\|U'(0)\|_{\Bi{s_0}\cap\dot H_1^3}$ for every $T\geq2$, which gives the estimate \eqref{Upesti}.
    \end{proof}

\subsection{Proof of Theorem \ref{mainthm}}
\begin{proof}
Let $k=4$, and let
$\tilde{\eta}:\mathbb{R}\times\overline{\Omega}\to\mathbb{R}$
be a lifting of $\overline{\theta}-\theta_\infty$ as in \eqref{eq:lifting}.
Assume that $(f,\tilde{\eta})\in\mathcal{Y}_k$. Fix a function $\lambda\in C^\infty(\mathbb{R})$ satisfying
\begin{align}
    0\leq\lambda\leq 1,\qquad
    \lambda(t)=0\quad\text{for }t\leq\frac{1}{2},\qquad
    \lambda(t)=1\quad\text{for }t\geq 1.
\end{align}
Choose $\zeta\in C_c^\infty(\mathbb R^3)$ with
$0\leq\zeta\leq1$ and $\zeta=1$ in a neighborhood of $K$.
For each $n\geq1$, define
\begin{align}
    f_n(t)&:=\lambda(t+n)f(t),\notag\\
    \tilde{\eta}_n(t)
    &:=\big[1-(1-\lambda(t+n))\zeta\big]\tilde{\eta}(t),
    \qquad t\in\mathbb R.
\end{align}
By the exterior Sobolev inequality \eqref{eq:exterior-gradient-norm}
and the compact support of $\zeta$, we have
\begin{align*}
    \|\zeta\tilde{\eta}\|_{L^1\cap H^{k+1}}
    \lesssim_{k,\zeta}
    \|\tilde{\eta}\|_{\dot H_1^{k+1}}.
\end{align*}
We also use
\begin{align*}
    \Bi{-3/2}\cap L^2\hookrightarrow\dot H^{-1},
    \qquad L^{6/5}\hookrightarrow\dot H^{-1}.
\end{align*}
The first embedding follows by dyadic summation on $\mathbb R^3$;
on $\Omega$, split $u=\zeta u+(1-\zeta)u$, extend the first term
by zero in $L^{6/5}(\mathbb R^3)$, and apply the whole-space embedding
to $(1-\zeta)$ times a $\Bi{-3/2}$ extension of $u$,
which belongs to $L^2(\mathbb R^3)$ and, by Lemma \ref{bilem},
to $\Bi{-3/2}(\mathbb R^3)$.
Since $f$ and $\partial_t^{N_k}f$ belong to
$C_b(\mathbb R;\dot H^{-1})$,
the Banach-valued Taylor formula at finitely many fixed time shifts gives
\begin{align*}
    \sum_{j=0}^{N_k}\|\partial_t^j f\|_{L^\infty(\mathbb R;\dot H^{-1})}
    \lesssim_k \|(f,\tilde{\eta})\|_{\mathcal Y_k},
    \qquad
    \partial_t^j f\in C_b(\mathbb R;\dot H^{-1})
    \quad(0\le j\le N_k).
\end{align*}
Multiplication by $\zeta$ is bounded on $\dot H^{-1}$ by duality
and \eqref{eq:exterior-gradient-norm}; moreover, the compactly
supported lower time derivatives of $\zeta\tilde{\eta}$ are controlled
in $L^{6/5}$ by their local $L^2$ norms.
Thus, using $L^1\hookrightarrow\Bi{-3/2}$,
$H^1\hookrightarrow\Bi{1/2}$, the Leibniz rule and the preceding
bounds, we obtain $(f_n,\tilde{\eta}_n)\in\mathcal Y_k$ and
\begin{align}
    \|(f_n,\tilde{\eta}_n)\|_{\mathcal Y_k}
    \lesssim_{k,\lambda,\zeta}
    \|(f,\tilde{\eta})\|_{\mathcal Y_k}.
\end{align}
Since $f_n$ and $\tilde{\eta}_n$ vanish in a neighborhood of
$\{-n\}\times\partial\Omega$, the zero initial data satisfy the
required compatibility conditions \eqref{compaticondi}.
If $\|(f,\tilde{\eta})\|_{\mathcal{Y}_k}$ is sufficiently small,
Proposition \ref{gloexisiniprop} yields a solution
$U_n=(\sigma_n,v_n,\eta_n)\in\mathcal{X}_{k,[-n,\infty)}$
with $U_n(-n)=0$ such that
\begin{align}
    (\rho_n,v_n,\theta_n)
    :=(\rho_\infty,0,\theta_\infty+\tilde{\eta}_n)+U_n
\end{align}
solves \eqref{eq} on $[-n,\infty)\times\Omega$
with external force $f_n$ and boundary temperature
$\theta_\infty+\tilde{\eta}_n|_{\partial\Omega}$.
Moreover, $U_n$ satisfies
\begin{align}
    \|U_n\|_{\mathcal{X}_{k,[-n,\infty)}}
    \lesssim \|(f,\tilde{\eta})\|_{\mathcal{Y}_k}.
\end{align}
We next show that the sequence $\{U_n\}_{n\geq 1}$ converges
on every bounded time interval. Let $m>n\geq 1$, and set $\tau_n:=-n+1$.
Since
\begin{align}
    (f_n,\tilde{\eta}_n)(t)
    =(f_m,\tilde{\eta}_m)(t)
    =(f,\tilde{\eta})(t),
    \qquad t\geq\tau_n,
\end{align}
both $U_n$ and $U_m$ solve the perturbation system \eqref{eqlocal},
with initial time $\tau_n$, for the same data
$(f,\tilde{\eta})$ on $[\tau_n,\infty)$.
Applying Proposition \ref{inidecayprop} with $s_0=1/2$, $s=3/4$,
and initial time $\tau_n$, we obtain
\begin{align}
    \|U_n(t)-U_m(t)\|_{\dot{H}_1^3}
    &\lesssim
    (1+t-\tau_n)^{-\frac{1}{8}}
    \|U_n(\tau_n)-U_m(\tau_n)\|
    _{\dot{B}^{1/2}_{2,\infty}\cap\dot{H}_1^3}
    \notag\\
    &\lesssim (t+n)^{-\frac{1}{8}}\|(f,\tilde{\eta})\|_{\mathcal{Y}_k},
    \qquad t\geq\tau_n.
\end{align}
Fix a bounded interval $[a,b]\subset\mathbb{R}$ and choose
an integer $n_0\geq 1$ such that $-n_0+1<a$.
Then, for all $m>n\geq n_0$,
\begin{align}
    \sup_{t\in[a,b]}
    \|U_n(t)-U_m(t)\|_{\dot{H}_1^3}
    \lesssim (a+n)^{-\frac{1}{8}}\|(f,\tilde{\eta})\|_{\mathcal{Y}_k}
    \longrightarrow 0
    \qquad\text{as }n\to\infty.
\end{align}
Thus, $\{U_n\}_{n\geq n_0}$ is a Cauchy sequence in
$C([a,b];\dot{H}_1^3)$, and there exists
$U=(\sigma,v,\eta)\in C_b(\mathbb{R};\dot{H}_1^3)$ such that
$U_n\to U$ in $C([a,b];\dot{H}_1^3)$
for every bounded interval $[a,b]\subset\mathbb{R}$. The limit $U$ solves the equations in \eqref{eqlocal} on
$\mathbb{R}\times\Omega$ in the sense of distributions. For any fixed $t_0\in\R$, by Proposition \ref{fatou}, we have
\begin{align}
    U(t_0)\in
    \dot{B}^{1/2}_{2,\infty}\cap\dot{H}_1^k,
    \qquad
    \|U(t_0)\|_{\dot{B}^{1/2}_{2,\infty}\cap\dot{H}_1^k}
    \lesssim \|(f,\tilde{\eta})\|_{\mathcal{Y}_k}.
\end{align}
By the convergence in $\dot H_1^3$ and \eqref{eqlocal},
for each fixed $t_0\in\R$, $(v_n,\eta_n)(t_0)$ and their first time
derivatives converge in $H^1$ near $\partial\Omega$ to
$(v,\eta)(t_0)$ and the corresponding formal first time derivatives,
respectively. Hence, by continuity of the trace operator,
$U(t_0)$ satisfies the first-order compatibility conditions
\eqref{compaticondi}. Theorem \ref{localexisthm} yields
$U\in\mathcal X_{k}$ and
\begin{align}
    \|U\|_{\mathcal X_k}
    \lesssim \|(f,\tilde{\eta})\|_{\mathcal{Y}_k}.
\end{align}
We denote by $U_*$ the entire solution constructed above.
To show uniqueness, let $U_1,U_2\in\mathcal X_4$
be two solutions with the same data satisfying
$\|U_i\|_{\mathcal X_4}\leq\varepsilon_0$.
Taking $\varepsilon_0$ and $\delta_0$ sufficiently small,
we apply Proposition \ref{inidecayprop}
with $s_0=1/2$, $s=3/4$ and initial time $\tau<t$ to obtain
\begin{align*}
    \|U_1(t)-U_2(t)\|_{\dot H_1^3}
    &\lesssim (1+t-\tau)^{-1/8}
    \|U_1(\tau)-U_2(\tau)\|_{\Bi{1/2}\cap\dot H_1^3}\\
    &\lesssim \varepsilon_0(1+t-\tau)^{-1/8}.
\end{align*}
Here the constant is independent of $\tau$, because
$U_i(\cdot+\tau)\in\mathcal X_{4,\infty}$ solve \eqref{eqlocal} with the
data $(f,\tilde\eta)(\cdot+\tau)$, whose $\mathcal Y_{4,\infty}$ norm is at
most $\|(f,\tilde\eta)\|_{\mathcal Y_4}$.
Letting $\tau\to-\infty$, we obtain $U_1(t)=U_2(t)$
for every $t\in\R$.
Decreasing $\delta_0$ if necessary, \eqref{eq:main-starbound} gives
$\|U_*\|_{\mathcal X_4}\leq\varepsilon_0$, so $U_*$ belongs to this
uniqueness class.

Let $U_0$ satisfy the assumptions of Theorem \ref{mainthm} (ii).
By Proposition \ref{gloexisiniprop} with $k=4$, there exists
a unique global solution $U\in\mathcal X_{4,\infty}$
satisfying \eqref{eq:main-global}.
By \eqref{eq:main-starbound} and \eqref{eq:main-global}, the smallness
assumption of Proposition~\ref{inidecayprop} holds for $U$ and $U_*$ if
$\delta_1=\delta_1(s_0,s)$ is sufficiently small, and we obtain
\eqref{main-decay} whenever $U_0-U_*(0)\in\Bi{s_0}$.

\end{proof}

\begin{proof}[Proof of Corollary \ref{cor:periodic-stationary}]
Let $U_*$ be the perturbation given by Theorem \ref{mainthm} (i).
If $(f,\tilde\eta)(\cdot+T)=(f,\tilde\eta)$, then $U_*(\cdot+T)$ is the
perturbation of a solution of \eqref{eq}--\eqref{eq:boundary} with the same
data, it belongs to $\mathcal X_4$, and
$\|U_*(\cdot+T)\|_{\mathcal X_4}=\|U_*\|_{\mathcal X_4}\leq\varepsilon_0$.
The uniqueness in Theorem \ref{mainthm} (i) gives $U_*(\cdot+T)=U_*$.
Since $\tilde\eta$ is $T$-periodic, $(\rho_*,v_*,\theta_*)$ is $T$-periodic.
If $(f,\tilde\eta)$ is independent of time, the preceding argument applies
with every period $\tau>0$, so $U_*(t+\tau)=U_*(t)$ for all $t\in\R$ and
$\tau>0$. Hence $U_*$ is independent of time and
$(\rho_s,v_s,\theta_s):=(\rho_*,v_*,\theta_*)$ is a stationary solution.
The bound and the uniqueness are those of Theorem \ref{mainthm} (i).
\end{proof}

\section*{Declaration of generative AI use}
The original arguments of all the proofs were developed by the author,
and Claude (Anthropic, Claude Opus 5.5) was used to assist with polishing
the exposition, refining the details of the proofs, and preparing the
LaTeX source.
The author is responsible for the final content of this manuscript.

\bibliographystyle{plain}
\begingroup
\small
\bibliography{myrefs}
\endgroup
\end{document}